\documentclass[11pt]{article}
\usepackage[a4paper,margin=2.5cm]{geometry}
\usepackage[T1]{fontenc}
\usepackage[utf8]{inputenc}
\usepackage{lmodern,microtype}
\usepackage{amsmath,amssymb,amsthm,mathtools}
\usepackage{booktabs,array,graphicx,float,pdflscape,rotating}
\usepackage[table]{xcolor}
\usepackage[super,comma,sort&compress]{natbib}
\usepackage{url}\usepackage[hidelinks]{hyperref}
\hypersetup{pdfauthor={Konstantin V. Loginov},pdftitle={Clinical risk classes and cancer stage from separately reported components: borrowing dependence from a reference cohort, with bounds and confidence intervals}}
\usepackage[font=small,labelfont=bf,skip=6pt]{caption}
\usepackage{setspace}
\newtheorem{theorem}{Theorem}
\newtheorem{proposition}{Proposition}
\newtheorem{lemma}{Lemma}
\newcommand{\E}{\mathbb{E}}\newcommand{\Prob}{\mathbb{P}}
\newcommand{\1}{\mathbf{1}}
\newcommand{\sh}[1]{\cellcolor{black!14}#1}
\DeclareMathOperator{\Var}{Var}
\newcommand{\Nmaeind}{3.23}
\newcommand{\Nmaegauss}{0.40}

\newcommand{\Nmaeipf}{0.38}
\newcommand{\Nmaecbjf}{0.56}

\newcommand{\Nnshares}{42}
\newcommand{\Nmaeproind}{7.32}
\newcommand{\Nmaeprogauss}{7.93}

\newcommand{\Nmaeproipf}{1.91}
\newcommand{\Nmaeprocbjf}{7.01}

\newcommand{\Nntests}{68}
\newcommand{\Nntestsnp}{60}

\newcommand{\Nzeroind}{7}
\newcommand{\Nzerogauss}{35}
\newcommand{\Nzerobest}{46}
\newcommand{\Nzeroipf}{58}
\newcommand{\Nzerocbjf}{50}
\newcommand{\Nzerorecut}{42}
\newcommand{\Nnrecut}{42}

\newcommand{\Nipfinlp}{67}

\newcommand{\Nholdworst}{60/60}
\newcommand{\Nratioworst}{3.5}
\newcommand{\Nholdrhog}{60/60}
\newcommand{\Nratiorhog}{2.8}
\newcommand{\Nholdlp}{59/60}
\newcommand{\Nratiolp}{1.7}

\newcommand{\Ninsidelp}{62/68}
\newcommand{\Ninsidelpnp}{54/60}

\newcommand{\Nnfine}{26}
\newcommand{\Ninsidefine}{23}
\newcommand{\Ninsidefinedelta}{26}
\newcommand{\Nwidthlp}{2.9}
\newcommand{\Nwidthdelta}{9.2}

\newcommand{\Nwidthproj}{16.5}
\newcommand{\Ncovpluginlo}{3.3}

\newcommand{\Ncovdeltalo}{90.5}
\newcommand{\Ncovdeltamiss}{7.7}

\newcommand{\Ncovscheffelo}{99.7}

\newcommand{\Ncovprojlo}{99.0}

\newcommand{\NsimN}{2000}
\newcommand{\Nsimdesigns}{8}
\newcommand{\Nsimq}{25}

\newcommand{\Ncertn}{3000}
\newcommand{\Ncertmixed}{1607}
\newcommand{\Ncertends}{136}
\newcommand{\Ncertint}{68}
\newcommand{\Ncertmixint}{24}
\newcommand{\Ncertfine}{52}

\newcommand{\Ncertone}{1393}
\newcommand{\Nxntests}{42}

\newcommand{\Nxobind}{8.24}
\newcommand{\Nxobgauss}{0.20}

\newcommand{\Nxobcbjf}{7.55}

\newcommand{\Nxbpind}{7.56}
\newcommand{\Nxbpgauss}{1.60}
\newcommand{\Nxbpipf}{1.12}

\newcommand{\Nxgaind}{1.92}
\newcommand{\Nxgagauss}{1.91}
\newcommand{\Nxgaipf}{2.77}

\newcommand{\Nlambpnhanes}{0.64}

\newcommand{\Nlambpknhanes}{0.77}

\newcommand{\Nngahongkong}{82}

\newcommand{\Nrntests}{64}
\newcommand{\Nsntests}{44}
\newcommand{\Nsinlp}{36}

\newcommand{\Nbpcntests}{20}

\newcommand{\Nbpcind}{5.14}

\newcommand{\Nbpcipf}{0.39}
\newcommand{\Nlambpyoung}{0.76}
\newcommand{\Nlambpold}{0.57}
\newcommand{\Nallxtests}{106}

\newcommand{\Nxcertends}{212}
\newcommand{\Nxcertint}{106}

\newcommand{\Npubiiiind}{2.11}
\newcommand{\Npubiiigauss}{1.40}

\newcommand{\Npubiind}{4.57}
\newcommand{\Npubigauss}{2.75}

\newcommand{\Npubntab}{21}
\newcommand{\Npubntests}{42}
\newcommand{\Npubincons}{3}
\newcommand{\Npubcons}{39}
\newcommand{\Npubinlp}{39}
\newcommand{\Npubinci}{39}
\newcommand{\Npubnpat}{493\,904}
\newcommand{\Npubnmin}{68}
\newcommand{\Npubnmax}{294\,719}
\newcommand{\Npubnseer}{10}
\newcommand{\Npubrefn}{1045}
\newcommand{\Npubreflam}{0.33}
\newcommand{\Npubratio}{0.72}
\newcommand{\Npubhits}{879}
\newcommand{\Npubcand}{160}
\newcommand{\Npubcandart}{135}
\newcommand{\Nsenntests}{174}
\newcommand{\Nsennmiss}{14}
\newcommand{\Nsenmax}{0.0055}
\newcommand{\Nsenwide}{174}
\newcommand{\Nsennpairs}{49}
\newcommand{\Nsenzero}{36}
\newcommand{\Nsenobsmax}{0.0055}
\newcommand{\Nsengauss}{0.063}
\newcommand{\Nlpmaxvar}{301\,401}
\newcommand{\Nlpmaxsec}{6}
\newcommand{\Nlpdatamax}{2905}

\newcommand{\Ntiemin}{9.5\times10^{-6}}

\newcommand{\Nexact}{55.2}
\newcommand{\Nexind}{59.0}
\newcommand{\Nexlp}{[50.6, 61.6]}
\newcommand{\Nexlpfine}{[53.8, 56.4]}

\newcommand{\Nexgauss}{55.8}
\newcommand{\Nexipf}{54.0}

\newcommand{\Nmatn}{44}
\newcommand{\Nmatmislp}{36}
\newcommand{\Nmatmatlp}{40}
\newcommand{\Nmatci}{44}
\newcommand{\Nsecn}{158}
\newcommand{\Nsecntrip}{45}
\newcommand{\Nseclp}{144}
\newcommand{\Nsecunion}{156}
\newcommand{\Nsecdrefzero}{41}
\newcommand{\Nsecdrefmax}{0.0018}
\newcommand{\Nbdbiasindep}{41}
\newcommand{\Nbdbiasschindep}{9}
\newcommand{\Nsubjointin}{44}
\newcommand{\Nbdtests}{166}
\newcommand{\Nbdlp}{92}
\newcommand{\Nbdbias}{44}
\newcommand{\Nbdbiassch}{11}
\newcommand{\Nbdexacteq}{59}
\newcommand{\Nbdexactmax}{4.0}
\newcommand{\Ndobsfinemax}{0.0124}

\newcommand{\Nbdbiasabove}{32}
\newcommand{\Nbdbiasabovefine}{22}

\newcommand{\Nexbd}{0.025}

\newcommand{\Nsjmin}{0.77}
\newcommand{\Nsjmax}{1.23}
\newcommand{\Nsjn}{44}
\newcommand{\Nsjchange}{1}
\newcommand{\Nhullexcllp}{78}
\newcommand{\Nhullexcllpone}{92}
\newcommand{\Nhullexclbias}{24}
\newcommand{\Nhullexclbiasone}{41}
\newcommand{\Nhullwidth}{1.09}
\newcommand{\Nmatdiff}{8}
\newcommand{\Ngapn}{47}
\newcommand{\Ngaptwo}{41}

\newcommand{\Npubjointpat}{249, 334 and 665}

\newcommand{\Nbdholm}{19}
\newcommand{\Nbdbh}{31}

\newcommand{\Nrulesch}{114}
\newcommand{\Nruledelta}{8}
\newcommand{\Nrulebonf}{44}
\newcommand{\Nrulebias}{19}
\newcommand{\Nruleholm}{5}
\newcommand{\Nrulebh}{8}
\newcommand{\Nbdfinen}{30}
\newcommand{\Nbdfinenmain}{18}
\newcommand{\Nbdfinenfurther}{12}
\newcommand{\Nbdfinelp}{14}
\newcommand{\Nbdfinebias}{6}
\newcommand{\Nrecutshares}{30}
\newcommand{\Nrecutindices}{12}
\newcommand{\Ntaskbreastn}{30}

\newcommand{\Ntaskbpn}{44}
\newcommand{\Ntaskbpbias}{21}
\newcommand{\Nsecovdelta}{79.6}
\newcommand{\Nsecovsch}{95.8}
\newcommand{\Nsefalsedelta}{2.2}

\newcommand{\Nsefalseinddelta}{2.2}
\newcommand{\Nsecovdeltamed}{97.7}
\newcommand{\SimSurveyText}{the delta interval covered the identification interval in 84.0--97.3\% of replications and the target value in at least 96.5\%, the Scheff\'e interval in at least 98.7\% and the projection interval with effective sample sizes in at least 99.0\%.}
\newcommand{\TabData}{%
\begin{table}[t]\centering\small
\caption{Data sets. $n$: patients (NHANES: examined adults); $\hat\lambda$: polychoric correlation of the two inputs (latent Gaussian model with the observed margins); $p$: approximate goodness of fit of the Gaussian model ($G^2$; Kish effective sample size for NHANES, not a design-based test); last column: error of the independence computation, actual minus computed, in percentage points, for one share.}\label{tab:data}
\resizebox{\textwidth}{!}{\begin{tabular}{llllllr}\toprule
Data set & Country & Table & $n$ & $\hat\lambda$ & $p$ & Error (pp) \\ \midrule
Rotterdam & Netherlands & T $\times$ N, AJCC 7 & 2982 & 0.48 & 0.16 & IIB+: -2.7 \\
Rotterdam, N+ & Netherlands & T $\times$ N, AJCC 7 & 1546 & 0.37 & 0.98 & stage III: -3.8 \\
GBSG, N+ & Germany & T $\times$ N, AJCC 7 & 686 & 0.31 & 0.08 & stage III: -2.5 \\
METABRIC & UK, Canada & T $\times$ N, AJCC 7 & 2207 & 0.34 & 0.25 & IIB+: +0.4 \\
METABRIC, N+ & UK, Canada & T $\times$ N, AJCC 7 & 1036 & 0.30 & 0.78 & stage III: -1.9 \\
NHANES, 7 cycles & USA & GFR $\times$ albuminuria, KDIGO & 4827 to 5621 & 0.27 to 0.36 & <0.001 to 0.003 & very high risk: +0.4 to +0.7 \\
NHANES, 7 cycles & USA & BMI $\times$ waist, NHLBI & 3338 to 4175 & 0.80 to 0.84 & 0.04 to 0.61 & high+: -11.3 to -10.3 \\
TCGA-PRAD & USA & Gleason patterns, ISUP & 499 & 0.11 & <0.001 & GG4+: -12.4 \\
MSKCC 2010, 2014 & USA & Gleason patterns, ISUP & 104 to 179 & -0.31 to -0.02 & <0.001 & GG4+: -13.7 to -7.9 \\
\bottomrule\end{tabular}}\end{table}
}
\newcommand{\TabAccuracy}{%
\begin{table}[t]\centering\small
\caption{Transfer of dependence from a reference cohort: mean absolute error of the computed class shares (error: actual minus computed, percentage points). Gaussian: latent Gaussian copula with the reference $\hat\lambda$; best family: best-fitting of five copula families on the reference table; IPF: iterative proportional fitting of the reference table to the target margins; CBJF: checkerboard (multilinear) copula of the reference table;\citep{Jeong2016} re-cut: reference micro-data cut at the target quantiles (continuous inputs only); $^a$ on the 30 shares for which re-cutting is available.}\label{tab:accuracy}
\resizebox{\textwidth}{!}{\begin{tabular}{lrrrrrrr}\toprule
Group & Tests & Independence & Gaussian & Best family & IPF & CBJF & Re-cut \\ \midrule
Breast, shares & 12 & 2.42 & 0.73 & 0.91 & 0.78 & 1.00 & -- \\
Kidney, shares & 18 & 0.66 & 0.28 & 0.14 & 0.18 & 0.18 & 0.15 \\
Obesity, shares & 12 & 7.89 & 0.23 & 0.23 & 0.28 & 0.70 & 0.23 \\
\midrule All shares, excl.\ prostate & 42 & 3.23 & 0.40 & 0.39 & 0.38 & 0.56 & 0.18$^a$ \\
Kidney and obesity shares (re-cut available) & 30 & 3.55 & 0.26 & 0.18 & 0.22 & 0.39 & 0.18 \\
Prostate, shares & 6 & 7.32 & 7.93 & 7.68 & 1.91 & 7.01 & -- \\
\bottomrule\end{tabular}}\end{table}
}
\newcommand{\TabHierarchy}{%
\begin{table}[H]\centering\small
\caption{Upper bounds for the absolute error of the independence computation at the target, from what is known about the reference cohort; 60 transfer tests (prostate excluded). For the identification interval and the Gaussian model over the $\lambda$ interval, the bound is the largest distance from the independence value to an end of the interval, $\max(|E_{\mathrm{lo}}-m_0|,|E_{\mathrm{hi}}-m_0|)$. Holds: number of tests in which the bound was at least the actual absolute error; it does not validate the Gaussian model, which fits the kidney tables poorly. Ratio: median of bound / actual absolute error.}\label{tab:hierarchy}
\resizebox{\textwidth}{!}{\begin{tabular}{lllrr}\toprule
Bound & Uses & Source & Holds & Ratio \\ \midrule
Worst case over all margins, $\max(P,Q)\,\varepsilon(\lambda_{\mathrm{hi}})$ & reference $\lambda$ (95\% bootstrap limit) & \citet{Loginov2026} & 60/60 & 3.5 \\
Known margins, $\rho(g)\,G(\lambda_{\mathrm{hi}};a,b)$ & $\lambda$, target margins & Theorem~\ref{thm:gauss} & 60/60 & 2.8 \\
Identification interval & reference table, target margins & Theorem~\ref{thm:interval} & 59/60 & 1.7 \\
Gaussian model over the $\lambda$ interval & $\lambda$, target margins, model & prediction & 35/60 & 1.1 \\
\bottomrule\end{tabular}}\end{table}
}
\newcommand{\TabIntervals}{%
\begin{sidewaystable}\centering\small
\caption{Shares at the target (\%): actual value, independence computation, identification interval from the reference table (Theorem~\ref{thm:interval}; on the fine grid of recorded values where available), and 95\% confidence intervals for it (Section~\ref{sec:inference}); last three columns: 95\% delta, Bonferroni (over the selectable dual forms) and Scheff\'e confidence intervals for the error of the independence computation, $E_Cg-m_0$, in percentage points, with the one chosen by the rule of Section~\ref{sec:workflow} (a sensitivity analysis) marked $^*$; for NHANES the Scheff\'e interval uses the quantile $(d\,F_{d,\nu})^{1/2}$, and the main procedure, with the Wishart-based bound, is in file S1 (columns \texttt{error\_main\_lo}, \texttt{error\_main\_hi}). Confidence intervals are intersected with the plug-in Fr\'echet bounds of the estimated target margins (for the error: shifted by $m_0$), which cannot change whether an interval for the error excludes zero; the intersection is for display, since the plug-in bounds are themselves estimates, and the coverage statements of the text refer to the intervals before intersection (file S1); on the fine grid only the pointwise delta intervals are given, and they are not reliable there, since the dual form attaining an end changes between bootstrap samples (Section~\ref{sec:inference}): for GBSG $\to$ Rotterdam the Bonferroni interval for the error over the \FineK{} selected forms is \Finebonf{}, which includes zero; $^\dagger$ actual value outside the identification interval; the rule is not applied to the negative control (last row); 0.01: an upper end of 0.009. The projection interval was not computed on fine grids, where the number of orderings of the thresholds is large, nor the Bonferroni and Scheff\'e intervals.}\label{tab:intervals}
\resizebox{\linewidth}{!}{\begin{tabular}{llrrllllll}\toprule
Transfer & Share & Actual & Indep. & Interval & Delta CI & Projection CI & \multicolumn{3}{c}{CI for error: delta, Bonferroni, Scheff\'e} \\ \midrule
GBSG $\to$ Rotterdam, N+ & stage III & 55.2 & 59.0 & [50.6, 61.6] & [50.6, 66.3] & [50.6, 67.5] & [-8.4, 4.8] & [-8.4, 5.2]$^*$ & [-8.4, 7.8] \\
 & \quad fine grid &  & & [53.8, 56.4] & [51.0, 59.5] & -- & [-7.1, -0.3] & -- & -- \\
METABRIC $\to$ GBSG, N+ & stage III & 46.9 & 49.4 & [45.2, 48.6] & [45.2, 52.5] & [45.2, 52.9] & [-4.2, 0.9] & [-4.2, 1.2]$^*$ & [-4.2, 3.3] \\
 & \quad fine grid & $^\dagger$ & & [47.7, 48.3] & [45.2, 51.3] & -- & [-3.5, 3.5] & -- & -- \\
METABRIC $\to$ Rotterdam & IIB or higher & 42.2 & 44.8 & [33.1, 57.1] & [30.4, 61.7] & [26.2, 62.0] & [-15.1, 15.4]$^*$ & [-15.5, 16.1] & [-18.6, 17.2] \\
 & \quad fine grid &  & & [38.3, 47.6] & [36.1, 49.8] & -- & [-9.3, 4.9] & -- & -- \\
NHANES 2015--16 $\to$ 2017--18 & very high kidney risk & 1.1 & 0.6 & [1.0, 1.7] & [0.4, 2.3] & [0.4, 3.2] & [-0.2, 1.7] & [-0.2, 2.3] & [-0.2, 2.6]$^*$ \\
NHANES 2015--16 $\to$ 2017--18 & KDIGO moderate+ (single visit) & 14.0$^\dagger$ & 15.1 & [13.3, 13.9] & [12.2, 15.7] & [10.0, 15.7] & [-3.0, 0.6] & [-3.7, 0.6] & [-5.1, 0.6]$^*$ \\
NHANES 2015--16 $\to$ 2017--18 & high obesity risk or higher & 80.5 & 90.9 & [79.7, 82.8] & [78.5, 89.9] & [78.5, 99.5] & [-12.4, -2.8] & [-12.4, 0.01]$^*$ & [-12.4, 5.1] \\
TCGA $\to$ MSKCC 2010 & grade group 4 or 5 & 13.4 & 21.3 & [7.6, 37.1] & [7.3, 37.4] & [7.3, 37.4] & [-14.0, 16.1] & [-14.0, 16.1] & [-14.0, 16.1] \\
\bottomrule\end{tabular}}\end{sidewaystable}
}
\newcommand{\TabCoverage}{%
\begin{table}[H]\centering\small
\caption{Coverage of 95\% confidence intervals for the identification interval in simulation: 8 designs, 25 quantities, 2000 replications per design (projection: breast, Rotterdam $\to$ GBSG margins: 200; breast, GBSG $\to$ Rotterdam margins: 200; breast, GBSG $\to$ Rotterdam margins, n = 200 and 200: 200; breast, GBSG $\to$ Rotterdam margins, Clayton: 200; breast, identical margins (interval is a point): 200; CKD, 2007-08 $\to$ 2009-10 margins, n = 3000 and 3000: 40; obesity, 2007-08 $\to$ 2009-10 margins, n = 3000 and 3000: 200; fine source grid 30 x 15, breast target margins, n = 700 and 1500: not computed). Ranges over quantities.}\label{tab:coverage}
\resizebox{\textwidth}{!}{\begin{tabular}{lllll}\toprule
Interval & Covers interval & Covers value & Max.\ one-sided miss & Width / delta \\ \midrule
Plug-in & 3.3--72.2 & 19.1--100.0 & 64.2 & 0.09--0.62 \\
Delta & 90.5--100.0 & 99.0--100.0 & 7.7 & 1.00--1.00 \\
Imbens--Manski & 87.0--99.9 & 97.5--100.0 & 8.9 & 0.90--0.94 \\
Bootstrap, percentile & 87.5--100.0 & 97.5--100.0 & 10.7 & 0.79--1.08 \\
Bootstrap, basic & 91.9--99.9 & 96.5--100.0 & 5.1 & 0.75--0.99 \\
Scheff\'e & 99.7--100.0 & 100.0--100.0 & 0.2 & 1.51--8.82 \\
Projection & 99.0--100.0 & 100.0--100.0 & 1.0 & 1.28--2.22 \\
\bottomrule\end{tabular}}\end{table}
}
\newcommand{\TabCountries}{%
\begin{table}[t]\centering\small
\caption{Transfers between countries: tests, mean absolute error of the computed shares (pp) and number of tests in which the actual value lies inside the identification interval and inside its 95\% delta confidence interval; last column: median width of the delta interval for the shares (pp). The counts include the indices; the errors and widths refer to the shares only.}\label{tab:countries}
\resizebox{\textwidth}{!}{\begin{tabular}{lrrrrrrrr}\toprule
Transfer & Tests & Indep. & Gaussian & IPF & CBJF & In interval & In CI & CI width \\ \midrule
Breast: Netherlands, Germany, UK/Canada$^a$ & 18 & 2.42 & 0.73 & 0.78 & 1.00 & 18/18 & 18/18 & 18.1 \\
Breast: USA (TCGA) $\leftrightarrow$ Netherlands, UK/Canada & 12 & 0.67 & 0.48 & 0.51 & 0.59 & 12/12 & 12/12 & 21.5 \\
Gastric: USA (TCGA) $\leftrightarrow$ Hong Kong & 8 & 1.92 & 1.91 & 2.77 & 1.51 & 8/8 & 8/8 & 35.7 \\
Kidney risk: USA $\leftrightarrow$ Korea & 8 & 0.63 & 0.18 & 0.41 & 0.23 & 8/8 & 8/8 & 3.3 \\
Obesity risk: USA $\leftrightarrow$ Korea & 6 & 8.24 & 0.20 & 0.73 & 7.55 & 6/6 & 6/6 & 26.4 \\
Blood pressure: USA $\leftrightarrow$ Korea & 8 & 7.56 & 1.60 & 1.12 & 2.04 & 8/8 & 8/8 & 14.2 \\
\bottomrule\multicolumn{9}{l}{\footnotesize $^a$ The breast cancer transfers of the main set (Tables~\ref{tab:accuracy} and~\ref{tab:intervals}).}\end{tabular}}\end{table}
}
\newcommand{\TabRobust}{%
\begin{table}[H]\centering\small
\caption{Further transfers: blood pressure categories (2017 ACC/AHA) between consecutive NHANES cycles, and transfers between age groups (20--59 and 60 or more) and between men and women within NHANES 2017--18. Columns as in Table~\ref{tab:countries}.}\label{tab:robust}
\resizebox{\textwidth}{!}{\begin{tabular}{lrrrrrrrr}\toprule
Transfer & Tests & Indep. & Gaussian & IPF & CBJF & In interval & In CI & CI width \\ \midrule
Blood pressure, consecutive cycles & 20 & 5.14 & 0.55 & 0.39 & 0.78 & 20/20 & 20/20 & 10.7 \\
Blood pressure, age groups & 8 & 6.24 & 1.82 & 0.54 & 2.75 & 6/8 & 8/8 & 13.0 \\
Blood pressure, men and women & 8 & 6.57 & 0.87 & 1.34 & 1.49 & 8/8 & 8/8 & 22.3 \\
Kidney risk, age groups & 8 & 0.69 & 0.55 & 0.96 & 0.62 & 8/8 & 8/8 & 5.2 \\
Kidney risk, men and women & 8 & 0.58 & 0.37 & 0.47 & 0.36 & 2/8 & 8/8 & 4.9 \\
Obesity risk, age groups & 6 & 6.97 & 0.17 & 0.88 & 2.72 & 6/6 & 6/6 & 20.0 \\
Obesity risk, men and women & 6 & 7.45 & 0.03 & 1.60 & 5.04 & 6/6 & 6/6 & 25.0 \\
\bottomrule\end{tabular}}\end{table}
}
\newcommand{\TabPublished}{%
\begin{table}[t]\centering\small
\caption{External check on published tables: 21 tables from 21 articles reporting the counts of T1--T4, N0--N3 and of stage groups I--III of breast cancer (sample sizes summing to 493\,904, SEER cohorts may overlap). The published T and N counts are the target margins and the dependence is borrowed from TCGA-BRCA. Inconsistent: published share outside the bounds over all joint laws with the published margins (Fr\'echet). Errors, coverage and median widths (pp) over the consistent tests; the text gives the medians over all tables.}\label{tab:published}
\resizebox{\textwidth}{!}{\begin{tabular}{lrrrrrrrrrrr}\toprule
 & Tests & Incons. & Indep. & Gaussian & IPF & CBJF & In interval & In CI & Fr\'echet width & Interval width & CI width \\ \midrule
Stage III & 21 & 1 & 2.11 & 1.40 & 1.41 & 1.37 & 20/20 & 20/20 & 15.7 & 8.3 & 24.1 \\
Stage I & 21 & 2 & 4.57 & 2.75 & 2.69 & 3.09 & 19/19 & 19/19 & 21.4 & 14.0 & 19.4 \\
\bottomrule\end{tabular}}\end{table}
}
\newcommand{\TabPubList}{%
\begin{landscape}\begin{table}[H]\centering\small
\caption{The published tables of Table~\ref{tab:published}: share of stage III and of stage I (\%), published, independence computation, identification interval from TCGA-BRCA, 95\% delta confidence interval and Fr\'echet bounds; $^\ast$: published share outside the Fr\'echet bounds.}\label{tab:publist}
\begin{tabular}{lrlrrlllrrlll}\toprule
Article (PMCID), table & $n$ & & \multicolumn{5}{c}{Stage III} & & \multicolumn{4}{c}{Stage I} \\ \cmidrule(lr){4-8}\cmidrule(lr){10-13}
 & & & Publ. & Indep. & Interval & CI & Fr\'echet & & Publ. & Interval & CI & Fr\'echet \\ \midrule
PMC7985183 Table 1 & 68 & & 60.3 & 65.2 & [55.8, 75.8] & [52.8, 98.9] & [52.9, 86.8] & & 4.4 & [0.0, 11.8] & [0.0, 19.4] & [0.0, 11.8] \\
PMC13413334 Table 2 & 89 & & 38.2 & 42.7 & [27.8, 51.8] & [25.1, 70.0] & [18.0, 57.3] & & 1.1 & [0.0, 5.6] & [0.0, 10.4] & [0.0, 5.6] \\
PMC12074949 Table 2 & 137 & & 20.4 & 21.8 & [14.3, 22.7] & [4.2, 33.4] & [10.2, 23.4] & & 0.0 & [0.0, 5.8] & [0.0, 9.8] & [0.0, 5.8] \\
PMC8665882 Table 2 & 164 & & 41.5 & 44.1 & [36.7, 53.1] & [29.4, 66.9] & [36.0, 58.5] & & 11.6 & [3.6, 17.6] & [0.0, 24.6] & [0.0, 26.8] \\
PMC11696551 Table 1 & 197 & & 22.3 & 22.4 & [18.8, 26.3] & [13.3, 35.7] & [18.8, 27.4] & & 0.5 & [0.0, 10.2] & [0.0, 14.4] & [0.0, 10.2] \\
PMC8277447 Table 2 & 199 & & 42.2 & 42.9 & [40.0, 48.1] & [33.2, 59.1] & [39.2, 49.2] & & 26.6 & [4.3, 35.0] & [0.0, 42.2] & [0.0, 36.7] \\
PMC12289666 Table 1 & 205 & & 45.4 & 47.8 & [33.0, 53.1] & [26.5, 65.6] & [32.2, 58.5] & & 0.0 & [0.0, 11.2] & [0.0, 15.5] & [0.0, 11.2] \\
PMC12602912 Table 1 & 207 & & 44.9 & 48.0 & [34.6, 55.9] & [28.1, 68.5] & [33.8, 61.4] & & 0.0 & [0.0, 4.8] & [0.0, 7.8] & [0.0, 4.8] \\
PMC8904738 Table 1 & 257 & & 21.4 & 21.9 & [18.7, 25.0] & [13.9, 30.0] & [18.7, 29.2] & & 23.0 & [16.6, 32.3] & [14.3, 38.2] & [0.0, 34.6] \\
PMC12589361 Table 1 & 467 & & 27.2 & 28.5 & [24.4, 29.6] & [20.7, 36.3] & [15.7, 32.4] & & 28.1 & [16.6, 32.2] & [14.3, 41.7] & [0.0, 38.9] \\
PMC8887616 Table 1 & 785 & & 39.6 & 43.5 & [33.0, 52.8] & [29.7, 59.2] & [32.2, 58.2] & & 11.7 & [1.4, 16.6] & [0.0, 18.8] & [0.0, 21.4] \\
PMC12080460 Table 1 & 1\,866 & & 49.0 & 52.6 & [36.1, 69.7] & [31.9, 74.3] & [32.4, 75.1] & & 7.1 & [0.0, 12.6] & [0.0, 14.1] & [0.0, 12.6] \\
PMC12234949 Table 1 & 1\,961 & & 10.6$^\ast$ & 25.0 & [23.3, 29.2] & [21.4, 31.3] & [23.3, 29.3] & & 45.3 & [33.9, 53.4] & [29.5, 55.8] & [28.4, 55.7] \\
PMC8800313 Table 1 & 4\,832 & & 27.4 & 28.4 & [23.9, 32.3] & [21.3, 34.9] & [18.2, 37.8] & & 27.1 & [14.6, 30.6] & [11.4, 32.9] & [0.0, 39.8] \\
PMC13561609 Table 1 & 8\,380 & & 6.6 & 7.2 & [6.1, 10.0] & [5.2, 10.9] & [4.9, 10.0] & & 68.9$^\ast$ & [50.1, 62.6] & [47.7, 64.0] & [44.6, 64.9] \\
PMC12586774 Table 1 & 8\,450 & & 87.2 & 76.7 & [60.9, 92.9] & [59.9, 95.4] & [60.9, 100.0] & & 0.0 & [0.0, 12.6] & [0.0, 13.3] & [0.0, 12.6] \\
PMC11222643 Table 1 & 8\,518 & & 18.0 & 18.0 & [14.3, 22.2] & [13.2, 24.1] & [12.5, 24.7] & & 35.0 & [16.6, 40.9] & [14.3, 42.3] & [4.7, 43.2] \\
PMC12554507 Table 1 & 14\,859 & & 19.6 & 19.4 & [14.6, 21.8] & [10.6, 23.6] & [12.5, 27.1] & & 30.0 & [16.6, 34.4] & [14.3, 37.8] & [0.0, 40.5] \\
PMC13561593 Table 1 & 26\,789 & & 8.4 & 8.8 & [7.2, 12.5] & [6.6, 14.0] & [6.3, 12.8] & & 62.9$^\ast$ & [38.8, 58.1] & [37.1, 59.2] & [33.4, 60.4] \\
PMC10086342 Table 1 & 120\,755 & & 6.0 & 6.2 & [5.3, 8.1] & [4.8, 8.4] & [3.9, 8.1] & & 65.1 & [60.4, 70.8] & [58.9, 71.8] & [54.9, 73.1] \\
PMC7744577 Table 1 & 294\,719 & & 11.2 & 11.4 & [9.6, 14.0] & [8.9, 14.5] & [8.4, 14.7] & & 52.7 & [39.9, 62.7] & [38.4, 63.7] & [34.4, 65.0] \\
\bottomrule\end{tabular}\end{table}\end{landscape}
}
\newcommand{\TabDataExtra}{%
\begin{table}[H]\centering\small
\caption{Additional data sets (columns as in Table~\ref{tab:data}). TCGA-STAD and the Hong Kong cohort are staged in the categories of the sixth AJCC/UICC edition; KNHANES: Korea National Health and Nutrition Examination Survey.}\label{tab:dataextra}
\resizebox{\textwidth}{!}{\begin{tabular}{llllllr}\toprule
Data set & Country & Table & $n$ & $\hat\lambda$ & $p$ & Error (pp) \\ \midrule
TCGA-BRCA & USA & T $\times$ N, AJCC 7 & 1014 & 0.31 & 0.39 & IIB+: -0.7 \\
TCGA-STAD & USA and other & T $\times$ N, AJCC 6 & 348 & 0.30 & 0.53 & III+: -0.1 \\
Hong Kong & China (Hong Kong) & T $\times$ N, AJCC 6 & 82 & 0.43 & 0.13 & III+: +1.6 \\
KNHANES 2021 & Korea & GFR $\times$ albuminuria, KDIGO & 2978 & 0.45 & 0.02 & very high risk: +0.3 \\
KNHANES 2021 & Korea & BMI $\times$ waist, NHLBI & 1200 & 0.85 & 0.53 & high+: -9.4 \\
NHANES 2017--18 & USA & SBP $\times$ DBP, ACC/AHA & 4936 & 0.64 & <0.001 & stage 1+: -7.8 \\
KNHANES 2021 & Korea & SBP $\times$ DBP, ACC/AHA & 3132 & 0.77 & <0.001 & stage 1+: -9.4 \\
\bottomrule\end{tabular}}\end{table}
}
\newcommand{\TabFamilies}{%
\begin{table}[H]\centering\small
\caption{Mean absolute error (pp) of the shares computed with each of five copula families fitted to the reference table, by group of transfers (all transfers of the main set and of Tables~\ref{tab:countries}--\ref{tab:robust}). The identification interval does not depend on a family.}\label{tab:families}
\resizebox{\textwidth}{!}{\begin{tabular}{lrrrrrrr}\toprule
Group & Shares & Independence & Gaussian & Clayton & Frank & Gumbel & survival Clayton \\ \midrule
Between countries & 42 & 3.05 & 0.85 & 1.49 & 1.06 & 1.02 & 1.27 \\
Between survey cycles & 45 & 4.08 & 0.36 & 0.56 & 0.49 & 0.38 & 0.42 \\
Between age groups and sexes & 32 & 4.44 & 0.70 & 1.04 & 1.01 & 0.78 & 0.91 \\
Negative control (prostate) & 6 & 7.32 & 7.93 & 7.32 & 8.05 & 7.43 & 7.68 \\
\bottomrule\end{tabular}}\end{table}
}
\newcommand{\TabLPSize}{%
\begin{table}[H]\centering\small
\caption{Size and run time of the two linear programs of the identification interval (HiGHS through SciPy, one core). Data: median and largest over the transfers; random: reference tables with Dirichlet-distributed cells, the smallest cell given.}\label{tab:lpsize}
\resizebox{\textwidth}{!}{\begin{tabular}{lrrrr}\toprule
Case & Variables & Constraints & Seconds (both ends) & Smallest cell \\ \midrule
Data, published categories (median of 49) & 35 & 23 & 0.004 & -- \\
Data, fine reference grid (largest of 14) & 2905 & 2709 & 0.018 & -- \\
Random\, 10$\times$10 reference\, 5 target categories & 196 & 127 & 0.01 & 7e-05 \\
Random\, 30$\times$30 reference\, 10 target categories & 1\,521 & 977 & 0.02 & 3e-06 \\
Random\, 100$\times$100 reference\, 10 target categories & 11\,881 & 10\,217 & 0.21 & 2e-08 \\
Random\, 100$\times$100 reference\, 50 target categories & 22\,201 & 10\,297 & 0.38 & 5e-10 \\
Random\, 300$\times$300 reference\, 20 target categories & 101\,761 & 90\,637 & 1.65 & 2e-11 \\
Random\, 500$\times$500 reference\, 50 target categories & 301\,401 & 251\,097 & 5.74 & 2e-11 \\
\bottomrule\end{tabular}}\end{table}
}
\newcommand{\TabSimSurvey}{%
\begin{table}[H]\centering\small
\caption{Coverage (\%) of 95\% intervals for the identification interval under a stratified two-stage cluster design: 20 strata of 30 primary sampling units of 500 persons; 2 units per stratum and about 60 persons per unit sampled with probability proportional to $\exp(0.5Z_1+\text{noise})$; latent pair with stratum and unit effects (intra-unit correlation icc). Source and target margins from NHANES and KNHANES. 1000 replications (200 for the projection interval).}\label{tab:simsurvey}
\resizebox{\textwidth}{!}{\begin{tabular}{llrrrrr}\toprule
Table, icc & Quantity & Plug-in & Delta & Scheff\'e & Projection & Delta, value \\ \midrule
Kidney, 0.05 & risk index & 0.6 & 96.1 & 100.0 & 100.0 & 97.2 \\
 & very high risk & 4.0 & 86.6 & 99.4 & 100.0 & 100.0 \\
 & high+ & 9.9 & 96.3 & 100.0 & 100.0 & 99.7 \\
 & moderate+ (single visit) & 7.2 & 96.1 & 100.0 & 100.0 & 98.4 \\
Kidney, 0.20 & risk index & 0.5 & 96.1 & 100.0 & 100.0 & 96.5 \\
 & very high risk & 3.9 & 84.0 & 98.7 & 100.0 & 99.4 \\
 & high+ & 9.9 & 94.9 & 99.8 & 100.0 & 99.3 \\
 & moderate+ (single visit) & 4.6 & 96.1 & 100.0 & 100.0 & 97.4 \\
Obesity, 0.05 & risk index & 2.4 & 97.3 & 100.0 & 100.0 & 99.0 \\
 & very high+ & 14.6 & 96.2 & 100.0 & 99.0 & 100.0 \\
 & high+ & 6.4 & 96.6 & 100.0 & 100.0 & 100.0 \\
Obesity, 0.20 & risk index & 1.6 & 96.3 & 99.9 & 100.0 & 98.4 \\
 & very high+ & 9.1 & 97.0 & 99.9 & 100.0 & 100.0 \\
 & high+ & 5.1 & 96.1 & 99.9 & 100.0 & 100.0 \\
\bottomrule\end{tabular}}\end{table}
}
\newcommand{\TabDeltaObs}{%
\begin{table}[H]\centering\small
\caption{Observed copula mismatch $\delta_{\mathrm{obs}}$ at the target nodes (Section~\ref{sec:refchoice}): the smallest $\delta$ for which some copula reproducing the reference table is within $\delta$ of the target table at all target nodes; it includes the sampling error of both tables and depends on the grid of the reference table. Published categories, and the fine grid of recorded values where the reference has one (breast cancer: GBSG, METABRIC and the node counts of Rotterdam). Descriptive benchmarks for the cohorts studied.}\label{tab:deltaobs}
\resizebox{\textwidth}{!}{\begin{tabular}{lrrrr}\toprule
Kind of transfer & Pairs & Pairs with $\delta_{\mathrm{obs}}=0$ & Largest $\delta_{\mathrm{obs}}$ & Largest, fine grid \\ \midrule
Between survey cycles & 17 & 12 & 0.0036 & -- \\
Between breast cancer cohorts (five countries) & 10 & 10 & 0.0000 & 0.0124 \\
Between countries (Korea, Hong Kong) & 8 & 6 & 0.0005 & -- \\
Between age groups & 6 & 2 & 0.0055 & -- \\
Between sexes & 6 & 4 & 0.0049 & -- \\
Negative control (prostate) & 2 & 2 & 0.0000 & -- \\
\bottomrule\end{tabular}}\end{table}
}
\newcommand{\TabBias}{%
\begin{table}[H]\centering\small
\caption{Comparisons with the independence value by task (published categories; shares and indices; negative control excluded). Interval: the identification interval excludes the plug-in independence value $m_0$; CI for error: the 95\% delta confidence interval for $E_Cg-m_0$ (Section~\ref{sec:inference}) excludes 0, its Scheff\'e version, and the interval chosen by the rule of Section~\ref{sec:workflow} (comparisons between subgroups of one survey: joint linearisation over the shared primary sampling units); $\delta^\dagger$: median exact breakdown value of the identification interval among the tests in which it excludes $m_0$.}\label{tab:bias}
\begin{tabular}{lrrrrrr}\toprule
Task & Comparisons & Interval & CI for error & Scheff\'e & Rule & Median $\delta^\dagger$ \\ \midrule
Breast cancer & 30 & 5 & 0 & 0 & 0 & 0.0040 \\
Kidney risk & 48 & 31 & 8 & 0 & 0 & 0.0019 \\
Obesity risk & 36 & 21 & 15 & 8 & 9 & 0.0393 \\
Blood pressure & 44 & 35 & 21 & 3 & 10 & 0.0306 \\
Gastric cancer & 8 & 0 & 0 & 0 & 0 & -- \\
\bottomrule\end{tabular}\end{table}
}
\newcommand{\TabSimError}{%
\begin{table}[H]\centering\small
\caption{Simulation: confidence intervals for the error of the independence computation, $E_Cg-m_0$ (Section~\ref{sec:sim}). Simple random samples (2000 replications) on the designs of Table~\ref{tab:coverage}, and stratified cluster samples (500 replications, intra-cluster correlation 0.05) on the designs of Table~\ref{tab:simsurvey}; each with the dependence of the data and under independence ($\lambda=0$), where every exclusion of zero is false. Cover: smallest coverage of the identified set of the error over the quantities (\%). Zero excluded: largest rate over the quantities whose identified set contains zero (false exclusions), and range over the quantities whose set excludes zero (power).}\label{tab:simerror}
\resizebox{\textwidth}{!}{\begin{tabular}{lrrrrr}\toprule
 & \multicolumn{2}{c}{Cover} & \multicolumn{2}{c}{False exclusion of zero} & Power \\ Design & Delta & Scheff\'e & Delta & Scheff\'e & Delta \\ \midrule
breast, Rotterdam $\to$ GBSG margins & 96.1 & 99.9 & 0.0 & 0.0 & 4 \\
breast, GBSG $\to$ Rotterdam margins & 97.8 & 100.0 & 0.1 & 0.0 & -- \\
breast, GBSG $\to$ Rotterdam margins, n = 200 and 200 & 96.8 & 100.0 & 0.1 & 0.0 & -- \\
kidney risk, 2007-08 $\to$ 2009-10 margins, n = 3000 and 3000 & 94.0 & 100.0 & 0.4 & 0.0 & -- \\
obesity, 2007-08 $\to$ 2009-10 margins, n = 3000 and 3000 & 96.7 & 99.9 & -- & -- & 64--100 \\
fine source grid 30 x 15, breast target margins, n = 700 and 1500 & 99.0 & 100.0 & -- & -- & 23--55 \\
breast, Rotterdam $\to$ GBSG margins, independence & 97.8 & 100.0 & 0.0 & 0.0 & -- \\
breast, GBSG $\to$ Rotterdam margins, independence & 97.6 & 99.9 & 0.0 & 0.0 & -- \\
breast, GBSG $\to$ Rotterdam margins, n = 200 and 200, independence & 96.0 & 100.0 & 0.0 & 0.0 & -- \\
kidney risk, 2007-08 $\to$ 2009-10 margins, n = 3000 and 3000, independence & 83.0 & 97.8 & 2.2 & 0.0 & -- \\
obesity, 2007-08 $\to$ 2009-10 margins, n = 3000 and 3000, independence & 97.8 & 100.0 & 0.0 & 0.0 & -- \\
fine source grid 30 x 15, breast target margins, n = 700 and 1500, independence & 99.6 & 100.0 & 0.0 & 0.0 & -- \\
breast, GBSG $\to$ Rotterdam margins, Clayton & 97.6 & 100.0 & 0.4 & 0.0 & -- \\
kidney risk, NHANES $\to$ KNHANES margins (cluster) & 82.6 & 98.4 & 0.2 & 0.0 & 0 \\
kidney risk, NHANES $\to$ KNHANES margins, independence (cluster) & 79.6 & 95.8 & 0.8 & 0.0 & -- \\
obesity risk, NHANES $\to$ KNHANES margins (cluster) & 96.6 & 100.0 & 0.0 & 0.0 & -- \\
obesity risk, NHANES $\to$ KNHANES margins, independence (cluster) & 95.6 & 100.0 & 0.0 & 0.0 & -- \\
\bottomrule\end{tabular}}\end{table}
}

\newcommand{\WNsurveys}{115}
\newcommand{\WNcountries}{32}
\newcommand{\WNchildren}{1\,257\,300}
\newcommand{\WYearFirst}{2000}
\newcommand{\WYearLast}{2025}
\newcommand{\WMaxDiff}{0.1}
\newcommand{\WNpr}{113}
\newcommand{\WNkr}{2}
\newcommand{\WShareMed}{2.42}
\newcommand{\WOEmed}{0.96}
\newcommand{\WOElo}{0.80}
\newcommand{\WOEhi}{1.14}
\newcommand{\WSigUnder}{25}
\newcommand{\WSigOver}{38}
\newcommand{\WSig}{63}
\newcommand{\WAbsErrMed}{0.43}

\newcommand{\WOEyoung}{1.17}
\newcommand{\WOEold}{0.96}
\newcommand{\WNtransfers}{1078}
\newcommand{\WNsplit}{115}
\newcommand{\WNrounds}{166}
\newcommand{\WNneighbours}{94}
\newcommand{\WNregions}{130}
\newcommand{\WNage}{230}
\newcommand{\WNsex}{230}
\newcommand{\WNresidence}{228}

\newcommand{\WCoarseIn}{1023}
\newcommand{\WCoarseWidth}{3.65}
\newcommand{\WFineIn}{267}
\newcommand{\WFineInSplit}{36}
\newcommand{\WNnoStrat}{8}
\newcommand{\WFineWidth}{0.33}
\newcommand{\WFineNarrow}{11}
\newcommand{\WCoarseExcl}{11}
\newcommand{\WCoarseHolm}{1}

\newcommand{\WMaeIndep}{0.61}
\newcommand{\WMaeGauss}{0.54}
\newcommand{\WMaeCbjf}{0.49}
\newcommand{\WMaeRecutStrat}{0.45}
\newcommand{\WNstrat}{840}
\newcommand{\WMaeIndepStratBase}{0.58}
\newcommand{\WFloor}{0.32}
\newcommand{\WFloorHi}{0.35}
\newcommand{\WGaussBias}{0.19}
\newcommand{\WGaussUnder}{63}
\newcommand{\WCbjfBias}{\ensuremath{-}0.03}
\newcommand{\WLambdaNeg}{63}
\newcommand{\WLambdaMed}{\ensuremath{-}0.04}
\newcommand{\WStOwIndepBias}{0.44}
\newcommand{\WStOwUnder}{84}
\newcommand{\WMaeIndepCross}{0.51}
\newcommand{\WMaeIndepNeighbours}{0.49}
\newcommand{\WMaeIndepStratNeighbours}{0.42}
\newcommand{\WMaeBestCross}{0.53}
\newcommand{\WMaeIndepRegions}{0.52}
\newcommand{\WMaeIndepStratRegions}{0.51}
\newcommand{\WRuleOne}{61}
\newcommand{\WDobsMax}{0.0126}
\newcommand{\WNeedCoarseMax}{0.0126}
\newcommand{\WFineErrWidth}{2.26}
\newcommand{\WFineErrWidthCov}{2.18}
\newcommand{\WAbsErrTr}{0.44}
\newcommand{\WFineExcl}{131}
\newcommand{\WFineHolm}{35}

\newcommand{\WCoverWithin}{0.87}

\newcommand{\WCoverSubgroups}{0.94}

\newcommand{\WExCross}{23}
\newcommand{\WRightCross}{11}
\newcommand{\WHolmCross}{5}

\newcommand{\WCoverCross}{0.81}

\newcommand{\WCoverSplit}{0.99}

\newcommand{\WHolmWS}{30}
\newcommand{\WDeltaQ}{0.0141}
\newcommand{\WCalNbThr}{0.0139}
\newcommand{\WCalNbEx}{11}

\newcommand{\WCalRgThr}{0.0166}
\newcommand{\WCalRgEx}{12}

\newcommand{\WCalWithinLo}{3}
\newcommand{\WCalWithinHi}{8}
\newcommand{\WDeltaMax}{0.0275}
\newcommand{\WSplitNeedMax}{0.0106}
\newcommand{\WRobustOne}{13}

\newcommand{\WIndiaPairs}{4}
\newcommand{\WIndiaN}{199\,213}
\newcommand{\WIndiaLambda}{\ensuremath{-}0.22}
\newcommand{\WIndiaErrLo}{0.03}
\newcommand{\WIndiaErrHi}{0.50}
\newcommand{\WIndiaTargets}{Kenya, Nigeria, Tanzania and Uganda}
\newcommand{\WCrossOther}{Rwanda 2000 $\to$ Uganda 2000}
\newcommand{\WRobustWS}{6}
\newcommand{\WRobustWSRight}{6}
\newcommand{\WRobustWSList}{Nigeria 2008, Timor-Leste 2009, Timor-Leste 2016}
\newcommand{\WRobustErrLo}{1.39}
\newcommand{\WRobustErrHi}{3.61}
\newcommand{\WStOwRobust}{15}

\newcommand{\WStOwDeltaQ}{0.0086}
\newcommand{\WDecN}{40}
\newcommand{\WDecShare}{0.55}
\newcommand{\WDecShareLo}{0.43}
\newcommand{\WDecShareHi}{0.69}
\newcommand{\WDecSeSource}{0.28}
\newcommand{\WDecSeTarget}{0.23}
\newcommand{\WCovReps}{500}
\newcommand{\WCovFineReps}{300}
\newcommand{\WCovProjReps}{100}

\newcommand{\WCovFineWaStPct}{98}

\newcommand{\WPowSmallLo}{6}
\newcommand{\WPowSmallHi}{15}
\newcommand{\WEsmallLo}{0.4}
\newcommand{\WEsmallHi}{0.9}
\newcommand{\WPowBig}{55}
\newcommand{\WEbigLo}{1.8}
\newcommand{\WEbigHi}{2.8}
\newcommand{\WCovDeltaMinPct}{78.4}
\newcommand{\WCovSchMinPct}{94.0}

\newcommand{\WCovFineMinPct}{89.7}

\newcommand{\WTableStepOne}{%
\begin{tabular}{@{}>{\raggedright\arraybackslash}p{3.6cm}lrrrrrr@{}}\toprule
Share & Ages & Surveys & \shortstack[r]{Median\\share (\%)} & \shortstack[r]{Median\\O/E} & \shortstack[r]{IQR\\of O/E} & \shortstack[r]{Under /\\over} & \shortstack[r]{Median\\$|$error$|$ (pp)} \\ \midrule
Wasting with stunting & 0--59 & 115 & 2.42 & 0.96 & 0.80--1.14 & 25 / 38 & 0.43 \\
Wasting with stunting & 6--59 & 115 & 2.54 & 1.01 & 0.86--1.19 & 32 / 34 & 0.45 \\
Wasting with stunting & 6--23 & 115 & 3.66 & 1.17 & 0.95--1.42 & 45 / 15 & 0.83 \\
Wasting with stunting & 24--59 & 115 & 1.87 & 0.96 & 0.77--1.08 & 11 / 31 & 0.29 \\
Severe wasting with severe stunting & 0--59 & 115 & 0.32 & 1.08 & 0.73--1.88 & 18 / 26 & 0.12 \\
Severe wasting with severe stunting & 6--23 & 115 & 0.49 & 1.44 & 0.86--2.32 & 23 / 14 & 0.21 \\
\bottomrule\end{tabular}}

\newcommand{\WTablePoint}{%
\begin{tabular}{@{}>{\raggedright\arraybackslash}p{4.2cm}rrrrrrrr@{}}\toprule
Transfer & Tests & Indep. & Gaussian & \shortstack[r]{Best\\family} & IPF & CBJF & Re-cut & \shortstack[r]{Re-cut,\\age strata} \\ \midrule
\multicolumn{9}{@{}l}{\emph{Wasting with stunting}} \\
\quad Rounds of one country & 166 & 0.61 & 0.49 & 0.50 & 0.49 & 0.46 & 0.49 & 0.47 \\
\quad Neighbouring countries & 94 & 0.49 & 0.55 & 0.56 & 0.56 & 0.53 & 0.60 & 0.57 \\
\quad Between regions & 130 & 0.52 & 0.62 & 0.59 & 0.69 & 0.53 & 0.62 & 0.55 \\
\quad Ages 6--23 $\leftrightarrow$ 24--59 months & 230 & 0.70 & 0.72 & 0.73 & 0.77 & 0.64 & 0.65 & -- \\
\quad Boys $\leftrightarrow$ girls & 230 & 0.64 & 0.44 & 0.44 & 0.41 & 0.39 & 0.42 & 0.37 \\
\quad Urban $\leftrightarrow$ rural & 228 & 0.59 & 0.43 & 0.43 & 0.48 & 0.42 & 0.40 & 0.39 \\
\quad All transfers & 1078 & 0.61 & 0.54 & 0.54 & 0.56 & 0.49 & 0.52 & 0.45 \\
\quad Null control (halves of PSUs) & 115 & 0.62 & 0.35 & 0.35 & 0.34 & 0.32 & 0.33 & 0.35 \\
\multicolumn{9}{@{}l}{\emph{Severe wasting with severe stunting}} \\
\quad All transfers & 1078 & 0.18 & 0.16 & 0.17 & 0.20 & 0.16 & 0.17 & 0.16 \\
\quad Null control (halves of PSUs) & 115 & 0.20 & 0.15 & 0.14 & 0.13 & 0.12 & 0.13 & 0.14 \\
\multicolumn{9}{@{}l}{\emph{Stunting with overweight}} \\
\quad All transfers & 1078 & 0.47 & 0.32 & 0.31 & 0.30 & 0.29 & 0.31 & 0.31 \\
\quad Null control (halves of PSUs) & 115 & 0.49 & 0.27 & 0.27 & 0.22 & 0.22 & 0.24 & 0.23 \\
\bottomrule\end{tabular}}

\newcommand{\WTableIntervals}{%
\setlength{\tabcolsep}{4pt}\begin{tabular}{@{}>{\raggedright\arraybackslash}p{3.2cm}rrrrrrrr@{}}\toprule
Transfer & Tests & \shortstack[r]{Inter-\\val} & \shortstack[r]{Fine\\grid} & \shortstack[r]{Delta\\CI} & \shortstack[r]{Scheff\'e\\CI} & \shortstack[r]{Projection\\CI} & \shortstack[r]{Delta\\CI, fine} & \shortstack[r]{Rule\\(i)/(ii)/(iii)} \\ \midrule
Rounds of one country & 166 & 163; 3.27 & 35; 0.33 & 163; 5.34 & 165; 7.40 & 166; 7.63 & 136; 1.87 & 64/80/22 \\
Neighbouring countries & 94 & 83; 3.40 & 25; 0.31 & 91; 5.30 & 91; 6.58 & 94; 6.75 & 71; 1.71 & 29/51/14 \\
Between regions & 130 & 128; 3.97 & 31; 0.35 & 129; 5.34 & 129; 7.23 & 129; 6.30 & 100; 1.77 & 56/48/26 \\
Ages 6--23 $\leftrightarrow$ 24--59 months & 230 & 210; 4.47 & 45; 0.37 & 229; 6.98 & 230; 9.98 & 230; 9.63 & 200; 2.64 & 183/36/11 \\
Boys $\leftrightarrow$ girls & 230 & 223; 3.06 & 63; 0.32 & 230; 5.38 & 230; 7.60 & 230; 8.23 & 219; 2.35 & 156/73/1 \\
Urban $\leftrightarrow$ rural & 228 & 216; 3.62 & 68; 0.31 & 226; 5.58 & 228; 7.61 & 228; 8.15 & 212; 2.31 & 166/60/2 \\
All transfers & 1078 & 1023; 3.65 & 267; 0.33 & 1068; 5.71 & 1073; 8.03 & 1077; 8.24 & 938; 2.19 & 654/348/76 \\
Null control (halves of PSUs) & 115 & 91; 1.63 & 36; 0.34 & 114; 5.56 & 115; 10.74 & 115; 9.48 & 113; 2.56 & 77/38/0 \\
\bottomrule\end{tabular}}

\newcommand{\WTableError}{%
\begin{tabular}{@{}lrrrrrrrr@{}}\toprule
 & & & \multicolumn{2}{c}{Width} & \multicolumn{2}{c}{Excludes 0} & & \\
Transfers & Tests & \shortstack[r]{Median\\$|$error$|$} & \shortstack[r]{Cate-\\gories} & Fine & \shortstack[r]{Cate-\\gories} & \shortstack[r]{Fine (sign\\right)} & \shortstack[r]{Holm, fine\\(sign right)} & \shortstack[r]{Robust\\to $\delta$} \\ \midrule
\multicolumn{9}{@{}l}{\emph{Wasting with stunting}} \\
\quad Rounds of one country & 166 & 0.47 & 5.57 & 2.08 & 2 & 25 (21) & 10 (10) & 2 \\
\quad Subgroups of one survey & 688 & 0.47 & 6.01 & 2.44 & 7 & 83 (82) & 20 (20) & 4 \\
\quad Between countries & 224 & 0.39 & 5.34 & 1.88 & 2 & 23 (11) & 5 (0) & 0 \\
\quad Null control & 115 & 0.50 & 5.88 & 2.81 & 6 & 15 (15) & -- & 0 \\
\multicolumn{9}{@{}l}{\emph{Severe wasting with severe stunting}} \\
\quad Rounds of one country & 166 & 0.13 & 1.24 & 0.57 & 2 & 27 (17) & 7 (5) & 1 \\
\quad Subgroups of one survey & 688 & 0.13 & 1.37 & 0.74 & 19 & 96 (80) & 20 (18) & 4 \\
\quad Between countries & 224 & 0.09 & 0.96 & 0.42 & 1 & 33 (22) & 2 (0) & 0 \\
\quad Null control & 115 & 0.14 & 1.61 & 0.79 & 1 & 12 (11) & -- & 0 \\
\multicolumn{9}{@{}l}{\emph{Stunting with overweight}} \\
\quad Rounds of one country & 166 & 0.35 & 3.02 & 1.28 & 4 & 39 (39) & 11 (11) & 1 \\
\quad Subgroups of one survey & 688 & 0.33 & 2.94 & 1.60 & 32 & 129 (125) & 30 (30) & 14 \\
\quad Between countries & 224 & 0.21 & 2.56 & 1.05 & 6 & 46 (35) & 8 (6) & 0 \\
\quad Null control & 115 & 0.34 & 3.49 & 1.72 & 4 & 17 (17) & -- & 2 \\
\bottomrule\end{tabular}}

\newcommand{\WTableCoverage}{%
\begin{tabular}{@{}llrrrrr@{}}\toprule
 & & \multicolumn{3}{c}{Interval, categories} & \multicolumn{2}{c}{Error, fine grid} \\
Design & Share & Delta & Scheff\'e & Projection & Delta CI & \shortstack[r]{Excludes\\zero} \\ \midrule
Nigeria 2018 & wasting with stunting & 0.996 & 1.000 & 1.000 & 1.000 & 0.057 \\
 & severe, both & 0.966 & 0.996 & 1.000 & 0.993 & 0.283 \\
 & stunting with overweight & 0.988 & 1.000 & 1.000 & 0.997 & 0.000 \\
Senegal 2019 & wasting with stunting & 0.918 & 0.992 & 1.000 & 0.980 & 0.150 \\
 & severe, both & 0.904 & 0.964 & 1.000 & 0.923 & 0.190 \\
 & stunting with overweight & 0.792 & 0.940 & 1.000 & 0.897 & 0.023 \\
Nigeria 2018, 6--23 months & wasting with stunting & 0.972 & 1.000 & 1.000 & 0.993 & 0.547 \\
 & severe, both & 0.784 & 0.988 & 1.000 & 0.997 & 0.387 \\
 & stunting with overweight & 0.858 & 0.984 & 1.000 & 0.973 & 0.207 \\
Chad 2014 & wasting with stunting & 0.928 & 0.964 & 1.000 & 1.000 & 0.000 \\
 & severe, both & 0.964 & 0.990 & 1.000 & 0.990 & 0.003 \\
 & stunting with overweight & 0.868 & 0.996 & 1.000 & 0.993 & 0.077 \\
Nepal 2016 & wasting with stunting & 0.892 & 1.000 & 1.000 & 1.000 & 0.000 \\
 & severe, both & 0.930 & 1.000 & 1.000 & 0.980 & 0.013 \\
 & stunting with overweight & 0.952 & 0.992 & 1.000 & 0.980 & 0.013 \\
\bottomrule\end{tabular}}

\newcommand{\WTableSurveys}{%
\begin{tabular}{lp{0.62\textwidth}r}\toprule
Country & Survey years (recode file: PR unless marked KR) & Children \\ \midrule
Bangladesh & 2000 (KR), 2004, 2007, 2011, 2014, 2017, 2022 & 44113 \\
Benin & 2001, 2006, 2017 & 29916 \\
Burkina Faso & 2003, 2010, 2021 & 21602 \\
Burundi & 2010, 2016 & 9941 \\
Cameroon & 2004, 2011, 2018 & 14625 \\
Chad & 2014 & 10588 \\
Congo Democratic Republic & 2007, 2013, 2023 & 24375 \\
Cote d'Ivoire & 2012, 2021 & 9115 \\
Ethiopia & 2000, 2005, 2011, 2016, 2019, 2024 & 44642 \\
Guinea & 2005, 2012, 2018, 2024 & 13802 \\
Haiti & 2000, 2006, 2012, 2016 & 20733 \\
India & 2006, 2015, 2020 & 474193 \\
Kenya & 2003, 2008, 2014, 2022 & 50699 \\
Madagascar & 2004, 2021 & 11279 \\
Malawi & 2000, 2004, 2010, 2015, 2024 & 35409 \\
Mali & 2001, 2006, 2012, 2018, 2023 & 50328 \\
Mauritania & 2020 & 11073 \\
Mozambique & 2003, 2011, 2022 & 23418 \\
Myanmar & 2016 & 4608 \\
Nepal & 2001, 2006, 2011, 2016, 2022 & 19335 \\
Niger & 2006, 2012 & 9125 \\
Nigeria & 2003, 2008, 2013, 2018, 2024, 2025 & 83541 \\
Pakistan & 2012, 2017 & 7303 \\
Rwanda & 2000, 2005, 2010, 2015, 2019, 2025 & 29788 \\
Senegal & 2005, 2010, 2012, 2014, 2015, 2016, 2017 (KR), 2018, 2019, 2023 & 62165 \\
Sierra Leone & 2008, 2013, 2019 & 12541 \\
Tanzania & 2004, 2010, 2015, 2022 & 31042 \\
Timor-Leste & 2009, 2016 & 14407 \\
Uganda & 2000, 2006, 2011, 2016 & 15738 \\
Yemen & 2013 & 14014 \\
Zambia & 2002, 2007, 2013, 2018, 2024 & 37607 \\
Zimbabwe & 2005, 2010, 2015 & 16235 \\
Total & 115 surveys & 1257300 \\
\bottomrule\end{tabular}}

\newcommand{\Rbdn}{19}
\newcommand{\Rbdpub}{15}
\newcommand{\Rbdfine}{8}
\newcommand{\Rbdfineexact}{9}
\newcommand{\Rbdmin}{0.0007}
\newcommand{\Rbdmax}{0.0444}
\newcommand{\Rbdeq}{18}
\newcommand{\Mbdn}{5}
\newcommand{\Mbdlo}{0.0031}
\newcommand{\Mbdhi}{0.0299}
\newcommand{\Mbdpub}{4}
\newcommand{\Mbdfine}{3}

\newcommand{\RvKmed}{9}
\newcommand{\RvKmax}{83}

\newcommand{\Rvcbonflo}{1.96}
\newcommand{\Rvcbonfhi}{4.32}
\newcommand{\Rvschlo}{4.59}
\newcommand{\Rvschhi}{7.41}

\newcommand{\RvB}{500}

\newcommand{\RsimN}{300}
\newcommand{\RsimNc}{200}

\newcommand{\RsimClSch}{93.0}

\newcommand{\Rtn}{166}
\newcommand{\Rtout}{14}

\newcommand{\Rtzmax}{1.43}
\newcommand{\Rtpmin}{0.17}
\newcommand{\Rtneg}{8}

\newcommand{\RtsimN}{300}
\newcommand{\Rtsizemax}{1.3}
\newcommand{\Rtsizemaxdelta}{1.7}
\newcommand{\Rtpowlo}{0.0}
\newcommand{\Rtpowhi}{22.3}
\newcommand{\Rtpowdlo}{3.7}
\newcommand{\Rtpowdhi}{63.0}
\newcommand{\Rth}{4}

\newcommand{\Rtolzero}{20}
\newcommand{\Rtolfivet}{23}
\newcommand{\Rtolfivef}{4}
\newcommand{\Rtoltent}{25}
\newcommand{\Rtoltenf}{5}
\newcommand{\Rtolnonet}{27}
\newcommand{\Rtolnonef}{7}

\newcommand{\Rholmsch}{2}
\newcommand{\Rexsch}{11}
\newcommand{\RrN}{300}
\newcommand{\RrB}{100}
\newcommand{\Rrcovmin}{91.3}
\newcommand{\Rrcovmed}{100.0}
\newcommand{\Rriimin}{89.0}
\newcommand{\Rrfalse}{0.0}
\newcommand{\Rrschfalse}{0.0}
\newcommand{\Rrpowrule}{28.3}
\newcommand{\Rrpowsch}{2.7}
\newcommand{\Rrcasesii}{65.6}

\newcommand{\Rhotlo}{10.9}
\newcommand{\Rhothi}{12.5}
\newcommand{\RsIn}{2}
\newcommand{\RsIpub}{62.9 and 68.9}
\newcommand{\RsIt}{60.4 and 64.9}
\newcommand{\Rfqn}{11}
\newcommand{\Rfqkeep}{5}

\newcommand{\Rfqlo}{6.0}
\newcommand{\Rfqhi}{12.8}
\newcommand{\Rfqdflo}{5.2}
\newcommand{\Rfqdfhi}{6.2}
\newcommand{\Rfqzlo}{5.5}
\newcommand{\Rfqzhi}{9.3}
\newcommand{\Rfqall}{13}
\newcommand{\Rfqholm}{3}
\newcommand{\Rfqbh}{3}
\newcommand{\Rfqtotall}{8}
\newcommand{\Rfqtotholm}{3}
\newcommand{\Rfqundefp}{4\times10^{-6}}
\newcommand{\RfqundefK}{one}
\newcommand{\RsqN}{500}
\newcommand{\Rsqpairs}{8}
\newcommand{\Rsqdesigns}{32}
\newcommand{\Rsqcmax}{3.8}
\newcommand{\Rsqcmed}{1.5}
\newcommand{\Rsqcimax}{2.8}
\newcommand{\Rsqtmax}{2.13}
\newcommand{\Rsqcovt}{85.4}
\newcommand{\Rsqcovdf}{98.2}
\newcommand{\Rsqfalsedf}{0.0}
\newcommand{\Rsqfalset}{0.0}
\newcommand{\Rsqpowdf}{4.7}
\newcommand{\Rsqpowblock}{0.2}

\newcommand{\Rsqkeepsim}{11}
\newcommand{\TabVertex}{%
\begin{table}[H]\centering\small
\caption{Intervals for the error of the independence computation over the selectable dual forms (Section~S6). Simulation: smallest coverage (\%) of the identified set of the error over the quantities of each group of designs (300 replications of simple random samples, 200 of the cluster design, 100 bootstrap replicates each), and median width relative to the Scheff\'e interval. Data: comparisons outside the negative control in which the interval excludes zero (of 166), and after Holm adjustment; for the surveys the Scheff\'e column uses the quantile $(d\,F_{d,\nu})^{1/2}$, and with the Wishart-based bound (the main procedure of Section~\ref{sec:inference}) the counts are 5 and 0.}\label{tab:vertex}
\begin{tabular}{lrrrr}\toprule
 & Delta & Scheff\'e & Bonferroni & sup-$t$ \\ \midrule
Breast cancer, simple random samples & 95.3 & 99.3 & 97.0 & 96.3 \\
\quad width / Scheff\'e & 0.66 & 1.00 & 0.74 & 0.66 \\
Kidney risk, simple random samples & 83.3 & 98.3 & 92.0 & 87.0 \\
\quad width / Scheff\'e & 0.47 & 1.00 & 0.62 & 0.55 \\
Kidney risk, cluster samples ($d=24$) & 77.0 & 93.0 & 85.0 & 80.0 \\
\quad width / Scheff\'e & 0.44 & 1.00 & 0.58 & 0.46 \\
\midrule Data: excludes zero & 44 & 11 & 33 & 43 \\
Data: after Holm adjustment & 19 & 2 & 14 & 31 \\
\bottomrule\end{tabular}\end{table}}
\newcommand{\TabFinite}{%
\begin{table}[H]\centering\scriptsize
\caption{The 11 comparisons in surveys (NHANES unless stated; BP, blood pressure) in which the Scheff\'e interval with the quantile $(d\,F_{d,\nu})^{1/2}$, chosen by the rule for a sparse weighted cell, excludes zero (Section~\ref{sec:inference}; Section~S6). $d_s+d_t$: free parameters of the source table and of the two target margins; $\nu$: design degrees of freedom of the source and the target; $z$: distance of the identified set of the error from zero in standard errors; $d\,F$: the quantile $(d\,F_{d,\nu})^{1/2}$ of the rule-based procedure; Block: the Wishart-based bound of the main procedure, from the Wishart approximation (--: not defined, one block with more parameters than degrees of freedom); Bonf.~$p$: Bonferroni $p$-value over the selectable dual forms (their number at the nearer end); Sim.: 95\% quantile of the critical value needed to cover the identified set of the error, largest over the 4 designs of the comparison (500 replications each).}\label{tab:finite}
\setlength{\tabcolsep}{2.5pt}\begin{tabular}{llrrrrrrr}\toprule
Comparison & Quantity & $d_s+d_t$ & $\nu$ & $z$ & $d\,F$ & Block & Bonf.~$p$ & Sim. \\ \midrule
Obesity, 2007--08 $\to$ 2009--10 & share high+ & 7+4 & 16/16 & 5.71 & 5.20 & 6.57 & $3\times10^{-4}$ (8) & 0.85 \\
Obesity, 2009--10 $\to$ 2011--12 & risk index & 7+4 & 16/17 & 8.93 & 5.20 & 6.54 & $1\times10^{-6}$ (8) & 1.42 \\
Obesity, 2009--10 $\to$ 2011--12 & share very high+ & 7+4 & 16/17 & 7.48 & 5.20 & 6.54 & $1\times10^{-5}$ (10) & 1.11 \\
Obesity, 2009--10 $\to$ 2011--12 & share high+ & 7+4 & 16/17 & 9.31 & 5.20 & 6.54 & $6\times10^{-7}$ (8) & 0.88 \\
Obesity, 2011--12 $\to$ 2013--14 & risk index & 7+4 & 17/15 & 7.60 & 5.25 & 6.42 & $1\times10^{-5}$ (9) & 1.61 \\
Obesity, 2017--18 $\to$ 2021--23 & share high+ & 7+4 & 15/15 & 5.48 & 5.25 & 6.83 & $4\times10^{-4}$ (7) & 1.37 \\
Obesity, 2017--18, 20--59 $\to$ 60+ & risk index & 7+4 & 15 (joint) & 7.95 & 5.25 & 12.46 & $2\times10^{-6}$ (2) & 2.90 \\
Obesity, 2017--18, 20--59 $\to$ 60+ & share high+ & 7+4 & 15 (joint) & 5.67 & 5.25 & 12.46 & $1\times10^{-4}$ (3) & 2.76 \\
BP, 2013--14 $\to$ 2015--16 & share stage 2 & 11+5 & 15/15 & 6.42 & 6.18 & 12.82 & $5\times10^{-5}$ (4) & 3.77 \\
BP, 2017--18, 20--59 $\to$ 60+ & share stage 1+ & 11+5 & 15 (joint) & 7.03 & 6.18 & -- & $4\times10^{-6}$ (1) & 2.33 \\
BP, KNHANES 2021 $\to$ NHANES 2017--18 & share elevated+ & 11+5 & 165/15 & 7.58 & 6.18 & 6.04 & $2\times10^{-6}$ (1) & 1.59 \\
\bottomrule\end{tabular}\end{table}}

\newcommand{\Gn}{166}

\newcommand{\Gndgenu}{56}
\newcommand{\Gnulo}{15}
\newcommand{\Gnuhi}{16}
\newcommand{\Gguar}{5}
\newcommand{\Gguarholm}{0}
\newcommand{\Gguarbh}{0}
\newcommand{\Gcons}{13}
\newcommand{\Gconsholm}{3}
\newcommand{\Gconsbh}{3}
\newcommand{\Frn}{119}
\newcommand{\Frlp}{0.40}
\newcommand{\Frci}{1.01}

\newcommand{\Frnarrow}{57}
\newcommand{\Frnarrowint}{83}

\newcommand{\Frsmalln}{30}
\newcommand{\Frsmallci}{1.21}
\newcommand{\Frsmallpct}{20}
\newcommand{\Frlargen}{89}
\newcommand{\Frlargeci}{0.86}
\newcommand{\Frlargepct}{57}
\newcommand{\FrciOb}{0.66}
\newcommand{\FrciBp}{0.81}
\newcommand{\FrciBr}{1.05}
\newcommand{\FrciKi}{1.09}
\newcommand{\FrciGa}{1.39}
\newcommand{\FpubIci}{19.4}
\newcommand{\FpubIfr}{21.4}
\newcommand{\FpubIint}{18.8}
\newcommand{\FpubIlp}{14.0}
\newcommand{\FpubInarrow}{12}

\newcommand{\FpubIIIci}{22.3}
\newcommand{\FpubIIIfr}{14.7}
\newcommand{\FpubIIIint}{11.7}
\newcommand{\FpubIIIlp}{8.1}
\newcommand{\FpubIIInarrow}{11}
\newcommand{\FpubIIInarrowraw}{8}
\newcommand{\FpubIIIn}{21}

\newcommand{\FineK}{501}
\newcommand{\Finebonf}{$[-8.9, 1.8]$}

\newcommand{\Mwipf}{0.22}
\newcommand{\Mwgaussb}{0.26}
\newcommand{\Mbn}{12}
\newcommand{\Mbind}{2.4}
\newcommand{\Mbgauss}{0.7}
\newcommand{\Mbipf}{0.78}
\newcommand{\Mbgaussb}{0.73}
\newcommand{\NFwgauss}{0.32}
\newcommand{\NFwipf}{0.22}
\newcommand{\NFwhgauss}{0.37}
\newcommand{\NFwhipf}{0.31}
\newcommand{\NFbgauss}{0.72}
\newcommand{\NFbipf}{0.57}
\newcommand{\NFbhgauss}{0.79}
\newcommand{\NFbhipf}{0.78}
\newcommand{\NFR}{400}
\newcommand{\Gsign}{19}

\newcommand{\Kvhn}{6}
\newcommand{\Kvhmzero}{0.66}
\newcommand{\Kvhact}{1.21}
\newcommand{\Satn}{84}
\newcommand{\Satnulo}{15}
\newcommand{\Satnumed}{28}
\newcommand{\Satnuhi}{171}
\newcommand{\Satknnu}{165}
\newcommand{\Satexcl}{21}
\newcommand{\Satholm}{6}
\newcommand{\Satbh}{12}
\newcommand{\Satlost}{0}

\title{Clinical risk classes and cancer stage\\ from separately reported components: borrowing dependence\\ from a reference cohort, with bounds and confidence intervals}
\author{Konstantin V. Loginov\\[2pt]\small Independent researcher, Valencia, Spain\\ \small \texttt{kv.loginov13@gmail.com}, ORCID 0000-0001-5399-4545}
\date{\small Preprint, version 2, January 2027}
\begin{document}
\maketitle
\begin{abstract}
\noindent Cancer stage and risk classes are read from a table of two ordinal components, such as tumour size and nodes. When only their separate distributions are reported, the class distribution is computed assuming independence or borrowing dependence from a reference cohort. If the target population shares the reference copula, the compatible class shares form an interval whose ends solve two linear programs; we widen it for a bounded copula mismatch and give confidence intervals. Borrowing reduced the mean absolute error of class shares from \Mbind{} to \Mbgauss{} percentage points for breast cancer stage, 0.7 to 0.3 for kidney risk and 7.9 to 0.2 for obesity risk. It failed between countries for child growth; copula corrections failed for prostate Gleason patterns. Bounds from the margins alone flagged three of \Npubntab{} published breast cancer tables. For a trial reported elsewhere with 8\% stage III, size and node counts imply 39--47\% under seventh-edition rules; borrowing gave about 42\%, and patient-level data of one arm, obtained afterwards, 41.5\%. A conservative test detected an error of independence in \Gguar{} of \Nbdtests{} comparisons and in none after multiplicity adjustment. Borrowed estimates should be reported with both intervals and a sensitivity analysis.
\end{abstract}


\section{Introduction}\label{sec:intro}

Stage at diagnosis and classes of clinical risk are basic quantities of cancer registration, health surveys and burden-of-disease studies. Many of them are not measured directly but read from a table of two ordinal components: the anatomic stage of a non-metastatic breast cancer from tumour size and involved nodes,\citep{Edge2010} the risk class of chronic kidney disease from filtration rate and albuminuria,\citep{KDIGO2013} the obesity risk class from body mass index and waist circumference,\citep{NHLBI1998} and the blood pressure category from systolic and diastolic pressure.\citep{Whelton2018} The distribution of the class in a population depends on the joint distribution of its two components. What is available is often less: the distribution of each component on its own.

This happens in several ways. Published articles and registry reports tabulate T and N separately; survey reports give the prevalence of two conditions but not of their combination; and stage itself is often missing from registries. In a German registry T, N and M were all known for 80\% of breast cancers but only 30\% of melanomas,\citep{Eisemann2011} and in the Nordic registries the stage distribution depends on what is assumed about unknown components.\citep{Engholm2023} When individual records are at hand, multiple imputation is the natural tool.\citep{Eisemann2011} We consider the harder case in which the analyst has only the two margins of the target population. The same task arises in evidence synthesis: in population-adjusted indirect comparisons the joint distribution of patient characteristics in a trial known only from its publication is rebuilt from the reported margins, with correlations taken from another study through a Gaussian copula,\citep{Phillippo2020} although these correlations may not be a perfect proxy.\citep{WangBansal2023}

In all these settings the analyst either treats the components as independent or borrows their dependence from a reference cohort in which both were recorded. Either choice returns one number. Neither says how wrong the number can be, whether the reference really determines it, or whether the samples are large enough to tell.

\emph{Related methods.} Combining data sets that share no unit is the subject of statistical matching, whose uncertainty analysis starts from the Fr\'echet bounds and narrows them by logical constraints, also for ordered categories and complex surveys.\citep{DOrazio2006,ContiMarella2013,ContiMarella2016} Bounds for the cells of a table given its margins are used in disclosure control,\citep{DobraFienberg2000} raking adjusts a sample table to the margins of another population,\citep{DemingStephan1940,LittleWu1991} and indirect standardisation has been extended to a population known by its margins only.\citep{Wang2019} Econometrics treats data combination as partial identification: the data restrict the quantity of interest to a set.\citep{CrossManski2002,RidderMoffitt2007,FanShermanShum2014} In medical statistics copulas usually describe dependence estimated from joint data, for example between nodal and distant spread of breast cancer;\citep{Gasparini2022} where the copula cannot be estimated, as under dependent censoring, it is assumed and varied in a sensitivity analysis.\citep{Emura2024} In our problem the target says nothing about the dependence and an external cohort supplies it. The reference table, however, fixes the copula only at its own category boundaries, so it narrows the class distribution of the target to a range, and this range can be computed. In the language of statistical matching, the constraint that narrows the Fr\'echet bounds is not a logical rule but the copula of the reference table.

\emph{This paper.} We answer three questions about a class share computed from two margins and a reference cohort. What does the reference determine? If the target shares the copula of the reference, the compatible values form an interval whose ends solve two linear programs. What do the samples confirm? We give confidence intervals for this interval and for the error of the independence computation, for cohorts and for complex surveys. How much depends on the assumption of a shared copula? We widen the interval for a bounded mismatch and report the mismatch at which a conclusion fails. The linear programs are a finite case of known results on copulas with prescribed values,\citep{Carley2002,GenestNeslehova2007,HoferIaco2014,Omladic2026} and the confidence intervals are standard delta and Scheff\'e constructions. Four things are new (Supplemental Table~\ref{tab:novelty} separates known from new): (i) the use of the reference copula as the constraint that narrows the Fr\'echet bounds, with a bound on the width of the resulting interval, where statistical matching uses logical constraints; (ii) a sensitivity analysis for a bounded copula mismatch with exact breakdown values, where partial identification usually reports the identified set only; (iii) a bound for the error of the independence computation at given margins under a Gaussian latent model; and (iv) an evaluation on 49 pairs of cohorts and surveys in which the joint distribution of the target is known, so that what the margins gave can be compared with it. We include two settings in which borrowing fails, a check of published tables that needs no reference, and an application to two trials whose stage distribution was not published, one of which could afterwards be checked against patient-level data.

Section~\ref{sec:example} introduces a breast cancer example that runs through the paper. Section~\ref{sec:methods} describes the methods and ends with a workflow for applied use (Table~\ref{tab:workflow}). Sections~\ref{sec:data} and~\ref{sec:results} present the evaluation, in which the truth is known, and Section~\ref{sec:app} applies the workflow to two trials in which it was not known when the estimates were made. Proofs and technical conditions are in the appendices.

\section{Motivating example: stage III breast cancer from separate T and N}\label{sec:example}

Table~\ref{tab:example} shows tumour size and nodal status for the node-positive patients of two cohorts: the German Breast Cancer Study Group trial\citep{Schumacher1994} (GBSG, 686 patients) and the Rotterdam tumour bank\citep{RoystonAltman2013} (1546 patients). Under the seventh edition of the AJCC manual a node-positive tumour of size T1--T3 without distant metastasis is stage III if it is larger than 50~mm or if at least four nodes are involved (the shaded cells). In Rotterdam this is \Nexact\% of the patients.

\begin{table}[t]\centering\small
\caption{Motivating example. Patients by tumour size and number of involved nodes in the reference cohort (GBSG) and the target cohort (Rotterdam, node-positive). Shaded: stage III. The analyst is assumed to see the whole GBSG table but only the totals of the Rotterdam table (bold).}\label{tab:example}
\begin{tabular}{lrrrrcrrrr}\toprule
& \multicolumn{4}{c}{Reference: GBSG} && \multicolumn{4}{c}{Target: Rotterdam} \\ \cmidrule{2-5}\cmidrule{7-10}
Tumour size & 1--3 & 4--9 & $\ge10$ & Total && 1--3 & 4--9 & $\ge10$ & Total \\ \midrule
$\le20$ mm (T1) & 118 & \sh{51} & \sh{11} & 180 && 331 & \sh{131} & \sh{39} & \textbf{501} \\
21--50 mm (T2) & 246 & \sh{136} & \sh{71} & 453 && 362 & \sh{284} & \sh{137} & \textbf{783} \\
$>50$ mm (T3) & \sh{12} & \sh{20} & \sh{21} & 53 && \sh{71} & \sh{100} & \sh{91} & \textbf{262} \\ \midrule
Total & 376 & 207 & 103 & 686 && \textbf{764} & \textbf{515} & \textbf{267} & \textbf{1546} \\
\bottomrule\end{tabular}\end{table}

Suppose now that Rotterdam had published only the totals of its table, as many articles do. Table~\ref{tab:exresults} lists what can be said about the share of stage III. Treating size and nodes as independent gives \Nexind\%, which is 3.8 percentage points (pp) too high: large tumours tend to have more involved nodes, so the two routes to stage III overlap more often than under independence. Borrowing the dependence from GBSG gives \Nexgauss\% with a Gaussian copula and \Nexipf\% with iterative proportional fitting, both close to the truth.

In practice the truth is unknown, and the question is how much of this correction can be defended. The Rotterdam totals alone allow any value from 50.6\% to 67.5\%. If Rotterdam shares the copula of GBSG, the GBSG table narrows this range to 50.6--61.6\%, and GBSG on its recorded scale of millimetres and nodes to 53.8--56.4\%. The last interval is narrower because millimetres and node counts fix the copula of the reference at many more points than three categories do. The independence value lies outside it, so, taken at face value, the reference determines that independence overstates the share. The samples do not confirm it. The 95\% confidence interval for the identification interval on the published categories runs from 48.1\% to 66.3\%, and the confidence interval for the error of the independence computation includes zero. At face value, a copula mismatch of \Nexbd{} at the category boundaries would be needed to bring the independence value back into the finer interval, twice the largest mismatch we observed between cohorts (\Ndobsfinemax). Once sampling error is counted there is no conclusion left to overturn. The defensible statement is that the share is about 56\%, and between 48\% and 66\% with 95\% confidence if the copula is shared. A single corrected number hides all this.

\begin{table}[t]\centering\small
\caption{Share of stage III in Rotterdam (\%) computed from its two margins and the GBSG table. CI: confidence interval.}\label{tab:exresults}
\begin{tabular}{lll}\toprule
Quantity & Uses & Value \\ \midrule
Independence computation & margins & \Nexind \\
Gaussian copula with the GBSG correlation & margins, reference & \Nexgauss \\
Iterative proportional fitting & margins, reference & \Nexipf \\ \midrule
Fr\'echet bounds (any dependence) & margins & [50.6, 67.5] \\
Identification interval, published categories & margins, reference & \Nexlp \\
\quad its 95\% CI (delta) & and sample sizes & [48.1, 66.3] \\
Identification interval, recorded scale of GBSG & margins, reference & \Nexlpfine \\ \midrule
Error of the independence computation, 95\% CI$^a$ & and sample sizes & [$-11.5$, 7.8] pp \\ \midrule
Actual share (hidden from the analyst) & joint table & \Nexact \\
\bottomrule\end{tabular}

\smallskip\parbox{0.86\textwidth}{\footnotesize $^a$ Main procedure of Section~\ref{sec:inference}, published categories; actual error $-3.8$ pp.}\end{table}

\section{Methods}\label{sec:methods}

\subsection{Setting}\label{sec:setting}

Let $X\in\{1,\dots,r\}$ and $Y\in\{1,\dots,c\}$ be the two ordinal components and let $g(i,j)$ be the entry of the class table for grades $i$ and $j$. When $g$ is the indicator of a class or of a set of classes, $\E g(X,Y)$ is its share; when $g$ is a score, it is a mean score. In the example, $g=1$ in the shaded cells and 0 elsewhere. Let $u_i=\Prob(X\le i)$ and $v_j=\Prob(Y\le j)$ be the cumulative margins of the target. We describe the dependence by a copula $C$, so that $\Prob(X\le i,Y\le j)=C(u_i,v_j)$; one may think of $X$ and $Y$ as continuous measurements cut at category boundaries, which for tumour size, filtration rate or blood pressure is literally the case. For discrete margins only the values of $C$ at the boundaries matter.\citep{GenestNeslehova2007,Geenens2020}

Write $\E_\Pi$ for the expectation under independence. The error of the independence computation is
\begin{equation}\label{eq:identity}
B=\E_C\,g(X,Y)-\E_\Pi\,g(X,Y)=\sum_{i,j}\Delta_{ij}\,\bigl[C(u_i,v_j)-u_iv_j\bigr],
\end{equation}
where $\Delta_{ij}=g(i,j)-g(i+1,j)-g(i,j+1)+g(i+1,j+1)$ is the interaction contrast of four neighbouring cells. This is a discrete form of Hoeffding's covariance identity (Appendix~\ref{app:proofs}). It separates two sources of error. If the table is additive, all $\Delta_{ij}$ vanish and the dependence is irrelevant. Otherwise the error is a weighted sum of departures from independence at the category boundaries. If all $\Delta_{ij}$ have one sign and the dependence is positive at every category boundary, $C(u_i,v_j)\ge u_iv_j$, the sign of the error is known in advance. For stage III in the example the contrasts are zero or negative, so independence overstates the share.

\subsection{How large can the error of independence be?}\label{sec:guarantees}

Before any reference table is used, \eqref{eq:identity} gives guarantees. Let $V(g)=\sum_{i,j}|\Delta_{ij}|$ and let $\varepsilon(C)$ be the largest value of $|C(u,v)-uv|$. The error is at most $V(g)\,\varepsilon(C)$ for every pair of margins; for a Gaussian copula with correlation $\lambda$, $\varepsilon(C)=\arcsin|\lambda|/(2\pi)$. This worst case over all margins has been studied by Loginov.\citep{Loginov2026} When the target margins are known, a sharper bound holds under the Gaussian model (Theorem~\ref{thm:gauss} in Supplemental Section~S9). Both need only an upper limit for $|\lambda|$, for example from a published correlation, and the second also the target margins, so they are available when no reference table exists.

\subsection{Point estimates with borrowed dependence}\label{sec:point}

We compare four ways of carrying the dependence of the reference to the target margins. The \emph{Gaussian copula} uses the polychoric correlation of the reference table.\citep{Olsson1979} \emph{Iterative proportional fitting} (IPF) rescales the reference table to the target margins;\citep{DemingStephan1940} it preserves odds ratios rather than the copula.\citep{Mosteller1968,Geenens2020} The \emph{checkerboard copula} of the reference table (copula-based joint fitting, CBJF) spreads the mass of every reference cell evenly.\citep{Jeong2016} With individual reference data on continuous components one can also cut the reference at its own quantiles of orders $u_i$ and $v_j$ (\emph{re-cutting}; Appendix~\ref{app:proofs}, Proposition~\ref{prop:recut}).

\subsection{What the reference determines: the identification interval}\label{sec:interval}

The boundaries of the target categories usually fall at other quantiles than those of the reference: 32\% of the Rotterdam tumours are T1, against 26\% in GBSG. The reference table fixes the copula at its own boundaries and leaves it free in between. The transfer assumption, that the target shares the copula of the reference, therefore identifies the class share only up to the choice of a copula that reproduces the reference table. Let $\mathcal C$ be the set of these copulas.

\begin{theorem}\label{thm:interval}
\begin{enumerate}
\item[(a)] The values of $\E_Cg$ at the target margins over $C\in\mathcal C$ form an interval $[E_{\mathrm{lo}},E_{\mathrm{hi}}]$. Its ends are the values of two linear programs on the common refinement of the reference and target grids: the variables are the masses of the refined cells, the constraints are uniform margins and the reference cell probabilities, and the objective is $\E g$.
\item[(b)] If every target boundary is a reference boundary, the interval is a point. Replacing the reference table by a finer one that aggregates to it can only shrink the interval.
\item[(c)] With $d(t)$ the distance from $t$ to the nearest reference boundary on the same axis ($0$ and $1$ included),
\[
E_{\mathrm{hi}}-E_{\mathrm{lo}}\le\sum_{i,j}|\Delta_{ij}|\,\{d(u_i)+d(v_j)\}\le V(g)\Bigl\{\max_i d(u_i)+\max_j d(v_j)\Bigr\}.
\]
\item[(d)] If all $\Delta_{ij}$ have the same sign, the ends have a closed form, given by the largest and smallest extensions of the reference subcopula.\citep{Carley2002,GenestNeslehova2007}
\end{enumerate}
\end{theorem}

Parts (a) and (d) are finite forms of bounds for copulas with prescribed values\citep{Carley2002,Tankov2011,LuxPapapantoleon2017,Bartl2022} and of linear programs for integrals against copulas;\citep{HoferIaco2014,Omladic2026} related identified sets occur for latent correlations\citep{MossGronneberg2023} and in econometrics.\citep{Torgovitsky2019} Part (c) has a practical reading: the interval is narrow when the reference is recorded finely, in millimetres and numbers of nodes rather than in T and N categories. The programs are small (at most \Nlpdatamax{} variables in our data) and are solved in a fraction of a second; we certified every end in exact rational arithmetic (Appendix~\ref{app:cert}). The checkerboard copula belongs to $\mathcal C$, so its estimate always lies in the interval;\citep{Lin2025} the IPF estimate need not.

The interval should be compared with the Fr\'echet bounds, the range of $\E g$ over all joint distributions with the target margins. These need no reference and no assumption. They also provide a check of published tables: a published share outside its Fr\'echet bounds cannot come from the published margins under the stated class table.

\subsection{Sensitivity to the shared-copula assumption}\label{sec:sensmethod}

The transfer assumption cannot be tested without joint data from the target. We therefore ask how much it may fail.

\begin{proposition}\label{prop:sens}
If the target copula differs from some $C\in\mathcal C$ by at most $\delta$ at all target boundaries, then the target value lies in $[E_{\mathrm{lo}}-V(g)\delta,\,E_{\mathrm{hi}}+V(g)\delta]$.
\end{proposition}

For orientation, $\delta=0.01$ corresponds to Gaussian copulas whose values of $\arcsin\lambda$ differ by \Nsengauss. The \emph{breakdown value} $\delta^\dagger$ of a conclusion, such as ``independence overstates the share'', is the smallest $\delta$ at which it fails; it follows from Proposition~\ref{prop:sens} or, exactly, from one more linear program. We write $\delta^\dagger_{\mathrm{CI}}$ when the conclusion is drawn from a confidence interval. A breakdown value is informative only against mismatches that occur in practice. These can be measured: for two cohorts with known joint tables, the smallest $\delta$ that reconciles them is again the value of a linear program.

\subsection{What the samples confirm: confidence intervals}\label{sec:inference}

The reference table and the target margins are estimates. By duality, each end of the identification interval equals a weighted sum of the reference cell probabilities and the target category shares, with weights supplied by the solver (Appendix~\ref{app:proofs}, Proposition~\ref{prop:dual}). The weights give a standard error. Because the two target margins come from the same patients but their joint table is unknown, the target part of the variance is bounded by its largest possible value. For surveys the variances are obtained by linearisation over primary sampling units within strata, with $\nu$ design degrees of freedom (primary sampling units minus strata).

The \emph{delta interval} adds the usual multiple of the standard error to each end. It is too short when the optimal weights are unstable, that is, when reference and target boundaries nearly coincide or when the share rests on sparse cells. The \emph{Scheff\'e interval} replaces the normal quantile by one that covers all possible weights at once, $(\chi^2_{d;0.95})^{1/2}$ with $d$ the number of free parameters. It is wider, and valid whatever the ordering of the boundaries (Proposition~\ref{prop:ci}). For surveys we use a larger quantile that allows for the small number of sampling units. It is derived under a Wishart approximation of the design covariance\citep{KornGraubard1990} and is not an exact finite-sample guarantee; it does not exist when a table has more free parameters than $\nu$. The Fr\'echet bounds are computed from estimated margins, and cutting a confidence interval at them would lower its level; we do not do it for any interval called a confidence interval.

The \emph{error of the independence computation} is assessed by a confidence interval for its own identified set, $[E_{\mathrm{lo}}-m_0,E_{\mathrm{hi}}-m_0]$ with $m_0$ the independence value, because $m_0$ is estimated from the same margins. If the copula is shared and this interval excludes zero, the independence computation is wrong for this share; this is not a test of whether the two components are dependent.

The number of conclusions depends on the procedure, so we base them on one whose level does not depend on a choice made from the data. This \emph{main procedure} is the Scheff\'e interval for every comparison, with the Wishart-based quantile for surveys, no conclusion where that quantile does not exist, and Holm adjustment over all comparisons. It is conservative and has little power; less conservative methods for values of linear programs exist\citep{FangSantos2019,HongLi2018,KaidoMolinariStoye2019,FangSantosShaikhTorgovitsky2023} and were not implemented. A procedure that chooses the interval from the margins and cell counts, with only an approximate level, serves as a sensitivity analysis. Holm adjustment concerns the claims of this paper as a whole and is valid although the shares and the index of one transfer are linearly related; a user with one target needs only the interval for that target. Quantiles and technical conditions are in Appendix~\ref{app:proofs} and Supplemental Section~S6.

\subsection{A workflow for applied use}\label{sec:workflow}

Table~\ref{tab:workflow} summarises the steps we recommend and applies them to the example; the evaluation below is the evidence for them. Step~5 separates two aims. To describe the uncertainty of a share, we use the delta interval, which covered the identification interval in at least \Ncovdeltalo\% of simulated samples, and the wider Scheff\'e interval where the delta interval is known to be too short: when a cell that carries weight has fewer than about ten expected observations, or when a reference and a target boundary differ by less than two standard errors (in the second case the sensitivity analysis of Supplemental Section~S6 uses a narrower Bonferroni interval; the workflow keeps the Scheff\'e interval for simplicity). On a fine grid the delta interval is only descriptive. For surveys the quantiles use the $\nu$ design degrees of freedom, and no claim is made if a table has more than $\nu$ free parameters. To claim that the independence computation is wrong, we ask for the Scheff\'e interval, which is the main procedure of this paper. Functions for all steps are in the code archive.

\begin{table}[p]\centering\small
\caption{Workflow for a class distribution when only the two components are reported, with the example of Section~\ref{sec:example} (share of stage III in Rotterdam, reference GBSG).}\label{tab:workflow}
\begin{tabular}{>{\raggedright\arraybackslash}p{0.15\textwidth}p{0.53\textwidth}>{\raggedright\arraybackslash}p{0.24\textwidth}}\toprule
Step & What to do & Example \\ \midrule
1. Check the margins & The two margins must describe the same population and patients. If a class share is also published, compare it with the Fr\'echet bounds of the published margins. A share outside them points to a different staging edition or rule, a different denominator or a coding problem. & Bounds 50.6--67.5\% \\ \addlinespace
2. Choose the reference & Same edition and coding of the classification; recorded as finely as possible; matched to the target on factors that modify the dependence (age, sex, clinical setting). With several candidates, use all and take the hull of the intervals. & GBSG: node-positive, same T and N categories, size in mm \\ \addlinespace
3. Point estimate & Two models, neither implied by the data. Gaussian copula: the latent correlation carries over; plausible for cut-offs of continuous, monotonically related measurements. IPF: the odds ratios of the reference table carry over. Choose on subject-matter grounds; report the other as a sensitivity analysis. & 55.8\% (Gaussian), 54.0\% (IPF); independence 59.0\% \\ \addlinespace
4. Identification interval & Solve the two linear programs, with the reference on its recorded scale if available. A wide interval means that the reference does not determine the share. & 50.6--61.6\% (categories), 53.8--56.4\% (recorded scale) \\ \addlinespace
5. Confidence interval & \emph{To describe uncertainty:} delta interval on the published categories; the wider Scheff\'e interval if cells are sparse or boundaries nearly coincide (rule in Section~\ref{sec:workflow}). \emph{To claim an error of independence:} Scheff\'e interval for that error. An interval wider than the Fr\'echet bounds means that the samples add nothing to them. Surveys: the intervals are approximate (Section~\ref{sec:sim}); with more free parameters in a table than design degrees of freedom no Scheff\'e interval exists: report the identification interval and make no claim. & Share: 48.1--66.3\%. Error of independence: $-11.5$ to 7.8 pp, no claim \\ \addlinespace
6. Sensitivity & For any conclusion, report $\delta^\dagger_{\mathrm{CI}}$, the smallest copula mismatch that would overturn it, and compare it with mismatches measured between populations like those at hand; those in Supplemental Table~\ref{tab:deltaobs} are examples, not defaults. & No conclusion to test ($\delta^\dagger_{\mathrm{CI}}=0$) \\ \addlinespace
7. Report & Borrowed estimate, identification interval, confidence interval, $\delta^\dagger_{\mathrm{CI}}$, the independence value for comparison, and the reference used. & 55.8\% (50.6--61.6\%; CI 48.1--66.3\%), GBSG \\
\bottomrule\end{tabular}\end{table}

\section{Evaluation: data and design}\label{sec:data}

The methods are evaluated where the truth can be seen. In each \emph{transfer} one cohort or survey serves as the reference and another as the target; the target contributes only its two margins, and its joint table is used afterwards to obtain the actual share. The actual share is itself a sample estimate.

\emph{Main set} (20 ordered pairs; Table~\ref{tab:data}). Breast cancer: Rotterdam,\citep{RoystonAltman2013} GBSG\citep{Schumacher1994} and METABRIC,\citep{Curtis2012,Pereira2016} with the anatomic stage reconstructed from tumour size and number of nodes (T1--T3, M0 assumed). Kidney risk: seven cycles of the US National Health and Nutrition Examination Survey (NHANES, 2007--08 to 2021--23) with the KDIGO risk table applied to a single visit, so that the classes are not diagnoses.\citep{KDIGO2013,KDIGO2024} Obesity risk: the same cycles, adults with a body mass index of at least 25.\citep{NHLBI1998} Negative control: the primary and secondary Gleason patterns of three prostate cancer cohorts.\citep{TCGA2015,Taylor2010,Hieronymus2014} They are two readings of one tumour, their dependence is not monotone, and none of the five copula families we tried fits.

\emph{Further transfers} (29 pairs). Breast cancer between TCGA\citep{TCGA2012,Liu2018} and the European and Canadian cohorts; gastric cancer between TCGA and Hong Kong;\citep{TCGA2014,Wang2014} kidney risk, obesity and blood pressure\citep{Whelton2018} between NHANES and its Korean counterpart KNHANES;\citep{Kweon2014} blood pressure between NHANES cycles; and transfers between age groups and between sexes, where the dependence may differ.

\emph{Child growth surveys.} \WNtransfers{} transfers of the joint prevalence of wasting and stunting between \WNsurveys{} Demographic and Health Surveys of \WNcountries{} countries,\citep{DHSGuide2023,WHO2006} a combination with a high risk of death that survey reports publish only through its two margins.\citep{Khara2018} Its dependence is weak and changes between populations.

\emph{Published tables.} \Npubntab{} tables of breast cancer patients from open-access articles that report T, N and stage counts, found in Europe PMC by fixed rules (Supplemental Section~S1). Here the dependence is borrowed from TCGA.

\TabData

For every transfer we evaluate a mean class index and two or three class shares. This gives 68 comparisons in the main set and \Nallxtests{} in the further transfers; without the negative control, \Nbdtests{} comparisons in 47 transfers. Uncertainty of the point estimates is assessed by bootstrap, over primary sampling units for surveys.\citep{RaoWu1988} Coding rules, lists of pairs and computational details are in Supplemental Section~S4. Generative AI was used in this work as declared on the title page (literature search, code, typesetting of derivations, drafting and editing of the text).

\section{Results}\label{sec:results}

\subsection{Breast cancer stage}\label{sec:breast}

Within single cohorts the independence computation overstates the share of stage III among node-positive patients by 1.9--3.8~pp (Table~\ref{tab:data}), as the sign rule of Section~\ref{sec:setting} predicts. For stage IIB or higher the interaction contrasts have both signs and so does the error ($-2.7$~pp in Rotterdam, $+0.4$~pp in METABRIC). Borrowing the dependence from another cohort reduced the mean absolute error of the \Mbn{} shares of the main set from \Mbind{} to \Mbgauss{}~pp with the Gaussian copula (Table~\ref{tab:accuracy}; mean class indices in Supplemental Table~\ref{tab:accindex}). In all \Ntaskbreastn{} breast cancer comparisons, including those with TCGA, the actual value lay inside the identification interval on the published categories; on the recorded scale, where the intervals are much narrower, it was missed by 0.6 and 0.8~pp between METABRIC and GBSG, and by 0.006 units of the stage index between METABRIC and Rotterdam. None of them gave a confidence interval for the error of independence that excluded zero (Table~\ref{tab:confirm}): with cohorts of this size the sampling error is as large as the correction.

\emph{Published tables.} The Fr\'echet bounds flagged \Npubincons{} of the \Npubntests{} published shares of stages I and III, in three of the \Npubntab{} tables. The stage counts of these tables cannot follow from their own T and N counts under seventh-edition anatomic staging; two may follow the prognostic stage groups of the eighth edition (Supplemental Section~S1). The check is elementary, for example stage~I cannot be more frequent than T1, and the tables were selected by a parser, so the proportion flagged is not an estimate for the literature. A flag is a reason to check the staging rule and the registry fields, not evidence of an error. In the \Npubcons{} consistent comparisons the published share always lay inside the identification interval borrowed from TCGA, and borrowing reduced the mean absolute error for stage III from \Npubiiiind{} to \Npubiiigauss{}~pp. The gain in certainty was modest. For stage III the identification interval had a median width of \FpubIIIlp{}~pp against \FpubIIIfr{}~pp for the Fr\'echet bounds, but its confidence interval, based on \Npubrefn{} reference patients, was wider than the bounds (\FpubIIIci{}~pp; \FpubIIIint{}~pp when cut at the bounds, a descriptive figure).

\subsection{Kidney risk, obesity, blood pressure and gastric cancer}\label{sec:otherres}

For obesity the independence computation overstates the share at high or higher risk by about 10~pp. For kidney risk it understates the share at very high risk by about half (\Kvhmzero\% computed, \Kvhact\% actual, averaged over the \Kvhn{} NHANES cycles that serve as targets).

\begin{figure}[t]\centering
\includegraphics[width=\textwidth]{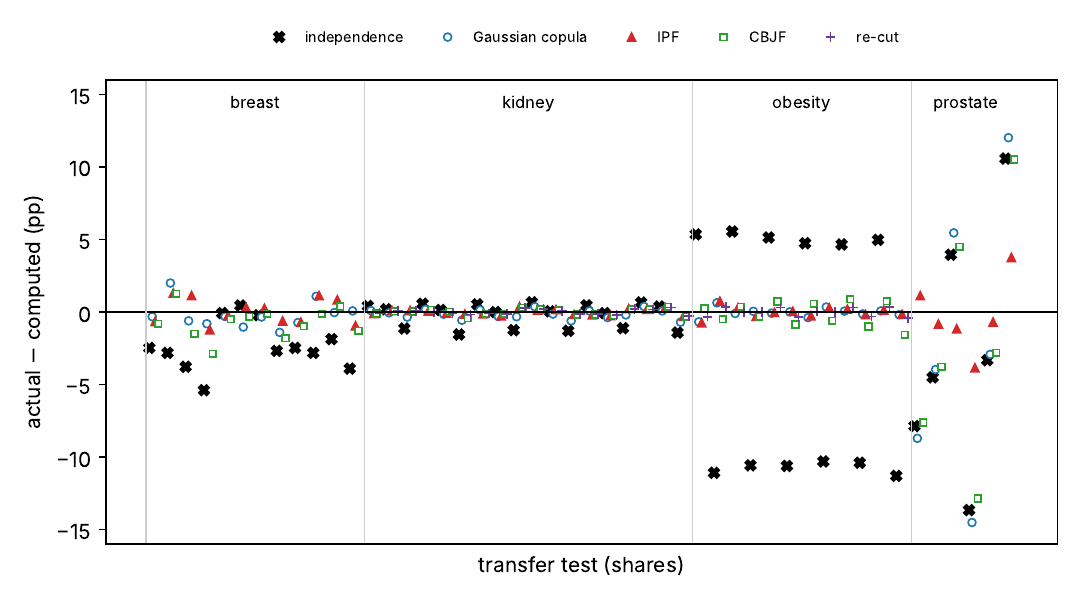}
\caption{Error of the computed class share (actual minus computed, percentage points) in each comparison of the main set, by method. IPF: iterative proportional fitting; CBJF: checkerboard copula; re-cut: reference data cut at the target quantiles.}\label{fig:errors}
\end{figure}

Over the \Nnshares{} shares of the main set outside the negative control, borrowing reduced the mean absolute error from \Nmaeind{}~pp to \Nmaegauss{}~pp with the Gaussian copula, \Nmaeipf{}~pp with IPF and \Nmaecbjf{}~pp with the checkerboard copula (Table~\ref{tab:accuracy}, Figure~\ref{fig:errors}). These means are descriptive, since the comparisons share cohorts, and obesity dominates them: it accounts for 70\% of the total error under independence. Without it the reduction is from 1.36 to 0.46~pp with the Gaussian copula. Body mass index and waist circumference are so strongly related (polychoric correlation 0.80--0.84) that independence is a weak comparator; in some cycles no examined adult with an index of 35 or more had a waist below the cut-off, and the mean class index then lies exactly on its Fr\'echet bound. Where such a cell is known to be empty, this can be imposed directly as a logical constraint, without a reference. To see how much of the remaining error is due to sampling alone, we replaced reference and target by two independent resamples of the target data, so that the copula is shared exactly. The errors were then \NFwgauss{}~pp (Gaussian) and \NFwipf{}~pp (IPF) for kidney and obesity shares, no smaller than the errors actually made between NHANES cycles (\Mwgaussb{} and \Mwipf{}~pp). For breast cancer the floor was \NFbgauss{} and \NFbipf{}~pp, against actual errors of \Mbgaussb{} and \Mbipf{}~pp. Within one population the borrowed estimates are thus as accurate as the sample sizes permit; between the breast cancer cohorts this holds for the Gaussian copula but not for IPF.

\TabAccuracy

Between countries the actual value lay inside the identification interval in all \Nxntests{} comparisons. The gain was largest for obesity between the United States and Korea, where independence erred by \Nxobind{}~pp on average and the Gaussian copula by \Nxobgauss{}~pp. For gastric cancer, with 82 patients in one cohort, neither the Gaussian copula nor IPF improved on independence (\Nxgagauss{} and \Nxgaipf{} against \Nxgaind{}~pp).

\subsection{What the samples confirm}\label{sec:allres}

Table~\ref{tab:confirm} contrasts what the reference determines with what the samples confirm. The identification interval contained the actual value in 152 of \Nbdtests{} comparisons, and its confidence interval in all of them. The actual value is itself a sample estimate, so these counts describe agreement between two sample quantities; they are not coverage, which is assessed by simulation (Section~\ref{sec:sim}). The agreement is not trivial: the range between the reference's own share and the independence value, a naive alternative, contained the actual share in 58 of 111 cases against 100 for the interval, and was wider (Supplemental Section~S8). The interval excluded the independence value in \Nbdlp{} comparisons, a count that ignores sampling error. With the main procedure the confidence interval for the error of independence excluded zero in \Gguar{} comparisons, in three transfers, all for obesity or blood pressure with an NHANES target, and in none after Holm adjustment. The smallest p-value was 0.003, so none would remain with a single comparison per transfer either. Supplemental Table~\ref{tab:procs} gives the counts of the less conservative procedures.

\begin{table}[t]\centering\small
\caption{What the reference determines and what the samples confirm, by classification: the 47 transfers outside the negative control. MAE: mean absolute error of the class shares (percentage points) under independence and with the Gaussian copula; the other columns count comparisons (shares and mean indices). The MAE of breast cancer, kidney risk and obesity differs from Table~\ref{tab:accuracy} because all transfers are included. Main procedure: comparisons in which its interval exists, and in which it excludes a zero error of independence before Holm adjustment; none remains after adjustment. An existing interval can be uninformative: in four of the eight kidney comparisons the table has as many free parameters as the survey has design degrees of freedom, and the interval is wider than the range of possible errors.}\label{tab:confirm}
\resizebox{\textwidth}{!}{\begin{tabular}{lrrrrrrr}\toprule
& \multicolumn{2}{c}{MAE} & & \multicolumn{2}{c}{Identification interval} & \multicolumn{2}{c}{Main procedure} \\ \cmidrule(lr){2-3}\cmidrule(lr){5-6}\cmidrule(lr){7-8}
Classification & indep. & Gaussian & Comparisons & contains actual & excludes indep. & exists & excludes 0 \\ \midrule
Breast cancer stage & 1.72 & 0.63 & 30 & 30 & 5 & 30 & 0 \\
Kidney risk & 0.65 & 0.33 & 48 & 36 & 31 & 8 & 0 \\
Obesity risk & 7.72 & 0.18 & 36 & 36 & 21 & 36 & 4 \\
Blood pressure & 6.04 & 1.03 & 44 & 42 & 35 & 28 & 1 \\
Gastric cancer stage & 1.92 & 1.91 & 8 & 8 & 0 & 8 & 0 \\ \midrule
All & & & 166 & 152 & 92 & 110 & 5 \\
\bottomrule\end{tabular}}\end{table}

The count of \Gguar{} reflects the procedure as much as the data. The main procedure does not exist in \Gndgenu{} survey comparisons, and in simulations with a non-zero error it detected the error in a median of only \Rsqpowblock\% of replications. In \Rfqn{} survey comparisons the identified error was \Rfqzlo--\Rfqzhi{} standard errors from zero, against a critical value of at most \Rsqcmax{} in simulated designs with the same margins (Supplemental Table~\ref{tab:finite}). For obesity and blood pressure the evidence against independence is therefore stronger than the count suggests, but it rests on simulation and not on a theorem. For cancer stage no procedure detected an error, not even the pointwise delta interval: with these cohorts the sampling error is too large.

\begin{figure}[t]\centering
\includegraphics[width=\textwidth]{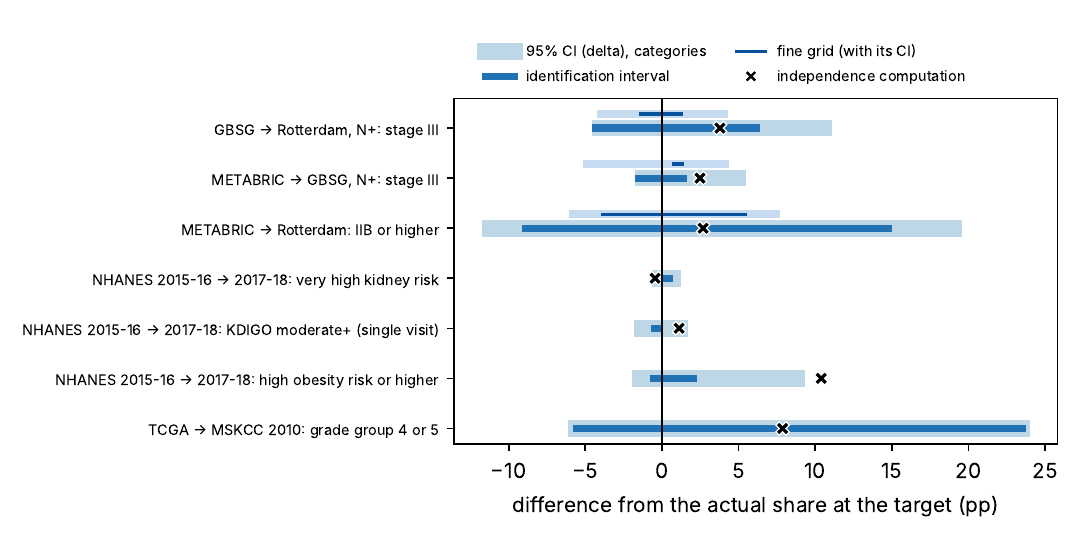}
\caption{Identification intervals and their 95\% delta confidence intervals for seven transfers, as differences from the actual share at the target. Positive values are too high, the opposite sign to Figure~\ref{fig:errors}. Thick dark bars: published categories; thin bars above them: reference on its recorded scale, where the confidence intervals are pointwise and only descriptive; pale bars: confidence intervals; crosses: independence computation.}\label{fig:intervals}
\end{figure}

The same holds for the width of the intervals. Over the \Frn{} class shares the identification interval had a median \Frlp{} of the width of the Fr\'echet bounds, but its delta confidence interval a median \Frci{}: \Frlargeci{} for references with an effective size above 1000 and \Frsmallci{} for smaller ones. Figure~\ref{fig:intervals} shows seven selected transfers; Supplemental Table~\ref{tab:intervals} gives their numbers.

\subsection{Where borrowing fails, and how large mismatches are}\label{sec:refchoice}

\emph{Non-monotone dependence.} For the Gleason patterns the copula-based corrections did not help (mean absolute error \Nmaeproind{}~pp under independence, \Nmaeprogauss{}~pp Gaussian, \Nmaeprocbjf{}~pp checkerboard). IPF, which transfers odds ratios, reduced the error to \Nmaeproipf{}~pp, though on two pairs of cohorts only, which is too little for a general recommendation. A goodness-of-fit test of the Gaussian copula rejects here, but also for kidney risk and blood pressure, where the correction works well; a rejection is a warning, not a verdict.

\emph{Different populations.} Between age groups and between sexes the identification interval missed the actual value in \the\numexpr\Nsntests-\Nsinlp\relax{} of \Nsntests{} comparisons. A reference of the same age group or sex reduced the misses to 4 (Supplemental Section~S2). Over all \Nsenntests{} comparisons there were \Nsennmiss{} misses, each explained by a copula mismatch of at most \Nsenmax{} at the target boundaries; in the child growth surveys misses needed up to \WNeedCoarseMax. On the fine reference grids the largest mismatch between two breast cancer cohorts was \Ndobsfinemax. Values near 0.01 are a guide within these data, not a default for others.

\emph{Weak and changing dependence.}\label{sec:wast} In the child growth surveys independence erred in both directions, and between countries no transferred dependence improved on it. The interval on the published categories was wider than the error (median \WCoarseWidth{}~pp). With the reference on a fine grid the intervals became narrow, and pointwise confidence intervals then gave \WHolmCross{} significant conclusions between countries after Holm adjustment, all with the wrong sign. When the intervals were widened by a mismatch $\delta$ calibrated on other transfers, none remained (Supplemental Section~\ref{si:wast}). Where the copula is not shared, a narrow interval can be confidently wrong, and step~6 of the workflow is not optional.

\subsection{Coverage in simulation}\label{sec:sim}

In \Nsimdesigns{} designs with the margins of the data and a shared copula, the delta interval covered the identification interval in at least \Ncovdeltalo\% of replications, and the Scheff\'e interval in at least \Ncovscheffelo\%, at about twice the width. The delta interval was weakest for the share at very high kidney risk, which rests on sparse cells (84.0\% under a cluster design). For the error of the independence computation the delta interval covered in at least \Nsecovdelta\% of replications and the Scheff\'e interval in at least \Nsecovsch\%, and the Scheff\'e interval never excluded zero when zero lay in the identified set. This is why the workflow asks for the Scheff\'e interval when cells are sparse (Supplemental Section~S6, Tables~\ref{tab:coverage}--\ref{tab:simerror}).

\section{Application: stage III in two adjuvant trials}\label{sec:app}

In the evaluation the truth was known. Here it is not. GEICAM/2003-10\citep{Martin2015} and BCIRG-005\citep{Eiermann2011} compared docetaxel-containing adjuvant regimens in women with operable, node-positive, HER2-negative breast cancer. Their registry records give tumour size and number of involved nodes separately (Table~\ref{tab:trials}) and no stage. A reader who wants to compare the two populations, or to pool the trials by stage, has to compute it. The trials were found by a search of ClinicalTrials.gov (Supplemental Section~S10).

\begin{table}[t]\centering\small
\caption{Application. Published components of two trials and the class shares computed from them (\%), seventh-edition anatomic staging. References: GBSG, Rotterdam, METABRIC and TCGA, node-positive patients. Ranges and hulls are over these references; the recorded scale (size in millimetres and number of nodes) is available for GBSG and METABRIC only, since Rotterdam and TCGA record size in categories.}\label{tab:trials}
\begin{tabular}{lcc}\toprule
& GEICAM/2003-10 & BCIRG-005 \\ \midrule
Patients$^a$ & 1384 & 3298 \\
T1 / T2 / T3 & 666 / 645 / 73 & 1360 / 1668 / 266 \\
Nodes 1--3 / 4--9 / $\ge10$ $^b$ & 913 / 348 / 123 & 2015 / 918 / 364 \\ \midrule
\multicolumn{3}{l}{\emph{Stage III}} \\
\quad Fr\'echet bounds & 34.0--39.3 & 38.9--47.0 \\
\quad Independence computation & 37.5 & 43.8 \\
\quad Gaussian copula, range & 35.9--36.4 & 41.6--42.3 \\
\quad Identification interval, categories, hull & 34.0--39.3 & 38.9--47.0 \\
\quad Identification interval, recorded scale, hull & 35.2--36.0 & 40.6--42.4 \\ \midrule
\multicolumn{3}{l}{\emph{Stage IIB or higher}} \\
\quad Fr\'echet bounds & 51.9--85.9 & 58.7--97.6 \\
\quad Independence computation & 68.3 & 74.8 \\
\quad Gaussian copula, range & 62.7--64.4 & 69.1--70.9 \\
\quad Identification interval, categories, hull & 53.5--82.8 & 61.2--88.8 \\
\quad Identification interval, recorded scale, hull & 60.5--65.9 & 67.8--72.6 \\
\bottomrule\end{tabular}

\smallskip\parbox{0.8\textwidth}{\footnotesize $^a$ BCIRG-005: four patients with T4 or carcinoma in situ and one without positive nodes are left out, so the two margins refer to 3294 and 3297 patients. In a common set of patients every value in the BCIRG-005 column that does not use a reference would change by at most 0.15~pp. $^b$ BCIRG-005: 4--10 and more than 10.}\end{table}

\emph{Step 1, check.} For BCIRG-005 a stage distribution can be found in a later pooled analysis: 7.9\% stage III among 1564 patients of one arm.\citep{WangW2026} Under seventh-edition rules this is impossible, because 39\% of the patients had at least four involved nodes and are stage III for that reason alone; whichever patients of that arm were left out, the share among the 1564 is at least 35\%. The article does not say how stage was assigned, and its preprint gives 0.2\% for the same 1564 patients.\citep{WangW2025} The figure is close to the share of T3 tumours (8.1\%), which pointed to a staging rule older than the 2003 revision that made the number of involved nodes decisive for stage; in one series of patients that revision raised the number with stage III from 207 to 443.\citep{Woodward2003} The patient-level data described below support this reading. Whatever its origin, the figure cannot be used as a seventh-edition stage distribution.

\emph{Steps 2--4, estimate.} The references are older than the trials and include HER2-positive tumours, so a shared copula is a stronger assumption here than between two survey cycles. The four references nevertheless agree closely, and restricting METABRIC to HER2-negative tumours moved its estimates by less than 1~pp (Supplemental Section~S10). With the Gaussian copula they put stage III at 35.9--36.4\% in GEICAM/2003-10 and 41.6--42.3\% in BCIRG-005, 1--2~pp below the independence computation. For stage IIB or higher the correction is 4--6~pp. On the published categories the references hardly narrow the bounds for stage III; on the recorded scale they determine it to within 2~pp, and the independence value lies outside this hull for both classes in both trials. The difference between the trials in stage III, about 6~pp, is almost the same under every method, since the errors largely cancel.

\emph{Steps 5--6, uncertainty.} Some boundaries of the trials and the references nearly coincide, so the workflow asks for the Scheff\'e interval. Taken over the four references it is no narrower than the Fr\'echet bounds, and it confirms no error of independence. This does not depend on treating the trial patients as a sample: with the published margins taken as exact and only the references as samples, the result was the same (Supplemental Section~S10). At face value, a copula mismatch of 0.014--0.040 would bring the independence value back into the intervals on the recorded scale, more than the largest mismatch between our breast cancer cohorts (\Ndobsfinemax). Once sampling error is counted there is no conclusion left to protect ($\delta^\dagger_{\mathrm{CI}}=0$).

\emph{Step 7, report.} Stage III is about 36\% (bounds 34--39\%) in GEICAM/2003-10 and about 42\% (39--47\%) in BCIRG-005. The bounds use only the published counts and no assumption on dependence, and they already settle the main point: under seventh-edition rules the arm with the published figure of 7.9\% had at least 35\% stage III disease. The point estimates add precision under the assumption of a shared copula, which the published counts cannot test.

\emph{Check against patient-level data.} The estimates above were fixed on 25 December 2026. Two days later we obtained access to the patient-level data of one arm of BCIRG-005 through Project Data Sphere\citep{PDS118} (Supplemental Table~\ref{tab:bcirg}). Of 1647 patients with T1--T3 tumours, 684 (41.5\%; 95\% confidence interval 39.2--43.9\%) were stage III under seventh-edition rules and 1152 (69.9\%) stage IIB or higher. The independence computation from the published margins was too high by 2.3 and 4.8~pp. For stage III its value (43.8\%) lies just inside the confidence interval of the actual share, so this class alone does not separate the two computations; for stage IIB or higher it lies outside (74.8\% against 67.7--72.2\%). The four Gaussian estimates were within 0.8~pp of the actual share for stage III and within 1.0~pp for stage IIB or higher, and both actual shares lay inside the hull of the identification intervals on the recorded scale. With the margins of this arm in place of those of the whole trial the errors were 2.1 and 4.3~pp for independence and at most 0.5 and 1.3~pp for the Gaussian estimates. The data also explain the published figure: the pathological N category was recorded as N1 for 1647 of the 1649 patients, whatever the number of involved nodes, so that stage groups derived from the recorded categories place only T3 tumours in stage III, 131 of 1649 or 7.9\%. This is one arm of one trial; it is a single check and not a validation of the method.

\section{Discussion}\label{sec:discussion}

When only the two components of a stage or risk class are reported, the usual choice is between assuming independence and borrowing the dependence from somewhere. In our evaluation borrowing was the better choice for breast cancer, kidney risk, obesity and blood pressure: it removed most of the error of the independence computation, which was about 2~pp for breast cancer stage, reached 10~pp for obesity and halved the share at very high kidney risk. The gain was largest where the components are most strongly dependent, and for gastric cancer, with a small cohort, there was none. Within one population the remaining error was no larger than sampling alone produces. The borrowed number is still an estimate under an assumption. The identification interval shows what the reference determines, its confidence interval what the samples confirm, and the breakdown value how much rests on the copula.

\emph{Implications for practice.} Three uses seem immediate. For cancer registries and for authors who tabulate T, N and stage, the Fr\'echet bounds are a simple consistency check that needs nothing but the published table. For analysts who reconstruct a class distribution, the workflow of Table~\ref{tab:workflow} replaces a single number by an estimate with a range and a stated assumption; the two trials of Section~\ref{sec:app} show how it can give the stage distribution under a stated edition when only T and N were published, and for one arm of one of them the estimates from the published margins were within 1~pp of the values later found in the patient-level data. For those who plan data collection, part (c) of Theorem~\ref{thm:interval} and Section~\ref{sec:allres} indicate what makes a reference useful: fine recording, a matched population and a large sample. Best of all would be to publish the joint table of the components, which makes the reconstruction unnecessary.

\emph{Relation to other methods.} Multiple imputation uses individual records with some components observed;\citep{Eisemann2011} our setting begins where no such records are available. The two could be combined when a registry has joint data for a subset of its patients, which would then act as the reference. In population-adjusted indirect comparisons the dependence among covariates is borrowed in the same way,\citep{Phillippo2020} and it has been noted that correlations differ when populations differ.\citep{WangBansal2023} Our results concern two ordinal components and a class share, not a treatment effect with many covariates. They suggest, however, that the borrowed dependence deserves its own sensitivity analysis, and \eqref{eq:identity} indicates when it matters: only when the quantity of interest contains an interaction.

\emph{When not to use the method.} The interval should not be relied on when the reference is small, when the dependence is weak relative to the coarseness of the categories, when the target boundaries are far from those of the reference, or when a different dependence is expected and no external data bound the difference. When the components are not cut-offs of monotonically related measurements, a parametric copula is not appropriate.

\emph{Limitations.} The breast cancer stage is reconstructed from size and nodes, without T4 (except in the check of published tables) and without micrometastases; the results concern this reconstructed stage, not full clinical AJCC staging. The kidney classes rest on a single visit. The assumption of a shared copula can fail, as reported for human leukocyte antigens across sub-populations\citep{SchellhasGreen2022} and seen here between age groups and countries. On fine reference grids the confidence intervals are only pointwise, and in the child growth surveys such intervals led to significant conclusions with the wrong sign. The confidence intervals are asymptotic; for surveys the main procedure rests on a Wishart approximation, which is not a finite-sample guarantee and is doubtful with few sampling units per stratum or very unequal weights. It does not exist when a table has more free parameters than the survey has design degrees of freedom, which was the case in \Gndgenu{} of our \Gn{} comparisons; fine tables from surveys with few sampling units are therefore outside its reach. It is also conservative, and a sharper procedure with a guaranteed level would be a useful next step. The mismatches we report describe our cohorts and do not calibrate $\delta$ for a new target. The estimates for the two trials of Section~\ref{sec:app} could be checked against patient-level data for one arm of one trial only. Finally, we treat two components; stage tables with a third (metastasis, grade or biomarkers) lead to larger linear programs of the same kind, which we have not studied.

\emph{Conclusion.} Where a reference from a comparable population exists, recorded under the same classification, a class distribution should be computed from separately reported components with borrowed dependence, and reported, as an estimate under an assumption that the target data cannot test, together with its identification interval, its confidence interval and the breakdown value of any conclusion drawn from it.

\section*{Acknowledgements}
This publication is based on research using information obtained from \url{www.projectdatasphere.org}, which is maintained by Project Data Sphere. Neither Project Data Sphere nor the owner(s) of any information from the web site have contributed to, approved or are in any way responsible for the contents of this publication.

\section*{Declaration of generative AI use}
During the preparation of this work the author used Claude (Anthropic) in order to assist with the literature search, with the implementation of the computer code and the analyses, with the typesetting and presentation of mathematical derivations, and with drafting and editing the text. After using this tool, the author reviewed and edited the content as needed and takes full responsibility for the content of the publication.

\section*{Declaration of conflicting interest}
The author declared no potential conflicts of interest with respect to the research, authorship, and/or publication of this article.

\section*{Funding}
The author received no financial support for the research, authorship, and/or publication of this article.

\section*{Ethical considerations}
The study is a secondary analysis of de-identified data that are publicly available or released to registered researchers under the terms of their providers (KNHANES, the Demographic and Health Surveys). No individual or cluster is identified, and no ethical approval was required.

\section*{Data availability}
All data except KNHANES and the Demographic and Health Surveys are publicly available: the Rotterdam and GBSG data in the R package \texttt{survival}; METABRIC, TCGA-BRCA, TCGA-STAD, the Hong Kong gastric cancer cohort and the Memorial Sloan Kettering prostate cohorts from cBioPortal (\url{https://www.cbioportal.org}); TCGA-PRAD clinical data from the Genomic Data Commons (\url{https://portal.gdc.cancer.gov}); NHANES from the Centers for Disease Control and Prevention (\url{https://wwwn.cdc.gov/nchs/nhanes}). KNHANES (\url{https://knhanes.kdca.go.kr}) and the Demographic and Health Surveys (\url{https://dhsprogram.com}) are available from their providers to registered users under terms that do not allow redistribution. The counts of the two adjuvant trials come from ClinicalTrials.gov (NCT00129935, NCT00312208). Patient-level data of one arm of BCIRG-005 were obtained from Project Data Sphere (\url{https://doi.org/10.34949/wapf-wx46}) under its user agreement and cannot be redistributed; registered users can download them there. The published tables come from the open-access articles listed in the Supplemental Material. Supplemental files S1--S3 (CSV), provided as ancillary files with this preprint, contain the numbers behind every comparison. The code that downloads the data and reproduces the results, with synthetic files in place of the restricted surveys, is available at \url{https://doi.org/10.5281/zenodo.25905135}.

\section*{Related work and version note}
The worst-case bound over all margins cited in Section~\ref{sec:methods} is from a separate theoretical paper by the author (arXiv:2611.24439). The first version of this preprint had the title ``Stage distributions computed from separately reported inputs: bounds and confidence intervals when dependence is borrowed from a reference cohort''.

\appendix
\section{Technical statements and proofs}\label{app:proofs}

\subsection{The error identity and bounds without a reference table}
Write $\Pi(u,v)=uv$ and
\[
\rho(g)=\max_{I,J}\Bigl|\sum_{i\in I,\,j\in J}\Delta_{ij}\Bigr|,
\]
where $I$ and $J$ range over sets of consecutive indices; $\rho(g)$ is the largest interaction contrast of a rectangle of grades, zero exactly when $g$ is additive and one for the class shares of this paper. Let $P(g)$ be the sum of the positive $\Delta_{ij}$ and $Q(g)$ the sum of the absolute values of the negative ones, $B_C(g;u,v)$ the error \eqref{eq:identity} and $S_C(g)=\sup_{u,v}|B_C(g;u,v)|$. Lemma~\ref{lem:identity} and Proposition~\ref{prop:worst} are results of Loginov,\citep{Loginov2026} restated with proofs to keep the paper self-contained. A sharper bound for given margins under a Gaussian copula is Theorem~\ref{thm:gauss} in Supplemental Section~S9.

\begin{lemma}[Loginov, Lemma 2.1]\label{lem:identity}
For every $g$ and every joint law of $(X,Y)$ with cumulative margins $u,v$ and copula $C$, identity \eqref{eq:identity} holds.
\end{lemma}
\begin{proof}
For $(x,y)$ the double sum of $\Delta_{ij}$ over $i<x$, $j<y$ telescopes, so $g(x,y)=g(x,1)+g(1,y)-g(1,1)+\sum_{i,j}\Delta_{ij}\1\{x>i\}\1\{y>j\}$. Take expectations under $C$ and under independence and subtract; the first three terms depend on the margins only. Finally $\Prob(X>i,Y>j)-\Prob(X>i)\Prob(Y>j)=C(u_i,v_j)-u_iv_j$.
\end{proof}

\begin{proposition}[Loginov, Proposition 2.3]\label{prop:worst}
$\rho(g)\varepsilon(C)\le S_C(g)\le V(g)\varepsilon(C)$; if $C\ge\Pi$ or $C\le\Pi$, $S_C(g)\le\max\{P(g),Q(g)\}\varepsilon(C)$.
\end{proposition}
\begin{proof}
Upper bounds: by \eqref{eq:identity}, $|B_C|\le\sum|\Delta_{ij}||C(u_i,v_j)-u_iv_j|\le V(g)\varepsilon(C)$; if $C\ge\Pi$, all terms $C-uv$ are nonnegative, so $B_C$ lies between $-Q(g)\varepsilon$ and $P(g)\varepsilon$, and similarly for $C\le\Pi$. Lower bound: let the intervals $I=\{i_1,\dots,i_2\}$, $J=\{j_1,\dots,j_2\}$ attain $\rho(g)$ and $(u^\ast,v^\ast)$ attain $\varepsilon(C)$ (they exist because $C-\Pi$ is continuous and vanishes on the boundary of $[0,1]^2$). Take the two-point margins with $u_i=u^\ast$ for $i\in I$ and $u_i\in\{0,1\}$ otherwise ($X=i_1$ or $i_2+1$), and similarly for $v$. Then all terms of \eqref{eq:identity} outside $I\times J$ vanish and $|B_C|=\rho(g)\varepsilon(C)$.
\end{proof}

\subsection{The identification interval}
Category boundaries on the probability scale are called thresholds and the reference is also called the source. We write $\mathcal C(\pi^s)$ for the set $\mathcal C$ of copulas that reproduce the reference cell probabilities $\pi^s$.

\begin{proposition}\label{prop:grid}
Let $0=x_0<\dots<x_R=1$ and $0=y_0<\dots<y_S=1$. A matrix $(c_{ab})$ is the restriction of a copula to the grid if and only if $c_{0b}=c_{a0}=0$ and the cell masses $m_{ab}=c_{ab}-c_{a-1,b}-c_{a,b-1}+c_{a-1,b-1}$ are nonnegative with row sums $x_a-x_{a-1}$ and column sums $y_b-y_{b-1}$.
\end{proposition}
\begin{proof}[Proof of Proposition~\ref{prop:grid}]
Necessity: $m_{ab}$ is the mass of a cell and the sums are the uniform margins. Sufficiency: the checkerboard copula with density $m_{ab}/\{(x_a-x_{a-1})(y_b-y_{b-1})\}$ on cell $(a,b)$ has uniform margins and these cell masses.
\end{proof}
This is standard.\citep{Kolesarova2006,Omladic2026}

\begin{proof}[Proof of Theorem~\ref{thm:interval}]
(a) By \eqref{eq:identity}, $\E_Cg$ is a linear function of the values of $C$ at the target nodes, which are sums of the masses of the cells of the common refinement. A copula reproduces $\pi^s$ if and only if these masses sum to $\pi^s$ over each source cell. By Proposition~\ref{prop:grid} every nonnegative mass vector with uniform margins is attained by a checkerboard copula, so the attainable set is the image of a polytope under a linear map. (b) If all target thresholds are source thresholds, all values of $C$ at the target nodes are fixed by $\pi^s$. A finer source grid adds constraints. (c) Let $u^\circ$ and $v^\circ$ be the source thresholds (or $0$, $1$) nearest to $u$ and $v$; $C(u^\circ,v^\circ)$ is fixed by $\pi^s$ (it is $0$ or $v^\circ$, $u^\circ$ on the boundary). A copula is nondecreasing and 1-Lipschitz in each argument, so moving from $u^\circ$ to $u$ changes its value in one known direction by at most $|u-u^\circ|$, and then moving from $v^\circ$ to $v$ in one known direction by at most $|v-v^\circ|$. Hence $C(u,v)$ lies in an interval of length $d(u)+d(v)$ that does not depend on $C\in\mathcal C(\pi^s)$, and \eqref{eq:identity} gives the bound. (d) If $\Delta\ge0$, $\E_Cg$ is nondecreasing in the values of $C$ at the target nodes, and the largest and smallest extensions are pointwise bounds of $\mathcal C(\pi^s)$ that belong to it (Section~3.1 of Genest and Ne\v{s}lehov\'a\citep{GenestNeslehova2007}); for $\Delta\le0$ the roles are exchanged.
\end{proof}

\begin{proof}[Proof of Proposition~\ref{prop:sens}]
By \eqref{eq:identity}, $\E_{C_t}g-\E_{C}g=\sum_{i,j}\Delta_{ij}\{C_t(u_i,v_j)-C(u_i,v_j)\}$, which is at most $V(g)\delta$ in absolute value, and $\E_Cg\in[E_{\mathrm{lo}},E_{\mathrm{hi}}]$ by Theorem~\ref{thm:interval}.
\end{proof}

\begin{proposition}\label{prop:recut}
Let $\hat C$ be the empirical copula of reference micro-data and $\hat E=\E_\Pi g+\sum_{i,j}\Delta_{ij}\{\hat C(u_i,v_j)-u_iv_j\}$. Then $|\hat E-\E_Cg|\le V(g)\,\|\hat C-C\|_\infty$.
\end{proposition}
\begin{proof}[Proof of Proposition~\ref{prop:recut}]
Subtract \eqref{eq:identity} for $C$ from the definition of $\hat E$ and bound each term.
\end{proof}
For continuous components re-cutting is the limit of the identification interval as the reference grid is refined; with tied recorded values the cut must split ties and gives one particular member of the interval, so we use it for continuous components only.

\subsection{Confidence intervals}\label{app:ci}
Let $\pi^s$ be the reference cell probabilities, $p^x$ and $p^y$ the target category shares, $\theta=(\pi^s,p^x,p^y)$, and $n_s$ and $n_t$ the sample sizes.

\begin{proposition}\label{prop:dual}
For a fixed ordering of all source and target thresholds on each axis,
\[
E_{\mathrm{lo}}(\theta)=\max_{y\in D}\ell_y(\theta),\qquad \ell_y(\theta)=c_y+\langle\pi^s,\varphi_y\rangle+\langle p^x,\psi^x_y\rangle+\langle p^y,\psi^y_y\rangle,
\]
where the polyhedron $D$ of dual feasible points depends only on the ordering and on $g$; similarly $E_{\mathrm{hi}}$ is a minimum of linear forms.
\end{proposition}
\begin{proof}[Proof of Proposition~\ref{prop:dual}]
For a fixed ordering, the cell widths of the refinement are differences of consecutive thresholds, and the thresholds are cumulative sums of $p^x$, $p^y$ and of the margins of $\pi^s$; hence the right-hand side $b(\theta)$ is linear. Linear programming duality gives $E_{\mathrm{lo}}(\theta)=\max_{y\in D}\langle y,b(\theta)\rangle$ with $D$ independent of $\theta$. If two thresholds coincide, the cell between them has zero width and carries no mass, and the program coincides with that of either neighbouring ordering.
\end{proof}

The weights of the optimal dual solution $\hat y$ give the standard error
\[
\mathrm{se}(\hat y)^2=\frac{\Var_s(\varphi_{\hat y})}{n_s}+\frac{\{\mathrm{sd}_t(\psi^x_{\hat y})+\mathrm{sd}_t(\psi^y_{\hat y})\}^2}{n_t},
\]
The error of the independence computation has the same dual forms with target weights $\psi^x_{\hat y}-g\,p^y$ and $\psi^y_{\hat y}-g^\top p^x$ after $m_0=(p^x)^\top g\,p^y$ is linearised. For surveys, the Wishart-based quantile of the Scheff\'e interval is that of $(T_s^2+T_t^2)^{1/2}$ with independent Hotelling variables $T^2=\nu d\,F_{d,\nu-d+1}/(\nu-d+1)$ for the reference and the target, of dimensions $d\le\nu$; it bounds the studentised error of every linear form (Supplemental Section~S6).

\begin{proposition}\label{prop:ci}
\begin{enumerate}
\item[(a)] \emph{Projection interval.} If $\Theta$ is a confidence region for $\theta$ of level $1-\alpha$, then $[\min_\Theta E_{\mathrm{lo}},\max_\Theta E_{\mathrm{hi}}]$ covers the identification interval with probability at least $1-\alpha$; for a polyhedral $\Theta$ each end is one linear program per compatible ordering of the thresholds.
\item[(b)] \emph{Delta interval.} Let $\theta$ be fixed, the two samples independent, $n_s,n_t\to\infty$, and $\hat\theta$ asymptotically normal with consistently estimated variances (for surveys, with the number of primary sampling units growing). Then $[\hat E_{\mathrm{lo}}-z\,\mathrm{se}(\hat y_{\mathrm{lo}}),\hat E_{\mathrm{hi}}+z\,\mathrm{se}(\hat y_{\mathrm{hi}})]$, $z=z_{1-\alpha/2}$, covers $[E_{\mathrm{lo}},E_{\mathrm{hi}}]$ with probability tending to at least $1-\alpha$ if no source and target thresholds coincide and the dual optima at $\theta$ are unique; with $z=(\chi^2_{d;1-\alpha})^{1/2}$ and $d=(r_sc_s-1)+(r_t-1)+(c_t-1)$, the number of free parameters of $\theta$ once the probabilities sum to one, it does so without these two conditions (Scheff\'e-type).
\end{enumerate}
\end{proposition}

Coverage is of the whole identification interval, pointwise in $\theta$ and not uniform near coinciding boundaries.\citep{Stoye2009}

\begin{proof}[Proof of Proposition~\ref{prop:ci}]
(a) On the event $\theta\in\Theta$ the interval at $\theta$ is contained in the projection. For a fixed ordering the constraints of the linear program, the polyhedral constraints defining $\Theta$ and the ordering constraints are jointly linear in the masses and $\theta$. (b) Let $\Sigma$ be the asymptotic covariance of $\hat\theta$, block diagonal for independent samples, of rank at most $d$ on the subspace where the probabilities sum to one, and $\Sigma^-$ a generalised inverse. If some probabilities are zero the rank is smaller; $\hat\theta-\theta$ still lies in the range of $\Sigma$, since such cells are estimated as zero, and the quadratic form below is asymptotically $\chi^2$ with $\mathrm{rank}\,\Sigma\le d$ degrees of freedom, so the $\chi^2_d$ quantile is conservative. Since the covariance of the two target margins is unknown, $\sigma_y^2=\nabla\ell_y^\top\Sigma\nabla\ell_y$ is bounded above by $\mathrm{se}(y)^2$ through the Cauchy--Schwarz inequality. On the event $\{(\hat\theta-\theta)^\top\Sigma^{-}(\hat\theta-\theta)\le\chi^2_{d;1-\alpha}\}$, whose asymptotic probability is at least $1-\alpha$, the Cauchy--Schwarz inequality gives $|\ell_y(\hat\theta)-\ell_y(\theta)|\le s\,\sigma_y\le s\,\mathrm{se}(y)$ for every $y$ simultaneously, with $s=(\chi^2_{d;1-\alpha})^{1/2}$; for a survey design the $F$ form of $s$ has the same limit; the estimated standard errors are consistent uniformly over the finitely many basic feasible solutions of the dual programs, among which $\hat y$ is chosen (the equality constraints are linearly dependent, and a direction in the resulting lineality space adds constants to the weights and changes neither $\ell_y$ nor $\mathrm{se}(y)$), so replacing $\mathrm{se}(y)$ by its estimate does not change the asymptotic level. Every ordering region whose closure does not contain $\theta$ is at a positive distance from $\theta$; since $\hat\theta\to\theta$ in probability, with probability tending to one $\theta$ lies in the closure of the ordering region of $\hat\theta$, also when source and target thresholds coincide, and then $\hat E_{\mathrm{lo}}-s\,\mathrm{se}(\hat y)=\ell_{\hat y}(\hat\theta)-s\,\mathrm{se}(\hat y)\le\ell_{\hat y}(\theta)\le E_{\mathrm{lo}}(\theta)$ by Proposition~\ref{prop:dual}; similarly for the upper end. Under the regularity conditions the value of the program is differentiable in $\theta$ with gradient given by the dual solution, and the delta method with the Bonferroni inequality over the two ends gives the version with $z_{1-\alpha/2}$. For the error $E_{\mathrm{lo}}-m_0$ the same argument applies to the linearised forms with target weights $\psi^x_y-g\,p^y$ and $\psi^y_y-g^\top p^x$; the quadratic remainder $(\hat p^x-p^x)^\top g\,(\hat p^y-p^y)$ of $m_0$ is $O_P(n_t^{-1})$, so both statements hold asymptotically provided the linearised term has a non-degenerate asymptotic variance; otherwise the remainder is of the same order as the linear term.
\end{proof}

\section{Certified computation}\label{app:cert}
Four levels of checking should be distinguished: the optimality of each linear program (certified below in exact arithmetic), the correctness of its formulation (Theorem~\ref{thm:interval}), the correctness of the implementation, and the statistical quality of the data. For the implementation, the closed form of Theorem~\ref{thm:interval}(d), the coordinates of \citet{GenestNeslehova2007} and the exact certificates are independent checks of the linear programs, and every number in the paper is produced by the code from the downloaded data. The computations used \texttt{Python} 3.13, \texttt{NumPy} 2.5, \texttt{SciPy} 1.18 (\texttt{HiGHS}), \texttt{pandas} 3.0 and \texttt{python-flint} 0.9 (\texttt{Arb} and exact rationals); for reference tables with cells below the default feasibility tolerance of \texttt{HiGHS} ($10^{-7}$) the code re-solves with tolerance $10^{-10}$.
For Theorem~\ref{thm:interval}, the floating-point solution of each linear program was converted into an exact rational primal point (by solving the equality system on its support in rational arithmetic and checking nonnegativity and all constraints exactly) and an exact rational dual feasible point; a certificate thus consists of the rational primal point, the rational dual point and the check that their objective values are equal, which proves optimality of the end of the given linear program but not the correctness of its formulation or of the input data. In \Ncertn{} random instances, \Ncertmixed{} with mixed signs, the exact primal and dual values coincided at all ends, and for the \Ncertone{} instances with one-signed differences they equalled the closed form of part (d). The coordinates of the extreme extensions in Example~2 of \citet{GenestNeslehova2007} were reproduced.

\clearpage
\section*{Supplemental Material}\addcontentsline{toc}{section}{Supplemental Material}
\makeatletter\renewcommand{\theHtable}{S\arabic{table}}\renewcommand{\theHtheorem}{S\arabic{theorem}}\renewcommand{\theHlemma}{S\arabic{lemma}}\makeatother
\sloppy
\setcounter{table}{0}\renewcommand{\thetable}{S\arabic{table}}

\noindent\emph{Terms.} The reference is also called the source; category boundaries on the probability scale are called thresholds. $E_Cg$ is the target value, $m_0$ the plug-in independence value and $B$ or $E_Cg-m_0$ the error of the independence computation. pp: percentage points.

\subsection*{S1. External check on published tables}
A search of Europe PMC \citep{Ferguson2021} on 18 November 2026 for open-access articles on breast cancer mentioning T stage, N stage and TNM stage (query \texttt{TITLE\_ABS:"breast cancer" AND "T stage" AND "N stage" AND "TNM stage" AND OPEN\_ACCESS:y}) returned \Npubhits{} articles; an automatic parser found \Npubcand{} tables in \Npubcandart{} articles with rows for T1--T4, N0--N3 and stage III. Fixed rules, set before any interval was computed, kept one table and one column per article reporting counts of T1--T4, N0--N3 and stages I--III, with no stage IV, T0, Tis or post-neoadjuvant staging, totals agreeing within 2\% (the shares of T, N and stage are each computed on their own total; the column \texttt{n\_target} of file S1 gives the N total) and at most 5\% unknown, and excluded articles using TCGA or METABRIC data and one duplicate cohort. With a tolerance of 0\% (\Rtolzero{} tables), 1\% or 3\% instead of 2\% the same three tables were flagged below; their totals of T, N and stage agree exactly, and the flags hold whichever total is the denominator of the stage shares. With 5\% and 10\% there were \Rtolfivet{} and \Rtoltent{} tables, \Rtolfivef{} and \Rtoltenf{} of them flagged, and without any condition on the totals \Rtolnonet{} tables, \Rtolnonef{} flagged: tables with discordant totals are flagged more often. This left \Npubntab{} tables whose sample sizes sum to \Npubnpat{} (\Npubnmin{} to \Npubnmax{}; \Npubnseer{} from the SEER registries, whose cohorts may overlap). The dependence is borrowed from TCGA-BRCA with T4 (\Npubrefn{} patients, $\hat\lambda=\Npubreflam$).

Table~\ref{tab:published} applies the method as it would be used in practice, to published tables without micro-data. A first check needs no copula: in \Npubincons{} of the \Npubntests{} tests the published share was outside the Fr\'echet bounds over all joint laws with the published margins, so the published stage counts cannot follow from their T and N counts under anatomic staging. The same three, and no others, were flagged when the whole published stage vector was required to follow from one joint table; the smallest largest deviation of the three stage counts I, II and III from counts that a joint table with the published T and N shares can produce was \Npubjointpat{} patients (a linear program minimising the largest deviation; integrality of the counts is not imposed). None of the three reported unknown T, N or stage (one table of the \Npubntab{} had 14 unknown T). The \RsIn{} flags for stage I do not come from stage IB (T1 with micrometastases), which is coded N1 here: the published stage I shares (\RsIpub\%) exceed the T1 shares themselves (\RsIt\%), and under anatomic staging stage I requires T1. This is a reason to check the staging rule, the registry fields and the denominators, not evidence of an error. In one table of male breast cancer the counts become consistent if the rows N1 and N2 are interchanged, which shows feasibility, not that the rows were interchanged; in two tables from the SEER registries for 2000--2021 the number of stage I tumours exceeds the number of T1 tumours, which anatomic staging excludes but the prognostic stage groups of the eighth AJCC edition, in which some T2N0 tumours are stage I, allow;\citep{Giuliano2017} the SEER derived stage fields changed over 2000--2021, so the field actually used decides. In the \Npubcons{} consistent tests the published share of stage III and of stage I lay inside the identification interval in \Npubinlp{} of them and inside its confidence interval in \Npubinci{}. Borrowing the dependence from TCGA-BRCA reduced the mean error from \Npubiiiind{} to \Npubiiigauss{}~pp for stage III and from \Npubiind{} to \Npubigauss{}~pp for stage I, and the identification interval was a median \Npubratio{} of the width of the bounds that hold for any dependence (Table~\ref{tab:publist}); its confidence interval, which also carries the sampling error of the reference, had a median width above that of these bounds for stage III.

\TabPublished

\subsection*{S2. Choice of the reference and sensitivity to the mismatch: details}
\emph{Misses and the observed mismatch.} Proposition~\ref{prop:sens} quantifies the misses of the identification interval. Over all \Nsenntests{} tests of the main and further transfers, the actual value lay outside the identification interval in \Nsennmiss{}, and in each of them a copula mismatch of at most $\delta=\Nsenmax$ at the target nodes accounts for the miss; widened by $V(g)\times0.01$, the interval contained the actual value in all \Nsenwide{} tests. The observed mismatch $\delta_{\mathrm{obs}}$ depends on the grid: at most \Nsenobsmax{} on the published categories, but up to \Ndobsfinemax{} on the fine grids of the breast cancer cohorts (Table~\ref{tab:deltaobs}).

The analyses below are descriptive checks on our data, not a calibration of a rule. First, matching the reference to the target on factors that modify the dependence helped: for the \Nmatn{} subgroup comparisons of NHANES 2017--18, a reference of the same age group or sex from NHANES 2015--16 put the actual value inside the identification interval in \Nmatmatlp{} comparisons, against \Nmatmislp{} for the other group of the same cycle; the two references disagreed in \Nmatdiff{} comparisons, and the confidence interval contained the actual value in all \Nmatci{} with either reference. Second, a second reference is more useful as a check than as an estimate of $\delta$. In \Nsecntrip{} transfers with a second eligible reference (\Nsecn{} comparisons), the smallest mismatch between the two references at the target nodes was zero in \Nsecdrefzero{} and at most \Nsecdrefmax{}, because at coarse categories two references are usually compatible with a common copula. The interval hull of the two identification intervals, a median \Nhullwidth{} times as wide as the first, contained the actual value in \Nsecunion{} comparisons against \Nseclp{}; it still excluded the plug-in independence value in \Nhullexcllp{} of the \Nhullexcllpone{} comparisons in which the first interval did, and the hull of the two error intervals excluded zero in \Nhullexclbias{} of the \Nhullexclbiasone{} comparisons in which the first did (here all samples treated as independent). If at least one of the references satisfies the transfer assumption, the hull contains its interval. Third, the sensitivity of a conclusion is summarised by its breakdown value $\delta^\dagger$, the smallest $\delta$ at which it fails. Proposition~\ref{prop:sens} gives a conservative value, the distance from the value of interest to the interval divided by $V(g)$; the exact value is one more linear program, over pairs of copulas $C\in\mathcal C(\pi^s)$ and $C_t$ with the target margins, $|C_t-C|\le\delta$ at the target nodes and $\E_{C_t}g$ equal to the value of interest. For the plug-in independence value the two coincided in \Nbdexacteq{} of the \Nbdlp{} comparisons and otherwise the exact value was up to \Nbdexactmax{} times larger. Of the \Nbdbias{} comparisons in which the delta interval for the error excluded zero, the conservative breakdown value of that interval exceeded the largest mismatch observed on the published categories in \Nbdbiasabove{} and the largest observed on fine grids in \Nbdbiasabovefine{} (Table~\ref{tab:bias}). For the \Rbdn{} comparisons in which the interval chosen by the rule excludes zero, the conservative breakdown value of that interval exceeded the first in \Rbdpub{} and the second in \Rbdfine{}; the exact value, one linear program with the standard error and quantile of the interval held fixed, equalled the conservative one in \Rbdeq{} of them and exceeded the second in \Rbdfineexact{} (range \Rbdmin--\Rbdmax). One of the \Nrulebias{} comparisons in which the interval chosen by the rule excludes zero (stage 1 or higher blood pressure, ages 20--59 to 60 and over) is a transfer whose actual value lies outside the identification interval ($\delta_{\mathrm{obs}}=0.0055$). The observed mismatch $\delta_{\mathrm{obs}}$, the smallest $\delta$ for which the target's own joint table is compatible with a copula reproducing the reference table, includes the sampling error of both tables and depends on the grid: on the published categories it was zero in \Nsenzero{} of the \Nsennpairs{} pairs and at most $\Nsenobsmax$ (between age groups for blood pressure), but on the fine reference grids of the breast cancer cohorts it reached \Ndobsfinemax{} (Table~\ref{tab:deltaobs}). In our data the point estimates were less sensitive to the choice of copula family than to the transfer itself (a descriptive comparison, not a decomposition of the error): the Gaussian family was the most accurate of five on average in every group of transfers outside the negative control (Table~\ref{tab:families}). Two subgroups of one survey share primary sampling units, so their estimates are not independent. The joint linearisation over the shared units, which we use for the intervals for the error in these comparisons, changed their standard errors by factors \Nsjmin{} to \Nsjmax{} against treating the two samples as independent with the same individual data (the conclusion about zero changed in \Nsjchange{} of \Nsjn{} comparisons); with the individual target data instead of the Cauchy--Schwarz bound, the intervals for $E_Cg$ also contained the actual value in all \Nsubjointin{} subgroup comparisons.

\subsection*{S3. Computing times}
The linear programs are small: at most \Nlpdatamax{} variables in our data and about \Nlpmaxsec{}~s for a $500\times500$ reference table with \Nlpmaxvar{} variables (Table~\ref{tab:lpsize}). For one pair the two ends took about 0.01~s, their exact certification about 0.01~s, and the projection interval 0.1~s (breast cancer, 8 orderings of the thresholds) to 4~s (kidney risk, 192 orderings). All times are for one core.

\subsection*{S4. Data, methods and further results: details}
This section adds to Section~\ref{sec:data} the sources, the coding and the list of pairs. \emph{Main set.} Rotterdam and GBSG come from the R package \texttt{survival}, METABRIC from cBioPortal.\citep{Cerami2012} Tumour size is recorded in three classes in Rotterdam and in millimetres in GBSG and METABRIC; size and the number of involved nodes are mapped to the reconstructed anatomic stage by a fixed scheme (Tables~\ref{tab:coding} and~\ref{tab:gmat}). Metastasis status is not recorded in these cohorts of operable primary breast cancer, hence the assumption M0. Glomerular filtration rate is estimated by the 2021 CKD-EPI creatinine equation \citep{Inker2021} and combined with a single albumin-to-creatinine ratio. NHANES estimates use the examination weights, and for kidney risk in 2021--23 the phlebotomy weights, which the survey documentation prescribes for blood analytes in that cycle. The laboratory method for urine albumin changed in 2021--23; we used the values as released. The obesity table has four classes of body mass index (non-pregnant adults) by waist circumference above or below 102~cm for men and 88~cm for women. The Gleason patterns are grouped by the grade groups of \citet{Epstein2016}. The 20 ordered pairs are node-positive Rotterdam and GBSG, Rotterdam and METABRIC, and node-positive METABRIC and GBSG, each in both directions (the Netherlands, Germany, the United Kingdom with Canada); six consecutive pairs of NHANES cycles for each risk table; and TCGA to each prostate cohort.

\emph{Further transfers.} TCGA-BRCA is transferred to and from Rotterdam and METABRIC; for gastric cancer, T and N of both cohorts are mapped to the sixth AJCC edition by their definitions; KNHANES is used with its strata and primary sampling units (\Satknnu{} design degrees of freedom); the transfers between age groups and between men and women are within NHANES 2017--18.

\emph{Methods compared: details.} The fit of the copula families is tested on the reference table by $G^2$ (Table~\ref{tab:data}); for the surveys it uses the Kish effective sample size $(\sum_iw_i)^2/\sum_iw_i^2$, so the test is only approximate (a Rao--Scott correction would be the design-based alternative). CBJF is applied also on the fine grid of recorded values. The bootstrap has 2000 replications (1000 for the interval ends).

\emph{Joint linearisation for subgroups of one survey.} When source and target are disjoint subgroups of one survey, the source and target terms of the standard error share primary sampling units and are not independent. Each source respondent then contributes the influence $w_k\{\varphi_{\hat y}(k)-\bar\varphi\}/\sum w$ and each target respondent $w_k\{a(x_k)+b(y_k)-\bar a-\bar b\}/\sum w$, with $a=\psi^x_{\hat y}-g\,p^y$ and $b=\psi^y_{\hat y}-g^\top p^x$ for the error (or $\psi^x_{\hat y}$ and $\psi^y_{\hat y}$ for the interval itself) and weighted means $\bar\varphi,\bar a,\bar b$ in the respective subgroup; the influences are totalled by primary sampling unit and their variance is computed between units within strata. This uses the individual target data, so the Cauchy--Schwarz bound is not needed; its ratio to the standard error for independent samples is reported in Section~S2.

\emph{P-values for the multiplicity adjustments.} The p-value of the delta test of a zero error is the distance from zero to the identified set of the error divided by the standard error of the nearer end, referred to the normal distribution, or to $t$ with the design degrees of freedom for the surveys, as for the intervals. For the Scheff\'e interval it is $1-F_{\chi^2_d}(z^2)$, or $1-F_{F_{d,\nu}}(z^2/d)$ for surveys, with $z$ the same ratio and $d$ the degrees of freedom of the interval (column \texttt{error\_scheffe\_quantile} of file S1 gives its quantile; the columns \texttt{error\_scheffe\_lo} and \texttt{error\_scheffe\_hi} use $(d\,F_{d,\nu})^{1/2}$ for surveys), so that it is below 0.05 exactly when the Scheff\'e interval excludes zero. For the Bonferroni interval it is $2K\{1-F(z)\}$, capped at 1, with $K$ the number of selectable forms at the nearer end and $F$ the normal or $t_\nu$ distribution (columns \texttt{error\_bonferroni\_lo}, \texttt{error\_bonferroni\_hi} and \texttt{error\_bonferroni\_forms} of file S1 give the interval and the numbers of forms at the two ends). The rule of Section~\ref{sec:inference} was applied to each comparison: (i) a source cell or target category whose coefficient in an optimal dual form differs from the constant part of the form and which has fewer than ten expected observations; (ii) source and target thresholds closer than two standard errors (\Ngaptwo{} of the \Ngapn{} pairs). Columns \texttt{error\_p\_value}, \texttt{rule\_interval}, \texttt{rule\_excludes\_0} and \texttt{rule\_p\_value} of file S1 give the delta p-value, the chosen interval, its conclusion and its p-value; the family is the \Nbdtests{} rows of file S1 with a non-empty \texttt{rule\_interval} (all comparisons outside the negative control, several per transfer), and the Holm and Benjamini--Hochberg procedures applied to their \texttt{rule\_p\_value} reproduce the counts of the rule-based procedure in Section~\ref{sec:allres}. Columns \texttt{p\_level\_a} and \texttt{p\_level\_b} give the p-values of the main procedure (the Scheff\'e interval for every comparison, with the Wishart-based bound for surveys; 1 where the bound does not exist) and of the intermediate procedure; columns \texttt{error\_main\_lo} and \texttt{error\_main\_hi} give the interval of the main procedure (empty where the bound does not exist). The interval columns of file S1 are not intersected with the Fr\'echet bounds, unlike Table~\ref{tab:intervals}; where the reference is recorded only in the published categories the fine-grid columns repeat the category ones, and with one selectable form at an end the Bonferroni interval equals the delta interval there.

\emph{Fine reference grids.} Of the \Nbdfinen{} comparisons outside the negative control with a fine reference grid (\Nbdfinenmain{} in the main set, \Nbdfinenfurther{} in the further transfers; the eight gastric cancer comparisons, whose fine grid coincides with the published categories, are not counted; in the six with TCGA-BRCA as the reference, which records only the categories, the fine-grid values repeat the published ones), the identification interval on the fine grid excluded the independence value in \Nbdfinelp{} and the delta interval for the error excluded zero in \Nbdfinebias{} (file S1). In the \Nnfine{} fine-grid tests of the main set (eight of them in the negative control, where the fine grid coincides with the published categories) the fine interval contained the actual value in \Ninsidefine{} and its delta interval in \Ninsidefinedelta{} (Table~\ref{tab:intervals}, Figure~\ref{fig:intervals}).

\emph{Sampling floor of the point corrections} (Section~\ref{sec:otherres}). For each test of Table~\ref{tab:accuracy} outside the negative control, the reference and the target were replaced, \NFR{} times, by two independent resamples of the target data of the sizes of the actual source and target (individuals for cohorts; Rao--Wu resamples of primary sampling units within strata for surveys), and in a second version by the two random halves of the target (individuals; primary sampling units within strata), half the size. The two then share the copula up to sampling error, and the mean absolute error of a method is the floor that sampling sets for it; for the Gaussian model it also contains the misfit of the Gaussian family to the target's own table. Between halves the Gaussian model and IPF erred by \NFwhgauss{} and \NFwhipf{}~pp for the kidney and obesity shares and by \NFbhgauss{} and \NFbhipf{}~pp for breast cancer, against \NFwgauss, \NFwipf, \NFbgauss{} and \NFbipf{}~pp at full size; the halves are smaller, and the full-size values are the relevant ones (\texttt{noise\_floor.json} in the code archive).

\emph{Further results and computational details.} Between METABRIC and GBSG the fine-grid intervals miss the actual value by 0.6 and 0.8~pp while the confidence intervals, some 9~pp wide, contain it, so sampling error, not the unknown copula, dominates. The \Ncertends{} certified ends of the main set belong to \Ncertint{} identification intervals, \Ncertmixint{} of them with mixed differences of both signs; those of the further transfers to \Nxcertint{} intervals. Over the \Nntestsnp{} tests outside the negative control the 95\% bootstrap interval of the residual contained zero in \Nzeroind{} tests for independence, \Nzerogauss{} for the Gaussian model, \Nzerobest{} for the best family, \Nzerocbjf{} for CBJF, \Nzeroipf{} for IPF and \Nzerorecut{} of \Nnrecut{} (\Nrecutshares{} shares and \Nrecutindices{} indices) for re-cutting. Among adults with a body mass index of at least 25, 18\% have 30 or more in Korea against 55\% in the United States; a piecewise-constant copula of the American table does not extrapolate to such different margins, whereas a parametric model does, which is why CBJF did not help for obesity between the two countries. If the target value were known without sampling error, as complete registry counts, a value outside the interval would reject the transfer assumption without a parametric model; with sampled data the comparison needs the sampling error of the observed share as well. Thresholds closer than $10^{-10}$ are merged, the limit of both neighbouring orderings (Proposition~\ref{prop:dual}); in our data the closest source and target thresholds were $\Ntiemin$ apart. The median widths for the shares of the main set were \Nwidthlp{}~pp (identification interval), \Nwidthdelta{}~pp (delta) and \Nwidthproj{}~pp (projection). For the 44 comparisons between subgroups of one survey, treating the two samples as independent instead of using the joint linearisation would give \Nbdbiasindep{} delta and \Nbdbiasschindep{} Scheff\'e intervals for the error that exclude zero.

\subsection*{S5. Child growth surveys}
\makeatletter\def\@currentlabel{S5}\makeatother\label{si:wast}
\paragraph{Overview.} The clinical examples have a strong, monotone dependence. To see the method where the dependence
is weak and changes between populations, we applied it to wasting with stunting (weight-for-height
and height-for-age $z$-scores both below $-2$; \citep{WHO2006}),
a state with a high risk of death that survey reports publish only through its two margins.\citep{Khara2018,Garenne2019} The data are \WNsurveys{} Demographic and Health Surveys of
\WNcountries{} countries (\WYearFirst--\WYearLast; \WNchildren{} children aged 0--59 months), whose
micro-data reproduced the published shares of stunting and wasting within \WMaxDiff{} pp. The independence computation erred in both
directions: the ratio of the actual to the computed share had median \WOEmed{} (interquartile range
\WOElo--\WOEhi), the difference was significant in \WSig{} surveys (independence understated the share
in \WSigUnder{} and overstated it in \WSigOver), and the median absolute error was \WAbsErrMed{} pp
at a median share of \WShareMed\%.

In \WNtransfers{} transfers between rounds of one country, neighbouring countries, regions and
subgroups of one survey, the identification interval on the published categories contained the
actual share in \WCoarseIn{} but had a median width of \WCoarseWidth{} pp, and the delta interval for
the error excluded zero in \WCoarseExcl{} (\WCoarseHolm{} after Holm adjustment). Re-cutting within
age strata reduced the mean absolute error from \WMaeIndepStratBase{} to \WMaeRecutStrat{} pp, against
\WFloor--\WFloorHi{} pp between random halves of one survey; between countries no transferred dependence improved
on independence (Table~\ref{tab:wast-point}).

With the reference $z$-scores on a grid of 0.1 SD the interval narrowed to \WFineWidth{} pp; it contained the
actual share in only \WFineIn{} of the \WNtransfers{} transfers, and in \WFineInSplit{} of \WNsplit{} in the null control, so
the sampling error of the actual share and the copula mismatch now exceed its width. On the fine grid only the delta interval is computed, where the rule of Section~\ref{sec:workflow} would ask for a conservative one, so the conclusions below are pointwise and rest on the simulation at the end of this section. The delta interval for the error excluded zero in \WFineExcl{} transfers (\WFineHolm{} after Holm adjustment).
Within countries the sign was right in all \WHolmWS{} Holm-significant transfers, between countries
in none of \WHolmCross{} (details below). Widened by Proposition~\ref{prop:sens} with $\delta$ calibrated out of sample, on the transfers between neighbouring countries for those between regions and vice versa ($\delta=\WCalNbThr$ and \WCalRgThr), it left none of the \WCalNbEx{} and \WCalRgEx{} conclusions between countries, and \WCalWithinLo--\WCalWithinHi{} within countries, all of the right sign.

\paragraph{Data.} The Demographic and Health Surveys (DHS) are nationally representative household
surveys with a stratified two-stage cluster design.\citep{DHSGuide2023} We used every standard DHS
since 2000 with anthropometry in the \WNcountries{} countries of the registered research project
(Table~\ref{tab:wast-surveys}; one restricted survey, Mauritania 2000--01, was not used): \WNsurveys{} surveys,
\WYearFirst--\WYearLast{} (survey years as in the DHS identifiers), \WNchildren{} children aged 0--59
months with valid height-for-age (HAZ) and weight-for-height (WHZ) $z$-scores of the WHO 2006
standards,\citep{WHO2006} as supplied in the recode files; flagged values (coded 9996--9998) and
missing values were excluded. The children are those of the household file (de facto residents, as
in the survey reports since DHS-6) in \WNpr{} surveys and the children of interviewed women in \WNkr{}
(Bangladesh 2000 and Senegal 2017, where this file reproduces the published shares); $z$-scores of older
surveys come from the separate height and weight file. Weights are the household or women's weights;
primary sampling units (PSUs) are the clusters and strata the sampling strata; in five surveys in which
one of these variables is empty or constant (Burkina Faso 2003, Congo DR 2007, India 2006, Senegal 2005,
Uganda 2011) the cluster number, the design stratum or region $\times$ residence was used instead. In all \WNsurveys{} surveys the weighted shares of stunting and of wasting agree with the
values published by The DHS Program (STATcompiler, through its API) within \WMaxDiff{} pp, the rounding
of the published values. Access requires registration of a research project with The DHS Program; its
terms do not allow redistribution of the micro-data, so file S3 and the code give only aggregates.

\paragraph{Error of the independence computation.} Table~\ref{tab:wast-step1} gives, by age, the
ratio O/E of the actual share to the product of the two shares and the number of surveys in which the
difference is significant at 5\% (linearisation over PSUs within strata; not adjusted for multiplicity). The dependence is positive
at 6--23 months (median O/E \WOEyoung) and absent or negative at 24--59 months (\WOEold); pooling the
ages lowers the ratio, as wasting is more common before and stunting after about 30 months.\citep{Garenne2019} The sign of the error is therefore not known in advance.

\paragraph{Transfers.} The table has three HAZ rows ($\ge -2$, $[-3,-2)$, $<-3$) and four WHZ columns
($>2$, $[-2,2]$, $[-3,-2)$, $<-3$), each oriented so that a larger grade is worse; the shares are
wasting with stunting (both $z$-scores below $-2$), severe wasting with severe stunting (both below
$-3$) and stunting with overweight (HAZ below $-2$, WHZ above 2), a corner in which the dependence has
the opposite sign. The target is known only by its two margins on these categories, the way survey
reports publish them. The \WNtransfers{} transfers are: consecutive rounds of one country in both
directions (\WNrounds), the rounds closest in time of neighbouring countries (\WNneighbours), the last
rounds of countries of South Asia, West Africa and East Africa across regions (\WNregions), and
subgroups of one survey: ages 6--23 and 24--59 months (\WNage), boys and girls (\WNsex), urban and
rural (\WNresidence). In the null control (\WNsplit) the PSUs of one survey are split at random within
strata (in surveys with a stratum of fewer than four PSUs, all strata were replaced by region $\times$
residence); the two halves
share the copula up to sampling error, so their errors measure the sampling floor. The point methods
are those of Section~\ref{sec:data}; in addition, every method was applied within the age strata 0--5, 6--23 and
24--59 months and combined with the target's age shares (\WNstrat{} transfers; not for transfers
between age groups, nor for the \WNnoStrat{} urban--rural transfers in which an age stratum has fewer than 50 children). The identification interval was computed on the published categories and on a
fine reference grid of 0.1 SD (bins of $\lfloor -10z \rfloor$, truncated at $\pm 6$ SD). Variances use
linearisation over PSUs within strata (Section~\ref{sec:inference}), the delta interval uses the $t$ quantile with the design degrees
of freedom of the smaller sample, and subgroups of one survey use the joint linearisation of
Section~S4. The Scheffé interval has $d=16$; the projection interval uses Korn--Graubard effective
sample sizes. For a share with $V(g)=1$, the mismatch needed by a transfer is the distance of the actual
value from the identification interval, the smallest $\delta$ of Proposition~\ref{prop:sens} that accounts for the
miss; it includes the sampling error of the actual value.

\paragraph{Point accuracy.} Table~\ref{tab:wast-point}. Over all transfers the mean absolute error of
independence for wasting with stunting was \WMaeIndep{} pp, of the Gaussian transfer \WMaeGauss{} pp and
of CBJF \WMaeCbjf{} pp; between random halves of one survey the corrections reached \WFloor--\WFloorHi{}
pp, the floor set by sampling. The gains are within countries and between sexes and residences; between
neighbouring countries and regions (independence \WMaeIndepCross{} pp, best transfer \WMaeBestCross{} pp)
and between age groups no transferred dependence improved on independence. Between countries the
independence computation within age strata, which needs the target margins by age, did better
(\WMaeIndepStratNeighbours{} against \WMaeIndepNeighbours{} pp between neighbours, \WMaeIndepStratRegions{}
against \WMaeIndepRegions{} pp between regions). The reference polychoric correlation was
negative in \WLambdaNeg\% of the transfers (median \WLambdaMed): a monotone family takes the sign from
the corner of stunting with overweight, so the Gaussian transfer understated wasting with stunting
(mean signed error \WGaussBias{} pp, too low in \WGaussUnder\% of transfers), while CBJF
(\WCbjfBias{} pp) and re-cutting had mean signed errors near zero. For stunting with overweight
independence understated the share by \WStOwIndepBias{} pp on average, in \WStOwUnder\% of the transfers.

\paragraph{Intervals.} Table~\ref{tab:wast-intervals}. On the published categories the interval was wider than the error it should detect (Overview). The fine reference grid narrowed it
\WFineNarrow-fold; the narrow band contains the actual value less often than its confidence interval,
since the actual value has its own sampling error. The Scheff\'e interval for sparse weighted cells (Section~\ref{sec:inference}) was chosen in \WRuleOne\% of the
transfers. The observed mismatch $\delta_{\mathrm{obs}}$ on the published categories was at most
\WDobsMax, of the order seen in the null control.

\paragraph{The error of the independence computation.} Table~\ref{tab:wast-error}. On the fine grid
the median width of the delta interval for the error was \WFineErrWidth{} pp (\WFineErrWidthCov{} pp with
the exact target covariance, which published margins do not give). In \WDecN{} transfers between rounds
and countries the reference sample contributed a median \WDecShare{} of the variance of the ends
(quartiles \WDecShareLo--\WDecShareHi; standard errors \WDecSeSource{} and \WDecSeTarget{} pp), so even an
infinite reference leaves a half-width of about $2\times\WDecSeTarget$ pp, of the order of the error
itself (median \WAbsErrTr{} pp). The interval contained the actual error in \WCoverSplit{} of the null
control, \WCoverSubgroups{} of the subgroup transfers, \WCoverWithin{} of the transfers between rounds and
\WCoverCross{} of those between countries. Of its \WExCross{} exclusions of zero between countries, the
sign was right in \WRightCross, and in none of the \WHolmCross{} that survive Holm adjustment over the
\WNtransfers{} transfers. Of these, \WIndiaPairs{} borrowed the dependence of the Indian survey of
2019--21 ($n=\WIndiaN$, $\hat\lambda=\WIndiaLambda$), in which independence overstates wasting with
stunting, for \WIndiaTargets, where the actual error was $+\WIndiaErrLo$ to
$+\WIndiaErrHi$ pp; the fifth was \WCrossOther. The interval is narrow because the
reference is large; it assumes the shared copula that fails here. The column `Robust to $\delta$'
counts the exclusions whose breakdown value $\delta^\dagger_{\mathrm{CI}}$ exceeds the 95th percentile of the
mismatch needed by the transfers between countries (\WDeltaQ{} for wasting with stunting; largest
\WDeltaMax, and \WSplitNeedMax{} between halves of one survey): \WRobustWS{} within countries remain, \WRobustWSRight{} of them of the right sign (references \WRobustWSList; independence overstates the share by \WRobustErrLo{} to
\WRobustErrHi{} pp), and none between countries; at $\delta=0.01$, \WRobustOne{} remain, none between countries.
For stunting with overweight \WStOwRobust{} exclusions are robust at $\delta=\WStOwDeltaQ$, all of the
right sign: independence understates the share. This corner is sensitive to errors in measured length
or height, which lower HAZ and raise WHZ together, so part of this dependence in older surveys may be
an artefact of measurement; the method cannot tell.

\paragraph{Coverage.} Table~\ref{tab:wast-coverage}. In five designs built from the PSUs of single
surveys (a random split into a source and a target half within strata; replications draw PSUs with
replacement within strata in each half), the delta interval covered the identification interval in as few as \WCovDeltaMinPct\% of \WCovReps{} replications, for shares resting on sparse cells; the Scheffé interval in at least \WCovSchMinPct\% and the projection interval (\WCovProjReps{} replications) in all. The delta interval for the error on the fine grid (\WCovFineReps{} replications) covered its identified set in at least \WCovFineWaStPct\% for wasting with stunting and \WCovFineMinPct\% over the three shares;
the lowest values were for the rarer shares in the Senegal 2019 design. The Monte Carlo standard error of a coverage near 95\% is about 1 percentage point with 500 replications, 1.3 with 300 and 2.2 with 100. The delta interval for the error excluded zero in
\WPowSmallLo{} to \WPowSmallHi\% of replications where the identified error lay between \WEsmallLo{} and
\WEsmallHi{} pp, and in \WPowBig\% where it lay between \WEbigLo{} and \WEbigHi{} pp.

\paragraph{Limitations.} The actual value at the target is itself a survey estimate. For subgroups of one survey the projection interval combines the simultaneous intervals of the two subgroups by the Bonferroni inequality, which needs no independence, but its effective sample sizes are computed within each subgroup. Re-cutting splits tied $z$-scores
(recorded to 0.01) and differed from a direct quantile cut by up to 0.12 pp. In the null control the
strata of older surveys were merged, and Nepal 2001 has 38 of 143 strata with one PSU. The breakdown
values are the conservative ones of Proposition~\ref{prop:sens}. The fine grid needs reference $z$-scores; the target
needs only the published categories.

\subsection*{S6. Further inference checks}
\makeatletter\def\@currentlabel{S6}\makeatother\label{si:further}
\emph{Projection interval and the target value.} For the projection interval we use simultaneous Clopper--Pearson intervals \citep{ClopperPearson1934} for the source cells and the cumulative margins, combined by the Bonferroni inequality; its coverage is at least nominal under multinomial sampling and approximate for surveys, where $n$ is replaced by effective sample sizes.\citep{KornGraubard1998} Plug-in estimates of extrema of linear forms can be biased inwards when regularity fails.\citep{Chernozhukov2013,FangSantos2019} A variant for the target value follows \citet{ImbensManski2004} and \citet{Stoye2009}.

\emph{The main procedure and the sensitivity analyses: details} (Section~\ref{sec:inference}). The main procedure uses the Scheff\'e interval for every comparison, whatever the rule below chooses, with the quantile $(\chi^2_{d;1-\alpha})^{1/2}$ for cohorts and the Wishart-based bound of Section~\ref{sec:inference} for surveys, and gives no conclusion where that bound does not exist; its level therefore does not depend on the rule detecting nearly coincident thresholds. The rule-based procedure chooses the Scheff\'e interval for sparse weighted cells, the Bonferroni interval over the selectable forms for nearly coincident thresholds and the delta interval otherwise, with the quantile $(d\,F_{d,\nu;1-\alpha})^{1/2}$ for surveys; the intermediate procedure replaces that quantile by the Wishart-based bound. The counts are in \texttt{guaranteed.json} in the code archive (keys \texttt{guaranteed}, \texttt{conservative} and \texttt{rule} for the main, intermediate and rule-based procedures); the paragraphs below describe the rule and its checks. \emph{The quantile of the Scheff\'e interval in surveys.} The $d\,F_{d,\nu}$ quantile, with $\nu$ that of the survey with fewer design degrees of freedom, has the right limit but is not a finite-sample bound. Under the Wishart approximation of a design-based covariance matrix with $\nu$ degrees of freedom, the largest squared $t$ statistic over all directions of one sample of dimension $d\le\nu$ is Hotelling's $T^2=\nu d\,F_{d,\nu-d+1}/(\nu-d+1)$.\citep{KornGraubard1990} The source and the target are independent samples, so for every linear form $a=(a_s,a_t)$ the error satisfies $|a_s^\top e_s+a_t^\top e_t|\le T_s\,\mathrm{se}_s+T_t\,\mathrm{se}_t\le(T_s^2+T_t^2)^{1/2}(\mathrm{se}_s^2+\mathrm{se}_t^2)^{1/2}$, with $T_s^2$ and $T_t^2$ independent and the standard error of the paper on the right (its target term is bounded by Cauchy--Schwarz: $T_t^2$ refers to the design-based covariance matrix of the two target margins together, which need not be computed, because its diagonal blocks are the variance matrices of the two margins and $b_x^\top\hat\Sigma_{xx}b_x+2b_x^\top\hat\Sigma_{xy}b_y+b_y^\top\hat\Sigma_{yy}b_y\le\{(b_x^\top\hat\Sigma_{xx}b_x)^{1/2}+(b_y^\top\hat\Sigma_{yy}b_y)^{1/2}\}^2$ for any positive semidefinite $\hat\Sigma$); the 95\% quantile of $(T_s^2+T_t^2)^{1/2}$ follows by numerical convolution. For two subgroups of one survey (joint linearisation) there is one block with the total $d$, and for $d>\nu$ the design-based covariance matrix is singular and no such bound exists. Table~\ref{tab:finite} lists the \Rfqn{} comparisons in surveys in which the Scheff\'e interval, chosen for a sparse weighted cell, excludes zero. The bound is \Rfqlo--\Rfqhi{} (against \Rfqdflo--\Rfqdfhi{} for $d\,F_{d,\nu}$) and keeps \Rfqkeep{} of them; it is largest for the NHANES blood pressure source tables ($d_s=11$, $\nu=15$) and for the subgroups of one survey. For the one comparison without the bound (stage~1 or higher blood pressure, ages 20--59 to 60 and over, $d=16$, $\nu=15$) the Bonferroni interval over the selectable forms, which uses only $t_\nu$, gives $p=\Rfqundefp$ with \RfqundefK{} form at each end. A single bound over all $d$ parameters with the smaller $\nu$, which ignores the independence of the two samples, is \Rhotlo--\Rhothi{} and keeps none. Over all comparisons of the rule, the Wishart-based bound leaves \Rfqall{} conclusions, \Rfqholm{} after Holm and \Rfqbh{} after Benjamini--Hochberg adjustment (the intermediate and rule-based procedures of Section~\ref{sec:inference}; \Nrulebias, \Nruleholm{} and \Nrulebh{} with $d\,F_{d,\nu}$; \Rfqtotall{} and \Rfqtotholm{} with the single bound).

Both bounds hold over all directions of $\hat\theta$, while the interval needs only the forms that can be optimal. To see which quantile these comparisons need, we simulated each of the \Rsqpairs{} pairs of tables on the stratified two-stage cluster design of Table~\ref{tab:simsurvey} with its own margins, design degrees of freedom ($\nu$ strata with two primary sampling units each) and sample sizes, with the polychoric correlation of the source table and under independence, and with intra-cluster correlation 0.05 and 0.15 (\Rsqdesigns{} designs, \RsqN{} replications each; two subgroups of one survey share the strata, the primary sampling units and their effects, and use the joint linearisation). In every replication we recorded the smallest critical value $c$ for which $[e_{\mathrm{lo}}-c\,\mathrm{se}_{\mathrm{lo}},\,e_{\mathrm{hi}}+c\,\mathrm{se}_{\mathrm{hi}}]$ covers the identified set of the error in the population. Its 95\% quantile was at most \Rsqcmax{} over all quantities and designs (median \Rsqcmed; at most \Rsqcimax{} among the replications in which rule (i) was selected), against \Rfqdflo--\Rfqdfhi{} for $d\,F_{d,\nu}$ and \Rsqtmax{} at most for $t_\nu$. The $d\,F_{d,\nu}$ interval covered the identified set in at least \Rsqcovdf\% of replications and the delta interval in at least \Rsqcovt\%; they excluded zero in at most \Rsqfalsedf\% and \Rsqfalset\% of replications when zero lay in the set. Against a non-zero error the $d\,F_{d,\nu}$ interval excluded zero in a median of \Rsqpowdf\% of replications and the Wishart-based bound in \Rsqpowblock\%. In the data the distances of the \Rfqn{} conclusions from zero, \Rfqzlo--\Rfqzhi{} standard errors, exceed the simulated 95\% quantile of their own design in all \Rsqkeepsim{} (Table~\ref{tab:finite}). The $d\,F_{d,\nu}$ interval is thus conservative in these designs, and the Wishart-based bound much more so; the simulation, not a theorem, supports the level of these conclusions.

\emph{Satterthwaite degrees of freedom.} For two independent surveys we use $\nu$ of the survey with fewer design degrees of freedom. The variance of the error at an end of the identified set is the sum $v_s+v_t$ of a source and a target part, so the Satterthwaite approximation gives $\nu_{\mathrm{sat}}=(v_s+v_t)^2/(v_s^2/\nu_s+v_t^2/\nu_t)$, between $\min(\nu_s,\nu_t)$ and $\nu_s+\nu_t$; $v_t$ is the Cauchy--Schwarz bound of the target part, and $\nu_{\mathrm{sat}}$ is taken at the end of the identified set nearer to zero. Over the \Satn{} comparisons between independent surveys $\nu_{\mathrm{sat}}$ ranged from \Satnulo{} to \Satnuhi{} (median \Satnumed), against \Gnulo--\Gnuhi{} for the smaller $\nu$ (NHANES; KNHANES has \Satknnu{} design degrees of freedom). With $\nu_{\mathrm{sat}}$ in the $t$ quantile of the delta and Bonferroni intervals and, heuristically, as the single degrees of freedom of $(d\,F_{d,\nu})^{1/2}$, the rule-based procedure excluded zero in \Satexcl{} comparisons (\Satholm{} after Holm and \Satbh{} after Benjamini--Hochberg adjustment, against \Nrulebias, \Nruleholm{} and \Nrulebh) and lost \Satlost{} of the conclusions made with the smaller $\nu$, so the smaller $\nu$ is the cautious choice (\texttt{satterthwaite.json} in the code archive).

\emph{The rule in detail.} Proposition~\ref{prop:ci} concerns coverage pointwise in $\theta$, not uniformly near coinciding thresholds,\citep{Stoye2009} which is the reason for rule (ii) below; if the copula is shared, the target value is covered at least as often. Whether an observed share falls inside the interval in one test is a descriptive check of the transfer assumption, not a test at a stated level: the observed share has a sampling error that the interval does not include; coverage is estimated by simulation (Section~\ref{sec:sim}). For the reasons given in Section~\ref{sec:inference} we use the following rule. (i) If a source cell or target category whose coefficient in an optimal dual form differs from the constant part of the form (adding a constant to all coefficients does not change the form) has fewer than about ten expected observations in its sample, report the Scheff\'e or projection interval; the threshold is a rule of thumb from the simulation designs of Section~\ref{sec:sim}, not a calibrated value, and other sparse tables or designs may need a simulation of their own. (ii) Otherwise, if some source and target thresholds differ by less than two standard errors of the difference of the two cumulative shares, report the Bonferroni interval over the selectable dual forms described below, which needs no covariance matrix of $\hat\theta$. (iii) Otherwise the delta interval is the working interval. The rule depends on the estimated margins and cell counts, not on the test statistic; the Scheff\'e interval is asymptotically valid for every ordering of the thresholds, the Bonferroni interval if the selectable forms include every form that can be optimal, and the delta interval wherever the rule keeps it, so under multinomial sampling the selected intervals and their p-values are asymptotically valid when no source and target thresholds coincide exactly (for survey designs, where $d$ may reach or exceed $\nu$, their level is only approximate; see below); if some do, their estimated distance exceeds two standard errors with asymptotic probability about 5\%, rule (ii) is then not triggered and the delta interval is kept, and the level of the selected interval may fall below nominal. For the error the non-degeneracy condition of Proposition~\ref{prop:ci}(b) is also needed, and the rule does not check it: in file S1 the smallest standard errors of the ends were of the order of $1/n_t$, for the share at very high kidney risk, whose linear term nearly vanishes, and none of the 12 comparisons with a standard error below $3/n_t$ had a selected interval excluding zero. Of the two shorter alternatives over the dual forms selected on bootstrap replicates (Bonferroni and sup-$t$; \emph{Intervals over the selectable dual forms} below), the Bonferroni interval covered well where thresholds nearly coincide but not where shares rest on sparse cells, so we use it in case (ii) and keep the Scheff\'e interval in case (i); the end-to-end coverage of the rule is given in \emph{The rule as a whole} below. The level of the selected intervals is therefore approximate. The set of selectable forms is estimated by the bootstrap, so its validity is approximate; with the Scheff\'e interval also in case (ii), the counts of Section~\ref{sec:allres} would be \Rexsch{} and \Rholmsch{} after Holm adjustment instead of \Nrulebias{} and \Nruleholm.

\emph{Rule and multiplicity.} The check for nearly coincident thresholds covers all thresholds, not only those active in the optimal dual form, which protects the conclusions at a cost in power. On fine reference grids $d$ grows with the number of cells and we compute only the delta interval, so conclusions there are pointwise. The Holm and Benjamini--Hochberg counts err on the side of caution: within a transfer the Scheff\'e interval is already simultaneous, and a two-sided p-value is conservative when the identified set has positive width.

\emph{Counts in detail.} The 95\% confidence interval for the error $E_Cg-m_0$ (Section~\ref{sec:inference}) excluded zero in \Nbdbias{} comparisons in its delta version, which is pointwise and nominal, and in \Nbdbiassch{} in its Scheff\'e version, which is simultaneous over the linear forms of one transfer, not over transfers, and conservative only asymptotically (in simulation its coverage was at least \Nsecovsch\%, or \RsimClSch\% in the smaller simulation of Table~\ref{tab:vertex}; Section~\ref{sec:sim}). The rule of Section~\ref{sec:inference} selects the Scheff\'e interval in \Nrulesch{} comparisons, because of sparse weighted cells, the Bonferroni interval over the selectable dual forms in \Nrulebonf{}, because of nearly coincident thresholds, and the delta interval in \Nruledelta{}; with the selected intervals zero was excluded in \Nrulebias{}, the count of the rule-based procedure (\Rexsch{} with the Scheff\'e interval throughout and the quantile $(d\,F_{d,\nu})^{1/2}$; \Gguar{} with the Wishart-based bound, the main procedure). These counts are per comparison. The Holm procedure over the p-values of the selected procedures (file S1; definition in Section~S4), which controls the familywise error rate at 5\% under any dependence, leaves \Nruleholm{}; the Benjamini--Hochberg procedure, whose false discovery rate guarantee also needs positive dependence, leaves \Nrulebh{}. The family contains the index and nested shares of a transfer and both directions of some transfers, so these counts are not proportions of discoveries. Over the delta p-values alone, which are too small where the delta interval undercovers (Section~\ref{sec:sim}), the two procedures would leave \Nbdholm{} and \Nbdbh{}. By task the delta exclusions differ widely, from none of the \Ntaskbreastn{} breast cancer comparisons to \Ntaskbpbias{} of \Ntaskbpn{} for blood pressure (Table~\ref{tab:bias}). Against the Fr\'echet bounds, the median ratio of the width of the delta confidence interval for $E_Cg$ to that of the bounds was \FrciOb{} for obesity, \FrciBp{} for blood pressure, \FrciBr{} for breast cancer, \FrciKi{} for kidney risk, with its sparse cells, and \FrciGa{} for gastric cancer. In an exploratory split by the effective sample size of the reference, with at most 1000 the median ratio of the delta interval, before intersection, was \Frsmallci{} (narrower than the bounds in \Frsmallpct\%), above 1000 it was \Frlargeci{} (\Frlargepct\%; \Frsmalln{} and \Frlargen{} shares; \texttt{frechet\_compare.json} in the code archive).

\emph{Coverage in simulation: details} (Section~\ref{sec:sim}). The guarantees of Proposition~\ref{prop:ci} are asymptotic; the coverages below are finite-sample results for these designs only, and the rule of Section~\ref{sec:workflow} rests on them. In \Nsimdesigns{} simulation designs on the margins of the data in which the copula is shared (\Nsimq{} quantities, \NsimN{} replications each; Table~\ref{tab:coverage}), the plug-in interval covered the identification interval in as few as \Ncovpluginlo\% of replications. The delta interval covered it in at least \Ncovdeltalo\%, with the largest one-sided miss rate, \Ncovdeltamiss\%, for the share at very high kidney risk, whose extreme cells hold fewer than ten expected observations. The Scheff\'e and projection intervals covered it in at least \Ncovscheffelo\% and \Ncovprojlo\%, at a median of about twice the width and up to several times it for shares resting on sparse cells (the projection interval on 200 replications, 40 for kidney risk, where 40 of 40 gives a lower 95\% confidence limit of about 91\%). Under one stratified two-stage cluster design with informative unequal weights (Table~\ref{tab:simsurvey}), \SimSurveyText{} The delta interval showed clear undercoverage for the share at very high kidney risk (84.0\% and 86.6\% at the two levels of clustering), as in the simple random samples, and slight undercoverage for one other kidney share. For the error of the independence computation (Table~\ref{tab:simerror}), the delta interval covered its identified set in at least \Nsecovdelta\% of replications (median over designs and quantities \Nsecovdeltamed\%) and the Scheff\'e interval, with the $F$ quantile for the cluster samples, in at least \Nsecovsch\% (with 500 replications the Monte Carlo standard error of a coverage near 95\% is about 1 percentage point, with 2000 about 0.5); where zero lay in the identified set, the delta interval excluded it in at most \Nsefalsedelta\% of replications (\Nsefalseinddelta\% under independence) and the Scheff\'e interval never did. The lowest coverages were for kidney risk, whose identified sets of the error are narrow and whose cells are sparse and whose source and target thresholds nearly coincide, where rules (i) and (ii) of Section~\ref{sec:inference} apply.

A projection interval would need the range of the bilinear $m_0$ over the confidence region, which is not a linear program, and was not computed.

\emph{Intervals over the selectable dual forms.} Each end of the identification interval is the value of a linear program whose dual optimum is one of finitely many basic solutions, and under the ordering of the thresholds of $\theta$ every dual-feasible solution gives a valid bound (Proposition~\ref{prop:dual}). The delta interval uses the optimum at $\hat\theta$; it is not uniform when several solutions can be optimal (nearly coincident thresholds, ties), whereas the Scheff\'e interval is uniform over all directions of $\theta$. We estimated the set of forms that the program can select by solving it on \RvB{} bootstrap replicates of the source and target data (individuals for cohorts, primary sampling units within strata for surveys, those of the whole survey for two subgroups of one survey), removing the constants that leave a form unchanged; the median number of forms per end was \RvKmed{} (up to \RvKmax). The Bonferroni interval replaces the quantile at each end by $q_{1-\alpha/(2K)}$, with $K$ the number of selectable forms of that end and $q$ the normal or, for surveys, the $t_\nu$ quantile; it needs the standard error of each form (with the Cauchy--Schwarz bound for the target part, as in Section~\ref{sec:inference}) but no covariance matrix of $\hat\theta$, and so applies when $d>\nu$. Its critical values ranged from \Rvcbonflo{} to \Rvcbonfhi, against \Rvschlo{} to \Rvschhi{} for the Scheff\'e interval. The sup-$t$ interval uses the $1-\alpha$ bootstrap quantile of the largest studentised deviation over the selectable forms of both ends; it needs the target's joint data, which published margins do not give. Table~\ref{tab:vertex} gives their coverage in simulation, on the designs of Table~\ref{tab:simerror} with nearly coincident thresholds (breast cancer) and with sparse cells (kidney risk), and their conclusions in the data. This simulation draws its own samples, with \RsimNc{} or \RsimN{} replications (Monte Carlo standard error of a coverage near 95\% about 1.5 and 1.3 percentage points), so its Scheff\'e coverages differ slightly from those of Table~\ref{tab:simerror}. Both new intervals undercover for kidney risk; the Bonferroni interval held its level in the breast cancer designs, which is why the rule uses it in case (ii) but not in case (i). In the data the Bonferroni interval excluded zero in every comparison in which the interval chosen by the rule did.

\emph{The rule as a whole.} The coverage of the rule was checked end to end on the stratified two-stage cluster design of Table~\ref{tab:simsurvey}, with the margins of the NHANES tables in which case (ii) arises in the data (blood pressure 2009--10 to 2011--12, obesity risk 2013--14 to 2015--16), with the polychoric correlation of the source table and under independence (\RrN{} replications, \RrB{} bootstrap replicates for the selectable forms). In every replication the rule was applied to the sample as in the data analysis: sparse weighted cells, then the design-based gaps between the thresholds, then the chosen interval. Case (ii) was selected in \Rrcasesii\% of the comparisons. The selected interval covered the identified set of the error in at least \Rrcovmin\% of replications (median \Rrcovmed\%); the Bonferroni interval of case (ii) fell to \Rriimin\% for the share at stage 2 blood pressure under independence. The selected interval excluded zero in at most \Rrfalse\% of replications when zero lay in the identified set (Scheff\'e interval: \Rrschfalse\%), and in a median of \Rrpowrule\% when it did not (Scheff\'e interval: \Rrpowsch\%).

\emph{Test of the transfer assumption.} For each end the statistic is the excess of the actual value over that end (lower end minus actual value, or actual value minus upper end), divided by its standard error; the linear form has the source coefficients of the dual form and the target influence $\psi^x(x)+\psi^y(y)-g(x,y)$, computed with the target's joint data, since the actual value and the target margins come from the same sample (joint linearisation for subgroups of one survey). The critical value is the Bonferroni one over the selectable forms, and the p-value is $2K\{1-F(z)\}$ at the end with the larger excess. In simulation on simple random samples (\RtsimN{} replications; designs of Table~\ref{tab:simerror} with a shared copula, and with the target copula parameter set to zero or to about twice that of the source) the rejection rate was at most \Rtsizemax\% when the target value lay in the population interval (\Rtsizemaxdelta\% with the normal quantile at the optimal forms only), and \Rtpowlo--\Rtpowhi\% in the \Rth{} cases in which it did not (\Rtpowdlo--\Rtpowdhi\% with the normal quantile): on the published categories the interval is wide, so a different copula seldom moves the target value outside it. In the data the test rejected none of the \Rtn{} comparisons outside the negative control, although the actual value lay outside the interval in \Rtout{} (largest studentised excess \Rtzmax; smallest unadjusted p-value with the normal quantile \Rtpmin), and in the negative control the actual value lay inside the interval in all \Rtneg{} comparisons.

\subsection*{S7. Transfers between countries and between groups: details}
Table~\ref{tab:countries} gives the transfers between countries. For obesity between the United States and Korea CBJF did not help (\Nxobcbjf{}~pp): the margins differ too much for a piecewise-constant copula to extrapolate (Section~S4). For blood pressure, with stronger dependence in Korea ($\hat\lambda=\Nlambpknhanes$ against \Nlambpnhanes{}), the corrections reduced the error from \Nxbpind{} to \Nxbpipf{}~pp (IPF) and \Nxbpgauss{}~pp (Gaussian), leaving residuals significant in most tests but inside the interval. The Hong Kong gastric cancer cohort has \Nngahongkong{} patients.

Of the \Nrntests{} comparisons of the further transfers (Table~\ref{tab:robust}), the \Nbpcntests{} between NHANES cycles for blood pressure behaved like the main set (independence \Nbpcind{}~pp, IPF \Nbpcipf{}~pp, all inside the interval). Between age groups and sexes (for blood pressure $\hat\lambda$ is \Nlambpyoung{} at ages 20--59 and \Nlambpold{} at 60 or more) the misses of the identification interval were all between age groups for blood pressure or between sexes for kidney risk; the confidence interval contained the actual value also with the joint linearisation.

Section~S2 relates these misses to the copula mismatch (Table~\ref{tab:deltaobs}).

\TabCountries

\subsection*{S8. Further results and relation to known results}
\emph{Relation to known results.} Table~\ref{tab:novelty} separates what is known from what the paper adds.

\emph{Guarantees with increasing information.} Each additional piece of information narrows the guarantee for the error of the independence computation: the worst case over all margins held in \Nholdworst{} tests at a median \Nratioworst{} times the actual error, the bound of Theorem~\ref{thm:gauss} for given margins in \Nholdrhog{} at \Nratiorhog{} times, and the identification interval in \Nholdlp{} at \Nratiolp{} times (Table~\ref{tab:hierarchy}). These bounds held because they are wide, which is no evidence for the Gaussian model.

\emph{Certification and position of the point estimates.} All ends of the identification intervals (\Ncertends{} in the main set, \Ncertfine{} on fine reference grids, \Nxcertends{} in the further transfers) were certified in exact rational arithmetic. In the main set, CBJF lay inside the interval in all tests, as it must, and IPF in \Nipfinlp{} of \Nntests{}. The actual value lay inside the identification interval in \Ninsidelp{} tests (\Ninsidelpnp{} outside the negative control) and inside its 95\% confidence interval in all tests; these are descriptive checks, since the actual value is itself an estimate.

\emph{All procedures over the \Nbdtests{} comparisons.} The identification interval excluded the plug-in independence value in \Nbdlp{}. The confidence interval for the error excluded zero in \Gguar{} comparisons with the main procedure (\Gguarholm{} after Holm and \Gguarbh{} after Benjamini--Hochberg adjustment), in \Gcons{} with the intermediate procedure (\Gconsholm{} and \Gconsbh), in \Nrulebias{} with the rule-based procedure (\Nruleholm{} and \Nrulebh) and in \Nbdbias{} with the pointwise delta interval. All \Gsign{} conclusions of the rule-based procedure had the sign of the estimated actual error, a weak check since that estimate uses the same target data; one (blood pressure stage~1 or higher, ages 20--59 to 60 and over) is a transfer whose actual value lay just outside the identification interval. The breakdown value $\delta^\dagger_{\mathrm{CI}}$ of the \Nrulebias{} conclusions exceeded the largest mismatch observed on the published categories in \Rbdpub{} and that on fine grids in \Rbdfine{}.

\emph{Fine reference grids.} With the reference on its recorded scale the identification interval excluded the independence value in \Nbdfinelp{} of \Nbdfinen{} comparisons outside the negative control and contained the actual value in \Ninsidefine{} of the \Nnfine{} tests of the main set. On these grids the dual form that attains the end of the interval changes from one bootstrap sample to the next, so the confidence intervals there are pointwise and no reliable interval can be given (Table~\ref{tab:intervals}). Over all pairs, some reference and target thresholds differed by less than two standard errors in \Ngaptwo{} of \Ngapn{} pairs.

\emph{Naive comparators.} For 111 of the \Frn{} shares the reference's own share is known from Supplemental file S1. Used as an estimate of the target share it had a mean absolute error of 8.32~pp, against 3.81~pp for independence and 0.64~pp for the Gaussian copula. The range between the reference's own share and the independence value contained the actual share in 58 of 111 cases (median width 6.1~pp), the identification interval in 100 (4.5~pp). An end of the identification interval equalled the reference's own share in 29 cases; the actual share lay inside in 27 of them.

\emph{Procedures for the error of independence, side by side.} Table~\ref{tab:procs} collects the counts that Sections~S6 and~S8 report for the \Gn{} comparisons outside the negative control. For the \Mbdn{} conclusions of the main procedure, $\delta^\dagger_{\mathrm{CI}}$ ranged from \Mbdlo{} to \Mbdhi; it exceeded the largest mismatch observed on published categories in \Mbdpub{} of them, and that on fine grids in \Mbdfine.

\subsection*{Supporting tables}
\TabDataExtra
\begin{landscape}
\begin{table}[H]\centering\small
\caption{Coding of the inputs and of the class tables. The same rules were applied to reference and target cohorts.}\label{tab:coding}
\begin{tabular}{>{\raggedright\arraybackslash}p{3.4cm}>{\raggedright\arraybackslash}p{8.6cm}>{\raggedright\arraybackslash}p{4.2cm}>{\raggedright\arraybackslash}p{6.4cm}}\toprule
Table (cohorts) & Inputs and categories & Classes & Notes \\ \midrule
Breast cancer (Rotterdam, GBSG, METABRIC, TCGA-BRCA; published tables) & Tumour size: T1 $\le20$~mm, T2 21--50~mm, T3 $>50$~mm (Rotterdam: recorded in these three classes; GBSG: mm; METABRIC: mm, rounded up to whole mm). Positive axillary nodes: N0 0, N1 1--3, N2 4--9, N3 $\ge10$. TCGA-BRCA and published tables: pathological T and N categories, sub-categories merged & Reconstructed anatomic stage, AJCC 7th edition, M0: IA, IIA, IIB, IIIA, IIIC; T4 in the published-table check only (T4 with N0--N2: IIIB; N3 at any T: IIIC) & T from size only (no chest-wall or skin involvement), N from the count only; N1mi counted as N1, so T1N1mi (stage IB) is counted as IIA; node-positive cohorts use N1--N3 only; M1 excluded in TCGA-BRCA, M not recorded in Rotterdam, GBSG and METABRIC (M0 assumed); TCGA-BRCA pathological fields; published tables as reported \\
Gastric cancer (TCGA-STAD, Hong Kong) & Pathological T and N, AJCC/UICC 6th edition: T1--T4; N0, N1 (1--6 nodes), N2 (7--15), N3 ($>15$). TCGA records in the 7th edition mapped by definition: T2, T3 $\to$ T2; T4a $\to$ T3; T4b $\to$ T4; N1, N2 $\to$ N1; N3a $\to$ N2; N3b $\to$ N3 & Stage IA, IB, II, IIIA, IIIB, IV (M0), 6th edition & Records with an unsplit 7th-edition T4 or N3, or another edition, dropped; M1 excluded \\
Kidney risk (NHANES, KNHANES) & Glomerular filtration rate, CKD-EPI 2021 creatinine equation: G1 $\ge90$, G2 60--89, G3a 45--59, G3b 30--44, G4 15--29, G5 $<15$~mL/min/1.73~m$^2$. Albumin-to-creatinine ratio, one spot urine: A1 $<30$, A2 30--300, A3 $>300$~mg/g & KDIGO 2012 heat map, single visit: low, moderate, high, very high risk & Adults 20+; KNHANES ratio from urine albumin (mg/L) and urine creatinine (mg/dL), albumin above the reporting limit set to the limit; albuminuria not confirmed by repeat testing \\
Obesity risk (NHANES, KNHANES) & Body mass index 25--29.9, 30--34.9, 35--39.9, $\ge40$~kg/m$^2$; waist circumference above or not above 102~cm (men), 88~cm (women) & NHLBI 1998: increased, high, very high, extremely high & Adults 20+ with body mass index $\ge25$, not pregnant; the same cut-offs in both countries \\
Blood pressure (NHANES, KNHANES) & Mean systolic pressure $<120$, 120--129, 130--139, $\ge140$~mmHg; mean diastolic $<80$, 80--89, $\ge90$~mmHg & ACC/AHA 2017: normal, elevated, stage 1, stage 2 & Adults 20+, not pregnant; mean of the valid auscultatory readings (NHANES; diastolic 0 treated as missing) or of the three readings (KNHANES); NHANES 2021--23, with oscillometric readings only, not used \\
Prostate cancer, negative control (TCGA-PRAD, MSKCC 2010, MSKCC 2014) & Primary and secondary Gleason pattern, each 3, 4, 5 & ISUP 2014 grade groups 1--5 & MSKCC 2010: primary tumours only \\
\bottomrule\end{tabular}
\end{table}
\end{landscape}
\begin{table}[H]\centering\small
\caption{Class tables $g$ (rows: first input; columns: second input) and the quantities evaluated. Each class is coded by its rank; the index is the mean rank, and a share is the mean of an indicator of a set of classes.}\label{tab:gmat}
\begin{tabular}{>{\raggedright\arraybackslash}p{3.0cm}>{\raggedright\arraybackslash}p{7.0cm}>{\raggedright\arraybackslash}p{4.4cm}}\toprule
Table & Classes by row & Shares \\ \midrule
Breast cancer, T $\times$ N0--N3 (1 IA, 2 IIA, 3 IIB, 4 IIIA, 5 IIIB, 6 IIIC) & T1: 1, 2, 4, 6; T2: 2, 3, 4, 6; T3: 3, 4, 4, 6; T4 (published tables): 5, 5, 5, 6 & stage III ($\ge4$), IIB or higher ($\ge3$); published tables: stage III ($\ge4$), stage I ($=1$) \\
Breast cancer, node-positive, T $\times$ N1--N3 & T1: 2, 4, 6; T2: 3, 4, 6; T3: 4, 4, 6 & stage III ($\ge4$), IIB or higher ($\ge3$) \\
Gastric cancer, T $\times$ N0--N3, 6th edition (1 IA, 2 IB, 3 II, 4 IIIA, 5 IIIB, 6 IV) & T1: 1, 2, 3, 6; T2: 2, 3, 4, 6; T3: 3, 4, 5, 6; T4: 4, 6, 6, 6 & IV with M0 ($=6$), III or higher ($\ge4$), II or higher ($\ge3$) \\
Kidney risk, G1--G5 $\times$ A1--A3 (1 low, 2 moderate, 3 high, 4 very high) & G1: 1, 2, 3; G2: 1, 2, 3; G3a: 2, 3, 4; G3b: 3, 4, 4; G4: 4, 4, 4; G5: 4, 4, 4 & very high ($=4$), high or higher ($\ge3$), moderate or higher ($\ge2$) \\
Obesity risk, body mass index $\times$ waist (1 increased, 2 high, 3 very high, 4 extremely high) & 25--29.9: 1, 2; 30--34.9: 2, 3; 35--39.9: 3, 3; $\ge40$: 4, 4 & very high or higher ($\ge3$), high or higher ($\ge2$) \\
Blood pressure, systolic $\times$ diastolic (1 normal, 2 elevated, 3 stage 1, 4 stage 2) & $<120$: 1, 3, 4; 120--129: 2, 3, 4; 130--139: 3, 3, 4; $\ge140$: 4, 4, 4 & stage 2 ($=4$), stage 1 or higher ($\ge3$), elevated or higher ($\ge2$) \\
Gleason patterns, primary $\times$ secondary 3--5 (grade groups 1--5) & 3: 1, 2, 4; 4: 3, 4, 5; 5: 4, 5, 5 & GG4 or higher ($\ge4$), GG3 or higher ($\ge3$), GG2 or higher ($\ge2$) \\
\bottomrule\end{tabular}
\end{table}
\TabHierarchy
\TabRobust
\TabFamilies
\TabDeltaObs
\TabBias
\TabPubList
\TabCoverage
\TabSimSurvey
\TabSimError
\TabLPSize
\TabVertex
\TabFinite
\begin{table}[H]\centering\scriptsize
\caption{Child growth surveys used (Demographic and Health Surveys; ICF, The DHS Program). Children:
aged 0--59 months with valid HAZ and WHZ.}\label{tab:wast-surveys}
\WTableSurveys
\end{table}

\begin{table}[H]\centering\scriptsize
\caption{Error of the independence computation in \WNsurveys{} surveys: median actual share, median and
interquartile range of the ratio O/E of the actual to the computed share, number of surveys in which
independence significantly understates / overstates the share (5\%, linearisation over PSUs), and
median absolute error (percentage points).}\label{tab:wast-step1}
\WTableStepOne
\end{table}

\begin{table}[H]\centering\scriptsize
\caption{Child growth surveys: mean absolute error (pp) of the computed shares at the target. Re-cut, age
strata: re-cutting within the age strata 0--5, 6--23 and 24--59 months, combined with the target's age
shares (not for transfers between age groups; on \WNstrat{} transfers, where independence has mean
absolute error \WMaeIndepStratBase{} pp).}\label{tab:wast-point}
\WTablePoint
\end{table}

\begin{table}[H]\centering\scriptsize
\caption{Child growth surveys, wasting with stunting: number of transfers in which the actual share lies
inside the interval, and median width (pp). Interval: identification interval on the published
categories; fine grid: on a reference grid of 0.1 SD; delta, Scheffé and projection: 95\% confidence
intervals for the interval on the published categories; delta, fine: for the interval on the fine grid.
Last column: case of the rule of Section~\ref{sec:workflow}.}\label{tab:wast-intervals}
\WTableIntervals
\end{table}

\begin{table}[H]\centering\scriptsize
\caption{Child growth surveys: 95\% delta confidence interval for the error of the independence
computation, $E_Cg-m_0$, on the published categories and on the fine reference grid. Median absolute
actual error and median widths in pp; numbers of transfers in which the interval excludes zero, in
brackets with the sign of the actual error; Holm adjustment over the \WNtransfers{} transfers of each
share. Robust to $\delta$: exclusions on the fine grid whose breakdown value exceeds the 95th
percentile of the mismatch needed by the transfers between countries (\WDeltaQ, wasting with stunting;
\WStOwDeltaQ, stunting with overweight).}\label{tab:wast-error}
\WTableError
\end{table}

\begin{table}[H]\centering\scriptsize
\caption{Child growth surveys: coverage of 95\% intervals in simulation. Delta, Scheffé, projection:
coverage of the identification interval on the published categories (\WCovReps{} replications,
projection \WCovProjReps). Error, fine: coverage of the identified set of the error on the fine
reference grid by its delta interval, and share of replications in which that interval excludes zero
(\WCovFineReps{} replications, another random split). Severe, both: severe wasting with severe stunting.}\label{tab:wast-coverage}
\WTableCoverage
\end{table}

\begin{table}[H]\centering\small
\caption{Confidence intervals for the error of the independence computation: comparisons (of \Gn) in which the interval excludes zero, before and after Holm adjustment. The main procedure exists in \the\numexpr\Gn-\Gndgenu\relax{} comparisons. Only the main procedure is used for conclusions in the main text.}\label{tab:procs}
\begin{tabular}{p{5.6cm}p{5.6cm}rr}\toprule
Procedure & Level & Excludes 0 & After Holm \\ \midrule
Main: Scheff\'e interval, Wishart-based bound for surveys & simultaneous within a transfer; approximate for surveys & \Gguar & \Gguarholm \\
Intermediate: interval chosen by the rule, Wishart-based bound & approximate & \Gcons & \Gconsholm \\
Rule-based: interval chosen by the rule, quantile $(d\,F_{d,\nu})^{1/2}$ & approximate, checked by simulation & \Nrulebias & \Nruleholm \\
Scheff\'e interval, quantile $(d\,F_{d,\nu})^{1/2}$ & asymptotic & \Rexsch & -- \\
Delta interval & pointwise, nominal & \Nbdbias & \Nbdholm \\
\bottomrule\end{tabular}\end{table}

\emph{Notes on Supplemental files S1 and S3.} In file S1 the ends of the confidence intervals for class shares are cut at 0 and 1. The width ratios of Section~\ref{sec:allres} use the uncut values; recomputed from the file, the median ratio of the delta interval to the Fr\'echet bounds is 0.97 instead of \Frci. In file S3 the p-values for the error on the fine grid refer to the normal distribution, while the intervals use a $t$ quantile with the design degrees of freedom; in five rows the p-value is below 0.05 although the interval contains zero. Counts in the text use the intervals.

\emph{Against the Fr\'echet bounds.} After intersection with the estimated bounds (a description, not a confidence interval), the confidence interval for $E_Cg$ was strictly narrower than the bounds in \Frnarrowint{} of \Frn{} shares (\Frnarrow{} before intersection). For the published breast cancer tables this held in \FpubIIInarrow{} of \FpubIIIn{} for stage III (\FpubIIInarrowraw{} before intersection); for stage I the median widths were \FpubIlp{} (identification interval), \FpubIfr{} (bounds), \FpubIci{} (confidence interval) and \FpubIint{}~pp (after intersection), and it held in \FpubInarrow{} tables. The bounds used here are those of the estimated margins; the union of the bounds over a confidence region for the margins keeps the level.

\subsection*{S9. A bound for given margins under a Gaussian copula}
\setcounter{theorem}{0}\setcounter{lemma}{0}\renewcommand{\thetheorem}{S\arabic{theorem}}\renewcommand{\thelemma}{S\arabic{lemma}}
Notation is that of Appendix~\ref{app:proofs}; $\rho(g)$ is the largest interaction contrast of a rectangle of grades. The lemma is a result of Loginov,\citep{Loginov2026} restated with its proof; $\nu$ is defined after it.

\begin{lemma}[Loginov, Lemma 2.2]\label{lem:layer}
For a matrix $D$ and vectors $w,z$, \[|w^\top Dz|\le\rho(D)\,\nu(w)\,\nu(z),\] with $\rho(D)$ the largest absolute sum of a contiguous submatrix. If $w\ge0$ is unimodal, $\nu(w)=\max_iw_i$.
\end{lemma}
\begin{proof}
Let $w\ge0$ with distinct positive values $\ell_1<\dots<\ell_K$ and $\ell_0=0$. Then $w=\sum_t(\ell_t-\ell_{t-1})\1\{w\ge\ell_t\}$; if the superlevel set $\{w\ge\ell_t\}$ consists of $k_t$ runs of consecutive indices, each run contributes one step up and one down through $\ell_t$ to $(0,w_1,\dots,w_m,0)$, so $\sum_t(\ell_t-\ell_{t-1})k_t=\nu(w)$: $w$ is a combination of indicators of intervals with total coefficient $\nu(w)$. For general $w$ apply this to $w^\pm$ and use $\nu(w)=\nu(w^+)+\nu(w^-)$. Decomposing $z$ in the same way bounds $|w^\top Dz|$ by $\nu(w)\nu(z)\max_{I,J}|\1_I^\top D\1_J|=\nu(w)\nu(z)\rho(D)$. If $w$ is unimodal, every superlevel set is one interval, so $k_t=1$ and $\nu(w)=\ell_K$.
\end{proof}

Let $a_i=\Phi^{-1}(u_i)$, $b_j=\Phi^{-1}(v_j)$, $h_n=\mathrm{He}_n/\sqrt{n!}$, where $\mathrm{He}_n$ are the probabilists' Hermite polynomials ($\mathrm{He}_0=1$, $\mathrm{He}_1(x)=x$, orthogonal with respect to $\varphi$), and $\varphi$ the standard normal density. For $w=(w_1,\dots,w_m)$ let $\nu(w)=\frac12\sum_{k=0}^m|w_{k+1}-w_k|$ with $w_0=w_{m+1}=0$, and put
\[
\nu_n(a)=\nu\bigl((h_{n-1}(a_i)\varphi(a_i))_{i}\bigr),\qquad G(\lambda;a,b)=\sum_{n\ge1}\frac{|\lambda|^n}{n}\,\nu_n(a)\,\nu_n(b);
\]
let $a^\ast$ and $b^\ast$ be the thresholds closest to zero.

\begin{theorem}\label{thm:gauss}
For the Gaussian copula with correlation $|\lambda|<1$ and thresholds $(a,b)$ on the latent normal scale, with $B_\lambda(g;a,b)$ the error $B_C(g;u,v)$ at $u_i=\Phi(a_i)$, $v_j=\Phi(b_j)$:
\begin{enumerate}
\item $|B_\lambda(g;a,b)|\le\rho(g)\,G(\lambda;a,b)$;
\item $B_\lambda=\lambda t_1+R$ with $t_1=\sum_{i,j}\Delta_{ij}\varphi(a_i)\varphi(b_j)$, $|t_1|\le\kappa\,\rho(g)/(2\pi)$, $\kappa=\exp\{-(a^{\ast2}+b^{\ast2})/2\}$, and $|R|\le\rho(g)\{G(\lambda;a,b)-|\lambda|\varphi(a^\ast)\varphi(b^\ast)\}$;
\item for a $2\times2$ table with thresholds at the medians the bound in 1 is attained.
\end{enumerate}
\end{theorem}

The factor $\kappa\le1$ measures how far the category boundaries are from the medians (0.35--0.42 for the kidney risk table). For $|\lambda|$ close to 1 the series converges slowly, and $\max\{P(g),Q(g)\}\,\varepsilon$, valid for all $\lambda$, is the informative bound.

\begin{proof}[Proof of Theorem~\ref{thm:gauss}]
The tetrachoric series gives\[\Phi_2(a,b;\lambda)-\Phi(a)\Phi(b)=\sum_{n\ge1}\frac{\lambda^n}{n}\,h_{n-1}(a)\varphi(a)\,h_{n-1}(b)\varphi(b),\]uniformly convergent for $|\lambda|<1$. Substituting into \eqref{eq:identity}, $B_\lambda=\sum_{n\ge1}(\lambda^n/n)\,w_n^\top\Delta z_n$ with $w_n=(h_{n-1}(a_i)\varphi(a_i))_i$ and $z_n=(h_{n-1}(b_j)\varphi(b_j))_j$. By Lemma~\ref{lem:layer}, $|w_n^\top\Delta z_n|\le\rho(g)\nu(w_n)\nu(z_n)$, which gives 1. For $n=1$, $h_0=1$, so the first term is $\lambda\,w_1^\top\Delta z_1=\lambda t_1$; the sequence $(\varphi(a_i))_i$ is unimodal, so $\nu_1(a)=\max_i\varphi(a_i)=\varphi(a^\ast)$, and the same inequality gives $|t_1|\le\rho(g)\varphi(a^\ast)\varphi(b^\ast)=\kappa\rho(g)/(2\pi)$. The remainder $R=\sum_{n\ge2}(\lambda^n/n)\,w_n^\top\Delta z_n$ is bounded term by term in the same way, $|R|\le\rho(g)\sum_{n\ge2}(|\lambda|^n/n)\nu_n(a)\nu_n(b)$, which is $\rho(g)$ times $G(\lambda;a,b)$ less its first term $|\lambda|\nu_1(a)\nu_1(b)=|\lambda|\varphi(a^\ast)\varphi(b^\ast)$. For 3, with a single threshold at zero, $\nu_n(0)=|h_{n-1}(0)|\varphi(0)$ and the series equals the series for $\Phi_2(0,0;|\lambda|)-1/4=\arcsin|\lambda|/(2\pi)$, all of whose terms are nonnegative.
\end{proof}

\emph{Certification.} The bound of Theorem~\ref{thm:gauss} was checked in ball arithmetic (\texttt{Arb}, 500 bits)\citep{Johansson2017} on 1990 random tables with rational thresholds and correlations: the inequality was certified strictly in 1988 instances, with the series tails bounded by $|h_n(x)|e^{-x^2/4}\le1$, which follows from the inequality $|H_n(t)|e^{-t^2/2}\le(2^nn!)^{1/2}$ for the physicists' Hermite polynomials \citep{Indritz1961} with $\mathrm{He}_n(x)=2^{-n/2}H_n(x/\sqrt2)$ and $h_n=\mathrm{He}_n/\sqrt{n!}$; in the remaining two, instances of the attained case of Theorem~\ref{thm:gauss}(3), the two sides agreed to within $3\times10^{-30}$, which is a numerical check rather than a certificate.

\subsection*{S10. Two adjuvant trials: details}
\emph{Search.} The registry ClinicalTrials.gov was searched on 25 December 2026 for studies of breast cancer with posted results and one of the terms adjuvant, node-positive, operable or early (1416 studies). A program listed the 36 studies whose baseline tables contain both a tumour and a nodal variable. We kept the trials in operable, node-positive disease that report pathological T1, T2 and T3 and at least the nodal groups 1--3, 4 to 9 (or 10) and more, without a stage distribution: GEICAM/2003-10 (NCT00129935) and BCIRG-005 (NCT00312208). We looked for a stage distribution of these trials in their registry records and in the open-access articles in Europe PMC that name them; the only one found is discussed in the main text.

\emph{Coding.} The counts are those of all randomised patients. In BCIRG-005, four patients with T4 or carcinoma in situ and one without positive nodes were left out of the margins. Its nodal groups are 4--10 and more than 10 instead of 4--9 and 10 or more; both class shares depend only on the boundary between three and four nodes, so this has no effect. After these exclusions the margins of BCIRG-005 have different denominators, 3294 for size and 3297 for nodes. We enumerated all ways in which the five patients can be removed from both margins: the Fr\'echet bounds and the independence values change by at most 0.15~pp. In GEICAM/2003-10, pN1 includes micrometastases. For both classes the share is one minus one value of the copula, and the ends of all intervals on the published categories agree with the closed form of Theorem~\ref{thm:interval}(d) in rational arithmetic.

\emph{Published stage of BCIRG-005.} The pooled analysis\citep{WangW2026} includes 1564 of the 1649 patients of one arm. In the registry 38.8\% and 39.0\% of the two arms had four or more nodes. Even if all 85 patients left out had four or more nodes, the share among the 1564 would be at least 35.4\%. The preprint of the article\citep{WangW2025} gives 1557 patients with stage II, 3 with stage III, 3 with stage IV and 1 missing; the published version gives 1 with stage I, 1436 with stage II, 124 with stage III and 3 with stage IV. Neither describes how stage was derived.

\emph{HER2 status.} Both trials enrolled HER2-negative tumours only. Among the 767 node-positive METABRIC patients recorded as HER2-negative the polychoric correlation was 0.24, against 0.30 for all 1036. The Gaussian estimates were then 36.5\% and 42.4\% for stage III in GEICAM/2003-10 and BCIRG-005 (all patients: 36.2\% and 42.0\%) and 64.7\% and 71.1\% for stage IIB or higher (63.8\% and 70.2\%).

\emph{Patient-level data of BCIRG-005.} The data set of Project Data Sphere\citep{PDS118} holds the patients of one arm (doxorubicin and cyclophosphamide followed by docetaxel; 1650 randomised, 1649 with pathology records). We used two of its tables, pathological T category and tumour size (\texttt{diag3}) and number of positive axillary nodes (\texttt{diag2}); a third (\texttt{rando}) confirmed that all patients belong to one arm. Access was granted on 27 December 2026; the estimates of Table~\ref{tab:trials} are those of the draft of 25 December and were not changed. The table of the main text uses the recorded T category. With T derived from the recorded size in centimetres, which agrees with the recorded category for 1640 of the 1649 patients, the actual shares were 41.4\% and 69.9\% (1649 patients). The data contain no stage variable. The recorded N category is N1 for 1647 patients, although 638 of the 1647 patients with T1--T3 tumours had four or more involved nodes; this matches the classification in use before 2003, in which movable axillary nodes were N1 whatever their number. The patient-level data may not be redistributed; the script \texttt{bcirg005\_patient\_level.py} in the code archive reproduces the table from the first two files. The patient-level data give the exact numbers of nodes, so the table uses the groups 4--9 and 10 or more, whereas the registry reports 4--10 and more than 10.

\emph{Trials as fixed populations.} If the question concerns the patients of the trial and no wider population, the published margins are exact, the Fr\'echet bounds are exact, and only the reference is a sample. The Scheff\'e interval then has eight degrees of freedom and may be cut at the bounds without loss of level. Over the four references its hull equalled the bounds for stage III in both trials and for stage IIB or higher in GEICAM/2003-10, and was 58.7--93.7\% against bounds of 58.7--97.6\% for stage IIB or higher in BCIRG-005; it never excluded the independence value.

\emph{Intervals.} Table~\ref{tab:trialrefs} gives the results for each reference. TCGA is restricted to its node-positive patients. The delta intervals are shown for completeness: the boundary between T2 and T3 differs by less than about two standard errors between BCIRG-005 and two of the references, a case in which the delta interval can be too short (Section~\ref{sec:inference}), so the text uses the Scheff\'e interval. The interval of the error of independence contains zero in all 16 cases with the Scheff\'e version; with the delta version it excludes zero in one (BCIRG-005, stage III, METABRIC: $-5.64$ to $-0.04$~pp), which we do not count as a finding.

\begin{table}[H]\centering\small
\caption{What is known and what the paper adds.}\label{tab:novelty}
\resizebox{\textwidth}{!}{\begin{tabular}{p{3.6cm}p{6.2cm}p{6.2cm}}\toprule
Topic & Known & Added \\ \midrule
Copulas with prescribed values & Bounds for extensions of subcopulas and for copulas with values on a set;\citep{Carley2002,GenestNeslehova2007,Tankov2011,LuxPapapantoleon2017} difference of two extensions bounded by the cell sizes\citep{GenestNeslehova2007} & The class share at target thresholds that differ from the reference grid \\
Linear programs for copulas & Integrals of piecewise-constant functions; finite interpolation\citep{HoferIaco2014,Omladic2026} & Bound on the width of the interval (Theorem~\ref{thm:interval}c), which carries the Lipschitz argument in the proof of Proposition~6 of Genest and Ne\v{s}lehov\'a\citep{GenestNeslehova2007} to the class share; widening for a copula mismatch (Proposition~\ref{prop:sens}) with exact breakdown values; exact certification of the computed ends \\
Point estimates & IPF;\citep{DemingStephan1940} copula transfer and copula-based joint fitting (CBJF)\citep{Jeong2016,JutrasDube2024} & Their position relative to the identified set; accuracy in 174 comparisons \\
Partial identification & Confidence sets for identified intervals\citep{ImbensManski2004,Stoye2009,Chernozhukov2013} & Standard delta, Scheff\'e and projection constructions applied to the dual forms, from the target margins only (surveys: design-based variances and a Wishart-based bound); intervals for the error of the independence computation; coverage under a cluster design \\
Error of independence & Worst case over all margins\citep{Loginov2026} & Gaussian bound for given margins (Theorem~\ref{thm:gauss}) \\
\bottomrule\end{tabular}}
\end{table}

\TabIntervals

\begin{table}[H]\centering\small
\caption{Mean absolute error of the computed mean class index in the main set (index units), by method; columns as in Table~\ref{tab:accuracy}.}\label{tab:accindex}
\begin{tabular}{lrrrrrrr}\toprule
Group & Tests & Independence & Gaussian & Best family & IPF & CBJF & Re-cut \\ \midrule
Breast, index & 6 & 0.0678 & 0.0136 & 0.0154 & 0.0050 & 0.0202 & -- \\
Kidney, index & 6 & 0.0065 & 0.0043 & 0.0019 & 0.0013 & 0.0013 & 0.0012 \\
Obesity, index & 6 & 0.0566 & 0.0008 & 0.0003 & 0.0001 & 0.0024 & 0.0003 \\
Prostate, index & 2 & 0.0383 & 0.0331 & 0.0290 & 0.0071 & 0.0327 & -- \\
\bottomrule\end{tabular}\end{table}

\begin{table}[H]\centering\small
\caption{BCIRG-005, one arm: patients by pathological T category and number of involved axillary nodes (patient-level data from Project Data Sphere; two patients with T4 or carcinoma in situ are left out). Stage III under seventh-edition rules is T3 or at least four nodes: 684 of 1647.}\label{tab:bcirg}
\begin{tabular}{lrrrr}\toprule
& 1--3 nodes & 4--9 nodes & $\ge10$ nodes & Total \\ \midrule
T1 & 495 & 143 & 54 & 692 \\
T2 & 468 & 246 & 110 & 824 \\
T3 & 46 & 44 & 41 & 131 \\ \midrule
Total & 1009 & 433 & 205 & 1647 \\
\bottomrule\end{tabular}\end{table}

\begin{table}[H]\centering\small
\caption{Two adjuvant trials: class shares (\%) with each of four references. Interval: identification interval on the published categories; recorded scale: reference in millimetres and numbers of nodes (available for two references). Confidence intervals (95\%) are for the identification interval, before intersection with the Fr\'echet bounds.}\label{tab:trialrefs}
\resizebox{\textwidth}{!}{\begin{tabular}{lrrrllll}\toprule
Reference & $n$ & Gaussian & IPF & Interval & Recorded scale & Delta CI & Scheff\'e CI \\ \midrule
\multicolumn{8}{l}{\emph{GEICAM/2003-10, stage III}: independence 37.5, Fr\'echet bounds 34.0--39.3} \\
\quad GBSG & 686 & 36.2 & 35.6 & 34.0--38.7 & 35.3--35.5 & 31.5--41.7 & 28.2--45.6 \\
\quad Rotterdam & 1546 & 35.9 & 36.1 & 34.0--39.3 & -- & 31.5--43.0 & 28.2--47.9 \\
\quad METABRIC & 1036 & 36.2 & 36.1 & 34.3--37.4 & 35.2--36.0 & 31.3--40.1 & 27.3--43.8 \\
\quad TCGA & 511 & 36.4 & 36.5 & 34.0--39.3 & -- & 31.5--43.0 & 28.2--47.9 \\
\multicolumn{8}{l}{\emph{GEICAM/2003-10, stage IIB or higher}: independence 68.3, Fr\'echet bounds 51.9--85.9} \\
\quad GBSG & 686 & 63.6 & 65.0 & 53.5--82.8 & 60.5--65.9 & 50.7--85.6 & 46.9--89.4 \\
\quad Rotterdam & 1546 & 62.7 & 63.5 & 54.4--78.6 & -- & 51.7--80.6 & 48.0--83.4 \\
\quad METABRIC & 1036 & 63.8 & 63.6 & 58.5--75.6 & 61.4--64.3 & 55.5--79.5 & 51.4--84.8 \\
\quad TCGA & 511 & 64.4 & 66.0 & 56.6--77.1 & -- & 53.4--82.8 & 49.1--90.4 \\
\multicolumn{8}{l}{\emph{BCIRG-005, stage III}: independence 43.8, Fr\'echet bounds 38.9--47.0} \\
\quad GBSG & 686 & 41.9 & 41.1 & 40.6--43.9 & 40.6--41.6 & 38.7--46.8 & 36.1--50.7 \\
\quad Rotterdam & 1546 & 41.6 & 41.7 & 38.9--47.0 & -- & 37.2--49.6 & 35.0--53.0 \\
\quad METABRIC & 1036 & 42.0 & 41.8 & 38.9--42.4 & 41.5--42.4 & 37.2--45.3 & 35.0--49.2 \\
\quad TCGA & 511 & 42.3 & 42.3 & 38.9--47.0 & -- & 37.2--49.6 & 35.0--53.0 \\
\multicolumn{8}{l}{\emph{BCIRG-005, stage IIB or higher}: independence 74.8, Fr\'echet bounds 58.7--97.6} \\
\quad GBSG & 686 & 70.0 & 71.2 & 61.4--82.8 & 69.2--71.8 & 56.5--85.6 & 50.0--89.4 \\
\quad Rotterdam & 1546 & 69.1 & 69.7 & 61.2--78.6 & -- & 59.4--80.6 & 56.9--83.4 \\
\quad METABRIC & 1036 & 70.2 & 69.9 & 65.4--80.5 & 67.8--72.6 & 63.1--83.9 & 60.1--88.5 \\
\quad TCGA & 511 & 70.9 & 72.4 & 63.4--88.8 & -- & 60.9--92.9 & 57.6--98.5 \\
\bottomrule\end{tabular}}\end{table}

\makeatletter\def\@currentlabel{\arabic{table}}\makeatother\label{lastS}


\clearpage
\begin{thebibliography}{99}
\setlength{\itemsep}{1pt}\small
\bibitem[Edge and Compton(0)]{Edge2010} Edge SB and Compton CC. The American Joint Committee on Cancer: the 7th edition of the AJCC cancer staging manual and the future of TNM. \emph{Ann Surg Oncol} 2010; 17: 1471--1474.
\bibitem[KDIGO(1)]{KDIGO2013} Kidney Disease: Improving Global Outcomes (KDIGO) CKD Work Group. KDIGO 2012 clinical practice guideline for the evaluation and management of chronic kidney disease. \emph{Kidney Int Suppl} 2013; 3: 1--150.
\bibitem[NHLBI(2)]{NHLBI1998} National Heart, Lung, and Blood Institute. Clinical guidelines on the identification, evaluation, and treatment of overweight and obesity in adults: the evidence report. \emph{Obes Res} 1998; 6(Suppl.\ 2): 51S--209S.
\bibitem[Whelton et al.(3)]{Whelton2018} Whelton PK, Carey RM, Aronow WS, et al. 2017 ACC/AHA/\allowbreak AAPA/ABC/ACPM/AGS/\allowbreak APhA/ASH/ASPC/\allowbreak NMA/PCNA guideline for the prevention, detection, evaluation, and management of high blood pressure in adults. \emph{Hypertension} 2018; 71: e13--e115.
\bibitem[Eisemann et al.(4)]{Eisemann2011} Eisemann N, Waldmann A and Katalinic A. Imputation of missing values of tumour stage in population-based cancer registration. \emph{BMC Med Res Methodol} 2011; 11: 129.
\bibitem[Engholm et al.(5)]{Engholm2023} Engholm G, Lundberg FE, K{\o}nig SM, et al. Influence of various assumptions for the individual TNM components on the TNM stage using Nordic cancer registry data. \emph{Acta Oncol} 2023; 62: 215--222.
\bibitem[Phillippo et al.(6)]{Phillippo2020} Phillippo DM, Dias S, Ades AE, et al. Multilevel network meta-regression for population-adjusted treatment comparisons. \emph{J R Stat Soc Ser A Stat Soc} 2020; 183: 1189--1210.
\bibitem[Wang et al.(7)]{WangBansal2023} Wang WJ, Bansal A, Bennette CS, et al. Mimicking clinical trials using real-world data: a novel method and applications. \emph{Med Decis Making} 2023; 43: 275--287.
\bibitem[D'Orazio et al.(8)]{DOrazio2006} D'Orazio M, Di Zio M and Scanu M. \emph{Statistical matching: theory and practice}. Chichester: Wiley, 2006.
\bibitem[Conti et al.(9)]{ContiMarella2013} Conti PL, Marella D and Scanu M. Uncertainty analysis for statistical matching of ordered categorical variables. \emph{Comput Stat Data Anal} 2013; 68: 311--325.
\bibitem[Conti et al.(10)]{ContiMarella2016} Conti PL, Marella D and Scanu M. Statistical matching analysis for complex survey data with applications. \emph{J Am Stat Assoc} 2016; 111: 1715--1725.
\bibitem[Dobra and Fienberg(11)]{DobraFienberg2000} Dobra A and Fienberg SE. Bounds for cell entries in contingency tables given marginal totals and decomposable graphs. \emph{Proc Natl Acad Sci U S A} 2000; 97: 11885--11892.
\bibitem[Deming and Stephan(12)]{DemingStephan1940} Deming WE and Stephan FF. On a least squares adjustment of a sampled frequency table when the expected marginal totals are known. \emph{Ann Math Stat} 1940; 11: 427--444.
\bibitem[Little and Wu(13)]{LittleWu1991} Little RJA and Wu MM. Models for contingency tables with known margins when target and sampled populations differ. \emph{J Am Stat Assoc} 1991; 86: 87--95.
\bibitem[Wang et al.(14)]{Wang2019} Wang Y, Tancredi DJ and Miglioretti DL. Joint indirect standardization when only marginal distributions are observed in the index population. \emph{J Am Stat Assoc} 2019; 114: 622--630.
\bibitem[Cross and Manski(15)]{CrossManski2002} Cross PJ and Manski CF. Regressions, short and long. \emph{Econometrica} 2002; 70: 357--368.
\bibitem[Ridder and Moffitt(16)]{RidderMoffitt2007} Ridder G and Moffitt R. The econometrics of data combination. In: Heckman JJ and Leamer EE (eds) \emph{Handbook of econometrics}. Vol. 6B. Amsterdam: Elsevier, 2007, pp.5469--5547.
\bibitem[Fan et al.(17)]{FanShermanShum2014} Fan Y, Sherman R and Shum M. Identifying treatment effects under data combination. \emph{Econometrica} 2014; 82: 811--822.
\bibitem[Gasparini and Humphreys(18)]{Gasparini2022} Gasparini A and Humphreys K. A natural history and copula-based joint model for regional and distant breast cancer metastasis. \emph{Stat Methods Med Res} 2022; 31: 2415--2430.
\bibitem[Emura et al.(19)]{Emura2024} Emura T, Ditzhaus M, Dobler D, et al. Factorial survival analysis for treatment effects under dependent censoring. \emph{Stat Methods Med Res} 2024; 33: 61--79.
\bibitem[Carley(20)]{Carley2002} Carley H. Maximum and minimum extensions of finite subcopulas. \emph{Commun Stat Theory Methods} 2002; 31: 2151--2166.
\bibitem[Genest and Ne\v{s}lehov\'a(21)]{GenestNeslehova2007} Genest C and Ne\v{s}lehov\'a J. A primer on copulas for count data. \emph{ASTIN Bull} 2007; 37: 475--515.
\bibitem[Hofer and Iac\`o(22)]{HoferIaco2014} Hofer M and Iac\`o MR. Optimal bounds for integrals with respect to copulas and applications. \emph{J Optim Theory Appl} 2014; 161: 999--1011.
\bibitem[Omladi\v{c} et al.(23)]{Omladic2026} Omladi\v{c} M, Vuk M and Zalar A. A linear programming approach to finite copula interpolation. arXiv preprint arXiv:2611.14008, 2026.
\bibitem[Schumacher et al.(24)]{Schumacher1994} Schumacher M, Bastert G, Bojar H, et al. Randomized $2\times2$ trial evaluating hormonal treatment and the duration of chemotherapy in node-positive breast cancer patients. \emph{J Clin Oncol} 1994; 12: 2086--2093.
\bibitem[Royston and Altman(25)]{RoystonAltman2013} Royston P and Altman DG. External validation of a Cox prognostic model: principles and methods. \emph{BMC Med Res Methodol} 2013; 13: 33.
\bibitem[Geenens(26)]{Geenens2020} Geenens G. Copula modeling for discrete random vectors. \emph{Depend Model} 2020; 8: 417--440.
\bibitem[Loginov(27)]{Loginov2026} Loginov KV. Worst-case bias of the independence assumption for functions of two ordinal variables. arXiv preprint arXiv:2611.24439, 2026.
\bibitem[Olsson(28)]{Olsson1979} Olsson U. Maximum likelihood estimation of the polychoric correlation coefficient. \emph{Psychometrika} 1979; 44: 443--460.
\bibitem[Mosteller(29)]{Mosteller1968} Mosteller F. Association and estimation in contingency tables. \emph{J Am Stat Assoc} 1968; 63: 1--28.
\bibitem[Jeong et al.(30)]{Jeong2016} Jeong B, Lee W, Kim DS, et al. Copula-based approach to synthetic population generation. \emph{PLoS One} 2016; 11: e0159496.
\bibitem[Tankov(31)]{Tankov2011} Tankov P. Improved Fr\'echet bounds and model-free pricing of multi-asset options. \emph{J Appl Probab} 2011; 48: 389--403.
\bibitem[Lux and Papapantoleon(32)]{LuxPapapantoleon2017} Lux T and Papapantoleon A. Improved Fr\'echet--Hoeffding bounds on $d$-copulas and applications in model-free finance. \emph{Ann Appl Probab} 2017; 27: 3633--3671.
\bibitem[Bartl et al.(33)]{Bartl2022} Bartl D, Kupper M, Lux T, et al. Marginal and dependence uncertainty: bounds, optimal transport, and sharpness. \emph{SIAM J Control Optim} 2022; 60: 410--434.
\bibitem[Moss and Gr{\o}nneberg(34)]{MossGronneberg2023} Moss J and Gr{\o}nneberg S. Partial identification of latent correlations with ordinal data. \emph{Psychometrika} 2023; 88: 241--252.
\bibitem[Torgovitsky(35)]{Torgovitsky2019} Torgovitsky A. Partial identification by extending subdistributions. \emph{Quant Econom} 2019; 10: 105--144.
\bibitem[Lin et al.(36)]{Lin2025} Lin L, Wang R, Zhang R, et al. The checkerboard copula and dependence concepts. \emph{SIAM J Financ Math} 2025; 16: 426--447.
\bibitem[Korn and Graubard(37)]{KornGraubard1990} Korn EL and Graubard BI. Simultaneous testing of regression coefficients with complex survey data: use of Bonferroni $t$ statistics. \emph{Am Stat} 1990; 44: 270--276.
\bibitem[Fang and Santos(38)]{FangSantos2019} Fang Z and Santos A. Inference on directionally differentiable functions. \emph{Rev Econ Stud} 2019; 86: 377--412.
\bibitem[Hong and Li(39)]{HongLi2018} Hong H and Li J. The numerical delta method. \emph{J Econom} 2018; 206: 379--394.
\bibitem[Kaido et al.(40)]{KaidoMolinariStoye2019} Kaido H, Molinari F and Stoye J. Confidence intervals for projections of partially identified parameters. \emph{Econometrica} 2019; 87: 1397--1432.
\bibitem[Fang et al.(41)]{FangSantosShaikhTorgovitsky2023} Fang Z, Santos A, Shaikh AM, et al. Inference for large-scale linear systems with known coefficients. \emph{Econometrica} 2023; 91: 299--327.
\bibitem[Curtis et al.(42)]{Curtis2012} Curtis C, Shah SP, Chin SF, et al. The genomic and transcriptomic architecture of 2,000 breast tumours reveals novel subgroups. \emph{Nature} 2012; 486: 346--352.
\bibitem[Pereira et al.(43)]{Pereira2016} Pereira B, Chin SF, Rueda OM, et al. The somatic mutation profiles of 2,433 breast cancers refine their genomic and transcriptomic landscapes. \emph{Nat Commun} 2016; 7: 11479.
\bibitem[KDIGO(44)]{KDIGO2024} Kidney Disease: Improving Global Outcomes (KDIGO) CKD Work Group. KDIGO 2024 clinical practice guideline for the evaluation and management of chronic kidney disease. \emph{Kidney Int} 2024; 105(4S): S117--S314.
\bibitem[TCGA(45)]{TCGA2015} The Cancer Genome Atlas Research Network. The molecular taxonomy of primary prostate cancer. \emph{Cell} 2015; 163: 1011--1025.
\bibitem[Taylor et al.(46)]{Taylor2010} Taylor BS, Schultz N, Hieronymus H, et al. Integrative genomic profiling of human prostate cancer. \emph{Cancer Cell} 2010; 18: 11--22.
\bibitem[Hieronymus et al.(47)]{Hieronymus2014} Hieronymus H, Schultz N, Gopalan A, et al. Copy number alteration burden predicts prostate cancer relapse. \emph{Proc Natl Acad Sci U S A} 2014; 111: 11139--11144.
\bibitem[TCGA(48)]{TCGA2012} The Cancer Genome Atlas Network. Comprehensive molecular portraits of human breast tumours. \emph{Nature} 2012; 490: 61--70.
\bibitem[Liu et al.(49)]{Liu2018} Liu J, Lichtenberg T, Hoadley KA, et al. An integrated TCGA pan-cancer clinical data resource to drive high-quality survival outcome analytics. \emph{Cell} 2018; 173: 400--416.
\bibitem[TCGA(50)]{TCGA2014} The Cancer Genome Atlas Research Network. Comprehensive molecular characterization of gastric adenocarcinoma. \emph{Nature} 2014; 513: 202--209.
\bibitem[Wang et al.(51)]{Wang2014} Wang K, Yuen ST, Xu J, et al. Whole-genome sequencing and comprehensive molecular profiling identify new driver mutations in gastric cancer. \emph{Nat Genet} 2014; 46: 573--582.
\bibitem[Kweon et al.(52)]{Kweon2014} Kweon S, Kim Y, Jang MJ, et al. Data resource profile: the Korea National Health and Nutrition Examination Survey (KNHANES). \emph{Int J Epidemiol} 2014; 43: 69--77.
\bibitem[Croft et al.(53)]{DHSGuide2023} Croft TN, Allen CK, Zachary BW, et al. \emph{Guide to DHS statistics}. Rockville, MD: ICF, 2023.
\bibitem[WHO(54)]{WHO2006} WHO Multicentre Growth Reference Study Group. \emph{WHO child growth standards: length/height-for-age, weight-for-age, weight-for-length, weight-for-height and body mass index-for-age: methods and development}. Geneva: World Health Organization, 2006.
\bibitem[Khara et al.(55)]{Khara2018} Khara T, Mwangome M, Ngari M, et al. Children concurrently wasted and stunted: a meta-analysis of prevalence data of children 6--59 months from 84 countries. \emph{Matern Child Nutr} 2018; 14: e12516.
\bibitem[Rao and Wu(56)]{RaoWu1988} Rao JNK and Wu CFJ. Resampling inference with complex survey data. \emph{J Am Stat Assoc} 1988; 83: 231--241.
\bibitem[Mart\'in et al.(57)]{Martin2015} Mart\'in M, Ruiz Sim\'on A, Ruiz Borrego M, et al. Epirubicin plus cyclophosphamide followed by docetaxel versus epirubicin plus docetaxel followed by capecitabine as adjuvant therapy for node-positive early breast cancer: results from the GEICAM/2003-10 study. \emph{J Clin Oncol} 2015; 33: 3788--3795.
\bibitem[Eiermann et al.(58)]{Eiermann2011} Eiermann W, Pienkowski T, Crown J, et al. Phase III study of doxorubicin/cyclophosphamide with concomitant versus sequential docetaxel as adjuvant treatment in patients with human epidermal growth factor receptor 2-normal, node-positive breast cancer: BCIRG-005 trial. \emph{J Clin Oncol} 2011; 29: 3877--3884.
\bibitem[Wang et al.(59)]{WangW2026} Wang W, Zhang C, Muluneh B, et al. Patient-reported outcomes as early indicators of recurrence, disease progression, and survival via machine learning in breast cancer. \emph{NPJ Breast Cancer} 2026; 12: 148.
\bibitem[Wang et al.(60)]{WangW2025} Wang W, Zhang C, Muluneh B, et al. Patient-reported outcomes as early indicators of disease progression and predictors of survival via machine learning in breast cancer. Research Square preprint rs-8013336/v1, 2025.
\bibitem[Woodward et al.(61)]{Woodward2003} Woodward WA, Strom EA, Tucker SL, et al. Changes in the 2003 American Joint Committee on Cancer staging for breast cancer dramatically affect stage-specific survival. \emph{J Clin Oncol} 2003; 21: 3244--3248.
\bibitem[Project Data Sphere(62)]{PDS118} Project Data Sphere. Breast\_SanofiU\_2000\_118: comparator arm data of trial NCT00312208 (BCIRG-005). Data set, \url{https://doi.org/10.34949/wapf-wx46} (accessed 27 December 2026).
\bibitem[Schellhas and Green(63)]{SchellhasGreen2022} Schellhas D and Green RC. Human leukocyte antigen distributions do not share a copula across sub-populations. \emph{Exp Results} 2022; 3: e24.
\bibitem[Koles\'arov\'a et al.(64)]{Kolesarova2006} Koles\'arov\'a A, Mesiar R, Mordelov\'a J, et al. Discrete copulas. \emph{IEEE Trans Fuzzy Syst} 2006; 14: 698--705.
\bibitem[Stoye(65)]{Stoye2009} Stoye J. More on confidence intervals for partially identified parameters. \emph{Econometrica} 2009; 77: 1299--1315.
\bibitem[Ferguson et al.(66)]{Ferguson2021} Ferguson C, Ara\'ujo D, Faulk L, et al. Europe PMC in 2020. \emph{Nucleic Acids Res} 2021; 49: D1507--D1514.
\bibitem[Giuliano et al.(67)]{Giuliano2017} Giuliano AE, Connolly JL, Edge SB, et al. Breast cancer---major changes in the American Joint Committee on Cancer eighth edition cancer staging manual. \emph{CA Cancer J Clin} 2017; 67: 290--303.
\bibitem[Cerami et al.(68)]{Cerami2012} Cerami E, Gao J, Dogrusoz U, et al. The cBio cancer genomics portal: an open platform for exploring multidimensional cancer genomics data. \emph{Cancer Discov} 2012; 2: 401--404.
\bibitem[Inker et al.(69)]{Inker2021} Inker LA, Eneanya ND, Coresh J, et al. New creatinine- and cystatin C-based equations to estimate GFR without race. \emph{N Engl J Med} 2021; 385: 1737--1749.
\bibitem[Epstein et al.(70)]{Epstein2016} Epstein JI, Egevad L, Amin MB, et al. The 2014 International Society of Urological Pathology (ISUP) consensus conference on Gleason grading of prostatic carcinoma. \emph{Am J Surg Pathol} 2016; 40: 244--252.
\bibitem[Garenne et al.(71)]{Garenne2019} Garenne M, Myatt M, Khara T, et al. Concurrent wasting and stunting among under-five children in Niakhar, Senegal. \emph{Matern Child Nutr} 2019; 15: e12736.
\bibitem[Clopper and Pearson(72)]{ClopperPearson1934} Clopper CJ and Pearson ES. The use of confidence or fiducial limits illustrated in the case of the binomial. \emph{Biometrika} 1934; 26: 404--413.
\bibitem[Korn and Graubard(73)]{KornGraubard1998} Korn EL and Graubard BI. Confidence intervals for proportions with small expected number of positive counts estimated from survey data. \emph{Surv Methodol} 1998; 24: 193--201.
\bibitem[Chernozhukov et al.(74)]{Chernozhukov2013} Chernozhukov V, Lee S and Rosen AM. Intersection bounds: estimation and inference. \emph{Econometrica} 2013; 81: 667--737.
\bibitem[Imbens and Manski(75)]{ImbensManski2004} Imbens GW and Manski CF. Confidence intervals for partially identified parameters. \emph{Econometrica} 2004; 72: 1845--1857.
\bibitem[Johansson(76)]{Johansson2017} Johansson F. Arb: efficient arbitrary-precision midpoint-radius interval arithmetic. \emph{IEEE Trans Comput} 2017; 66: 1281--1292.
\bibitem[Indritz(77)]{Indritz1961} Indritz J. An inequality for Hermite polynomials. \emph{Proc Am Math Soc} 1961; 12: 981--983.
\bibitem[Jutras-Dub\'e et al.(78)]{JutrasDube2024} Jutras-Dub\'e P, Al-Khasawneh MB, Yang Z, et al. Copula-based transferable models for synthetic population generation. \emph{Transp Res Part C Emerg Technol} 2024; 169: 104830.
\end{thebibliography}
\end{document}